\documentclass[11pt,letterpaper]{article}
\usepackage[hmargin=1.05in,vmargin=1in,headheight=14pt]{geometry}
\usepackage{amsmath,amssymb,amsthm,mathtools,microtype,enumitem,fancyhdr,xcolor}
\usepackage{tikz}
\definecolor{sea}{RGB}{5,108,114}
\definecolor{ochre}{RGB}{175,68,20}
\definecolor{darkslate}{RGB}{30,50,75}
\definecolor{paperlink}{RGB}{0,0,114}
\usepackage[colorlinks=true,linktoc=all,linkcolor=paperlink,citecolor=paperlink,urlcolor=paperlink,pdfstartview=Fit]{hyperref}
\hypersetup{pdftitle={Coalescence of magnetic islands and Euler cat's eyes. I. Geometry, accessibility and unstable mode counts}}
\setlist{topsep=4pt,itemsep=3pt}
\numberwithin{equation}{section}
\newtheorem{theorem}{Theorem}[section]
\newtheorem{lemma}[theorem]{Lemma}
\newtheorem{proposition}[theorem]{Proposition}
\newtheorem{corollary}[theorem]{Corollary}
\theoremstyle{remark}
\newcommand{\R}{\mathbb R}
\newcommand{\C}{\mathbb C}
\newcommand{\T}{\mathbb T}
\newcommand{\Z}{\mathbb Z}
\newcommand{\D}{\mathcal D}
\newcommand{\X}{\mathcal X}
\newcommand{\eps}{\varepsilon}
\newcommand{\la}{\lambda}
\newcommand{\dd}{\,d}
\newcommand{\av}[1]{\langle #1\rangle}
\newcommand{\Ran}{\operatorname{Ran}}
\newcommand{\Dom}{\operatorname{Dom}}
\newcommand{\sech}{\operatorname{sech}}
\newcommand{\Rea}{\operatorname{Re}}
\newcommand{\Nm}{N_{\rm M}}
\newcommand{\Ne}{N_{\rm E}}

\newcommand{\I}{\mathrm i}
\newcommand{\pair}{\chi_{\rm pair}}
\newcommand{\Ptr}{P_{\rm tr}}
\hypersetup{bookmarksdepth=2,pdfauthor={Zhiwu Lin and Hao Zhu}}
\begin{document}
\renewcommand{\S}{\ensuremath{\mathsection}}
\thispagestyle{plain}
\begin{center}
{\LARGE\bfseries Coalescence of magnetic islands\\[4pt]and Euler cat's eyes\par}
\medskip
{\large\bfseries I. Geometry, accessibility and unstable mode counts\par}
\medskip
{\large Zhiwu Lin\textsuperscript{1}\qquad Hao Zhu\textsuperscript{2}\par}
\smallskip
{\small
\textsuperscript{1}School of Mathematical Sciences, Fudan University, Shanghai 200433, China\par
\textsuperscript{2}School of Mathematics, Nanjing University, Nanjing, Jiangsu 210093, China\par
\href{mailto:zwlin@fudan.edu.cn}{\texttt{zwlin@fudan.edu.cn}}\qquad
\href{mailto:haozhu@nju.edu.cn}{\texttt{haozhu@nju.edu.cn}}\par}
\end{center}

\begin{abstract}
We prove linear instability under subharmonic and modulational
perturbations for periodic rows of magnetic islands and Euler
cat's eyes with exactly two interior stagnation points per period,
a common $C^1$ current or vorticity law, and suitable boundary
or asymptotic conditions.

Our proof combines geometric rigidity with a construction of
negative energy directions by cutting the translation mode at
the saddle. We determine the leading logarithmic cost of
approximating the resulting magnetic flux in $H^\sigma$,
$0\leq\sigma\leq1$. For Euler flows, we develop a relative Morse
index theory that accommodates sign-changing vorticity derivatives.

At every nontrivial Bloch phase, the Fadeev magnetic islands
admit exactly one growing mode at every positive amplitude.
The Kelvin--Stuart cat's eyes admit exactly two growing modes
for $0\leq\varepsilon\leq1/6$ and exactly one for $\varepsilon$
sufficiently close to one, uniformly in phase. We give a
variational criterion for the existence of the second mode at
intermediate amplitudes. We exclude growing co-periodic modes
for both families. The magnetic results extend to small islands
near a regular shear.

Finally, we demonstrate the importance of the common vorticity
law by constructing a spectrally stable Euler flow whose magnetic
counterpart is unstable.
\end{abstract}

\section{Introduction}\label{sec:intro}

\subsection{The physical question and the equations}\label{sec:modes}

One of the most striking features of a developing mixing layer
is the emergence of successively larger vortical structures.
A nearly periodic row of vortices forms through the roll-up of
the layer, and neighboring vortices subsequently pair, increasing
the characteristic length scale of the flow. A closely related
phenomenon occurs in a plasma current sheet containing a chain
of magnetic islands. The attraction between parallel currents
draws neighboring islands together and compresses the magnetic
field between them. In both settings, the first step toward the
formation of larger structures is the loss of the original
periodicity of the row.

\begin{figure}[htbp]
\centering
\begin{tikzpicture}[x=.91cm,y=1.04cm,>=stealth,font=\small]
\foreach \a in {0,6.283185}{
\begin{scope}[shift={(\a,0)}]
\fill[sea!10] plot[domain=0:360,samples=85,variable=\t] ({3.141593+.0349066*asin(cos(\t))},{2*ln(.6*sin(\t)+sqrt(1+.36*sin(\t)^2))}) -- cycle;
\foreach \r in {.42,.75,1}{
\draw[sea,thick] plot[domain=0:360,samples=85,variable=\t] ({3.141593+.0349066*asin(\r*cos(\t))},{2*ln(.6*\r*sin(\t)+sqrt(1+.36*\r*\r*sin(\t)^2))});}
\foreach \s in {-1,1}{
\draw[darkslate!70] plot[domain=0:360,samples=60,variable=\t] ({.01745329*\t},{\s*ln(1.82-.36*cos(\t)+sqrt((1.82-.36*cos(\t))^2-1))});}
\fill[darkslate] (3.14159,0) circle (1.7pt);
\end{scope}}
\foreach \a/\lab in {0/0,6.283185/2\pi,12.56637/4\pi}{
\draw[densely dashed,darkslate] (\a,-1.43)--(\a,1.43);
\fill[ochre] (\a,0) circle (2pt);
\node[below] at (\a,-1.46) {$\lab$};}
\draw[->,ochre,line width=1.4pt] (3.23,0)--(4.7,0);
\draw[->,ochre,line width=1.4pt] (9.34,0)--(7.87,0);
\end{tikzpicture}
\caption{Two cells of~\eqref{KS} at~$\eps=.36$. The outermost closed curves meet at saddles on the vertical cuts. Passing trajectories cross the cuts. Arrows indicate alternating displacements of the centers at the pairing phase.}
\label{fig:row}
\end{figure}
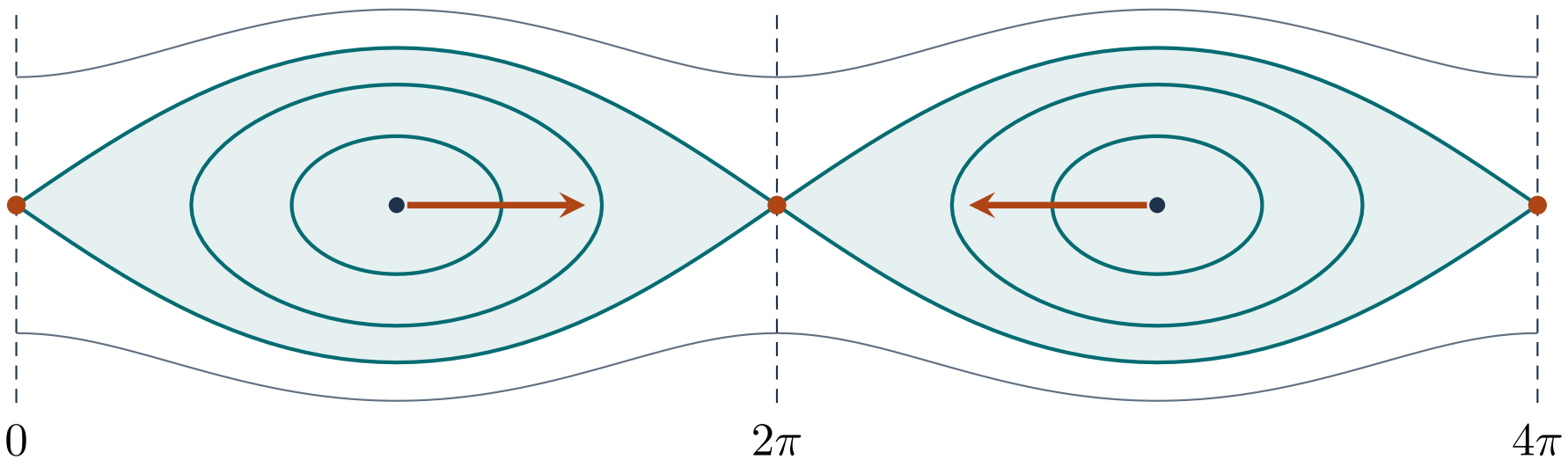

The simplest mechanism for breaking this periodicity is an
alternating displacement of neighboring cells, as illustrated
in Figure~\ref{fig:row}. Such a displacement doubles the period
and naturally favors pairwise coalescence. But what happens when
the row contains an odd number of cells, so that an alternating
displacement is impossible? More generally, can the row be
destabilized by a modulation whose wavelength is arbitrarily
large compared with the cell spacing? These questions concern
the onset of coalescence and arise even in the ideal equations,
before any merger or magnetic reconnection takes place.

A central observation of this paper is that the instability
mechanism can be understood in terms of relative translations
of neighboring cells. A rigid translation of the entire row
costs no energy. In the magnetic problem, we show that allowing
the cells to translate by different amounts and suitably
adjusting the surrounding field produces a decrease in energy
proportional to the sum of the squared differences between
neighboring displacements. This gives a common explanation for
pairing, instability on odd covers, and long-wave modulation.
The corresponding Euler problem presents an additional
difficulty. A negative energy direction alone need not imply
linear instability. We develop an index theory that exploits
the reflection symmetry of the equilibrium to overcome this
difficulty.

The connection between the two problems is particularly
transparent in two dimensions, where the same scalar function
can describe both a magnetic equilibrium and a steady Euler
flow. Their different dynamical constraints, however, can lead
to markedly different stability properties.

Consider the planar incompressible ideal magnetohydrodynamic system
\begin{equation}\label{MHD}
 \begin{cases}
 \partial_t v+v\cdot\nabla v+\nabla P=B\cdot\nabla B\,,\\
 \partial_t B+v\cdot\nabla B=B\cdot\nabla v\,,\\
 \nabla\cdot v=\nabla\cdot B=0\,.
 \end{cases}
\end{equation}
Here~$v$ is velocity, $B$ the magnetic field and~$P$ total pressure. Setting~$B=0$ gives the Euler equation. We consider the two equilibria
\begin{equation}\label{equilibria}
 (v_0,B_0)=
 \begin{cases}
 (0,\nabla^\perp\Psi)&\text{for ideal MHD},\\
 (\nabla^\perp\Psi,0)&\text{for Euler}.
 \end{cases}
\end{equation}

We work on a horizontal cylinder $\T\times\R$, $\T=\R/(2\pi\Z)$, or in a periodic channel $\T\times(y_-,y_+)$. At a wall both fields are tangent. A single real function $\Psi$ generates the two equilibria if
\begin{equation}\label{steady}
 -\Delta\Psi=G(\Psi),\qquad G\in C^1(\R),\qquad \Psi_x\not\equiv0.
\end{equation}
Here $\nabla^\perp\Psi=(\Psi_y,-\Psi_x)$. In the magnetic problem $\Psi$ is the flux function and $G(\Psi)$ the out-of-plane current. In Euler they are the streamfunction and vorticity. Indeed $\nabla^\perp\Psi\cdot\nabla G(\Psi)=0$, and the remaining force is a gradient by integration of the scalar law. For positive amplitude the common example of Fadeev, Kvabtskhava and Komarov~\cite{Fadeev} and Stuart~\cite{Stuart} is
\begin{equation}\label{KS}
 \Psi_\eps(x,y)=\log\frac{\cosh y+\eps\cos x}{\sqrt{1-\eps^2}},
 \qquad G(s)=-e^{-2s},\qquad 0\leq\eps<1 .
\end{equation}
For $0<\eps<1$ there is a center at $(\pi,0)$ and a saddle at $(0,0)$ modulo the period. Streamlines inside the separatrix close within a cell. Those above and below it pass from one cell to the next. At $\eps=0$ only the shear $(\tanh y,0)$ remains.

A normal mode grows like $e^{\la t}$ and satisfies the side condition
\begin{equation}\label{bloch}
 f(x+2\pi,y)=zf(x,y)
\end{equation}
on the horizontal lift, with $z=e^{2\pi\I\alpha}$ and $0\le\alpha<1$. The original period corresponds to $z=1$. We call $z=-1$ the pairing phase. It may support more than one growing mode. A reduced fraction $\alpha=j/m$ gives a disturbance on $m$ cells. For irrational $\alpha$, no nonzero disturbance in the fiber descends to a finite integer cover of the base row. Modulations on scales long compared with the spacing correspond to $\xi=\min(\alpha,1-\alpha)$ close to zero. We use \emph{coalescence instability} for the existence of a growing mode breaking the period of the row. The terminology describes the onset of clustering. In ideal MHD a smooth flow transports the magnetic flux by an area-preserving map, so a change of field-line connectivity would require additional physics or a loss of regularity.

\subsection{Observations, earlier results and present contributions}

\paragraph{Vortex pairing and magnetic coalescence.}
The cat's-eye geometry dates back to Kelvin's analysis of critical
layers~\cite{Kelvin}. Stuart~\cite{Stuart} subsequently constructed
the explicit family~\eqref{KS}, which connects a smooth shear layer
to a periodic array of concentrated vortices. Kelly~\cite{Kelly}
studied subharmonic instability in periodic shear layers, and
Pierrehumbert and Widnall~\cite{PWid} computed several instability
branches for the Stuart family, including the two-dimensional
pairing mode. The role of vortex pairing in the growth of mixing
layers was established experimentally by Winant and
Browand~\cite{Winant} and Brown and Roshko~\cite{BrownRoshko}.
The subsequent nonlinear evolution and merger of finite-size
vortices have also been extensively studied~\cite{Melander}.

Magnetic island coalescence has been observed in diverse plasma
environments, including solar current sheets~\cite{STEREO12}
and the Earth's magnetopause~\cite{MMS17}. An early theoretical
question was whether coalescence requires a minimum island size.
Using the ideal MHD energy principle~\cite{BFKK}, Finn and
Kaw~\cite{FinnKaw} suggested such a threshold, whereas the
numerical calculations of Pritchett and Wu~\cite{PW} found no
evidence for it. Bondeson~\cite{Bondeson} obtained a three-halves
power law for the pairing growth rate at small island width.
Related studies have addressed current concentration in ideal
MHD~\cite{Longcope93}, resistive tearing and reconnection
\cite{FKR,BiskampWelter}, and the effects of Hall and kinetic
physics~\cite{Hall06,Stanier15,Spatial23}.

\paragraph{Mathematical stability theory.}
Arnold's energy method~\cite{Arnold} and its extensions to fluid
and plasma equilibria~\cite{HMRW} provide a general framework for
stability under constraints imposed by material conservation laws.
For Kelvin--Stuart vortices, Holm, Marsden and Ratiu~\cite{HMR}
obtained stability conditions in a domain bounded by streamlines.
The choice of domain and perturbation class is essential, since
both affect the admissible variations of the equilibrium.

More recently, Liao, Lin and Zhu~\cite{LLZ} (LLZ) combined
Hamiltonian index theory~\cite{LZ,LZsep} with the spherical
representation of the Liouville equation to study the explicit
family~\eqref{KS}. They investigated co-periodic stability for
both systems and stated multi-periodic and modulational instability
for Euler flows, as well as double-periodic instability for
magnetic islands~\cite[Theorems~1.1--1.6]{LLZ}. Their nonlinear
magnetic stability result is conditional on the existence of a
global solution satisfying appropriate conservation, energy and
continuity properties. The instability of an odd number of
magnetic islands was left open~\cite[Remark~7.1]{LLZ}.

\paragraph{Beyond the explicit equilibria.}
A principal contribution of the present paper is to identify
geometric conditions under which coalescence instability holds
independently of the explicit form of the equilibrium.
Theorem~\ref{thm:main} establishes instability at every nontrivial
Bloch phase without any sign assumption on the derivative of the
current or vorticity law. In particular, it resolves the question
of odd-period instability in a substantially more general setting.
For the Fadeev islands, we further prove that the real unstable
dimension on an $m$-fold cover is exactly $m-1$ for every
$m\geq2$ and every positive amplitude. Thus no positive threshold
in island size is required for instability.

\paragraph{The explicit family revisited.}
Our analysis also resolves two difficulties in the arguments
of~\cite{LLZ}. At positive amplitude, the proposed first
eigenfunction in~\cite[Theorem~4.4(2)]{LLZ} lies outside the
relevant energy space. In Section~\ref{sec:localindex} we prove
that the first eigenvalue is strictly smaller than the proposed
value and recover the elliptic index directly in the physical
space. At zero amplitude, the magnetic test function used
after~\cite[(7.7)]{LLZ} violates a necessary trace condition
for accessibility. Consequently, the double-periodic magnetic
instability asserted in~\cite[Theorem~1.5(1)]{LLZ} holds for
$0<\eps<1$ but fails at $\eps=0$. We establish the corresponding
stability result in Section~\ref{sec:trace}.

For Euler flows, a further question concerns the number of
growing modes. The numerical results reported
in~\cite[\S6.2.2, Fig.~7]{LLZ} suggest that, as the amplitude
increases, the second growing mode disappears at $\alpha=1/3$
before it disappears at $\alpha=1/2$. We prove that this ordering
is impossible. At each fixed positive amplitude, the number of
growing modes is nonincreasing in $\alpha$ on $(0,1/2]$
(Theorem~\ref{thm:second}). Moreover, we establish the existence
of two growing modes uniformly in the nontrivial Bloch phase
for $0\leq\eps\leq1/6$, an interval containing both reported
transition values. Section~\ref{sec:twotest} examines the
sensitivity of the numerical predictions to spectral resolution.

\subsection{The general instability theorem}\label{sec:domain}

\paragraph{Hypotheses on the equilibrium.}
Let $\Psi$ be a real $C^2$ solution of~\eqref{steady}, up to the
walls when present, with bounded $\nabla\Psi$ and $a=G'(\Psi)$.
We assume that $\Psi$ has exactly two interior critical points
per period and impose the following additional conditions
according to the domain.

\begin{enumerate}[label=\textup{(\roman*)}]
\item \emph{Cylinder.}
At least one of the global extrema of $\Psi$ is unattained, and
\begin{equation}\label{tail}
 \lim_{|s|\to\infty}
 \int_s^{s+1}\int_0^{2\pi}|a(x,y)|\dd x\dd y=0 .
\end{equation}

\item \emph{Channel.}
The function $\Psi$ takes the same constant value $S$ on both
walls, and either $\Psi<S$ throughout the interior or $\Psi>S$
throughout the interior.
\end{enumerate}

On the cylinder, the condition on the global extrema is automatic
if one of the two critical points is known to be a saddle.
The decay assumption~\eqref{tail} requires only vanishing
$L^1$ mass on unit slabs at infinity, with no moment condition
on $a$ or prescribed nonzero limiting velocity.
In a channel, we impose no restriction on the number of
stagnation points on the walls.

\paragraph{Linearized equations.}
Set
\[
 p=\Psi_y,\qquad h=\Psi_x,\qquad
 D=p\partial_x-h\partial_y,\qquad T=-\Delta .
\]
We distinguish the transport differential expression $D$ from
its realizations $D_2$ in $L^2_z$ and $D_X$ in the energy space,
defined in Section~\ref{sec:transport}.

Fix a nontrivial Bloch multiplier $z=e^{2\pi\I\alpha}$,
$0<\alpha<1$. The spaces $L^2_z$ and $H^k_z$ consist of functions
in $L^2_{\rm loc}$ and $H^k_{\rm loc}$, respectively, on the
horizontal lift, satisfying~\eqref{bloch} and having finite
corresponding norm on one cell. We equip
\[
 X_z=H^1_z
\]
with the gradient norm. In a channel, we additionally require
zero trace on both walls in $X_z$ and take the Dirichlet
realization of $T$. Indeed, impermeability and tangency of the
perturbed field require constant wall traces, which necessarily
vanish for $z\ne1$.

For a normal mode with time dependence $e^{\la t}$, let $\psi$
and $f$ denote the perturbations of the velocity streamfunction
and magnetic flux, respectively. Linearizing about the magnetic
equilibrium in~\eqref{equilibria} gives
\begin{equation}\label{MHDmode}
 \begin{cases}
 \la f=D\psi\,,\\
 \la T\psi=D(T-a)f\,,
 \end{cases}
 \qquad (f,\psi)\in X_z\times X_z\,.
\end{equation}
Indeed, the linearization of $B\cdot\nabla(-\Delta\Psi)$ in the
curl equation is $D(Tf)-aDf$. Since $a=G'(\Psi)$ is invariant
along the equilibrium trajectories, $D(af)=aDf$ without requiring
a second derivative of $G$.

For the Euler equilibrium, let $\varphi$ and $\omega$ denote the
perturbation streamfunction and vorticity, respectively.
The linearized equations are
\begin{equation}\label{Eulermode}
 \begin{cases}
 (\la+D)\omega=aD\varphi\,,\\
 T\varphi=\omega\,,
 \end{cases}
 \qquad \varphi\in X_z,\quad \omega\in L^2_z\,.
\end{equation}
Both systems are understood in the distributional sense.

\paragraph{Counting growing modes.}
We call $\la$ a growing exponent if $\Rea\la>0$.
For each fixed multiplier $z$, let $\Nm$ and $\Ne$ denote the
numbers of \emph{positive real} growing exponents of the magnetic
and Euler systems, respectively, counted with complex geometric
multiplicity. When $a$ changes sign, we allow $\Ne=+\infty$
and do not exclude additional nonreal growing exponents.

Write $n^-$ for the negative index of a quadratic form.
The local magnetic energy form $\ell$, the closed space
$\mathcal R_z$ of accessible magnetic fluxes, and the Euler
energy form $q_z$ are defined in~\eqref{domain}--\eqref{forms}.
Throughout the paper, inner products and polarized forms are
linear in the first argument.

\begin{theorem}[Two stagnation points]\label{thm:main}
Under the above hypotheses, the following assertions hold.

\begin{enumerate}[label=\textup{(\roman*)}]
\item \emph{Geometric rigidity.}
The two critical points are a nondegenerate saddle and a
nondegenerate center. After translating the coordinates and,
if necessary, reversing the sign of $\Psi$, the saddle is at
$(0,0)$ and the center at $(\pi,0)$. The function $\Psi$ is
even in each variable and satisfies
\[
 \Psi_y>0\quad\text{for }y>0,\qquad
 \Psi_x<0\quad\text{for }0<x<\pi
\]
in the interior of the domain.

\item \emph{Instability and mode counts.}
For every $0<\alpha<1$, both equilibria are linearly unstable,
with
\[
 \Ne\ \geq\ n^-(q_z)\ \geq\
 \Nm=n^-(\ell|_{\mathcal R_z})\ \geq\ 1 .
\]
All growing magnetic exponents are real and semisimple.

\item \emph{Euler growth.}
For every compact interval $K\subset(0,1)$, there exists
$c_K>0$ such that, for each $\alpha\in K$, the Euler system
admits a positive real exponent $\la\geq c_K$.
If $a\geq0$, then
\[
 \Ne=n^-(q_z)
\]
for every $0<\alpha<1$, and all growing Euler exponents are
real and semisimple in the $L^2_z$ vorticity space.
\end{enumerate}
\end{theorem}

Reversing the sign of $\Psi$ replaces $G(s)$ by $-G(-s)$
and leaves $a$ unchanged. In particular, the instability
criterion and the index inequalities in~\textup{(ii)} require
no sign condition on $G'(\Psi)$. This generality is essential
for equilibria with sign-changing current or vorticity
derivatives, for which the usual positive weighted norm with
density $1/a$ is unavailable.

\subsection{More general rows and finite-energy perturbations}

The instability conclusions of Theorem~\ref{thm:main} extend
to a broader class of equilibria, possibly with more than two
stagnation points per period. We retain~\eqref{steady} and the
regularity and boundedness assumptions of
Section~\ref{sec:domain}, together with~\eqref{tail} on the
cylinder. In a channel, we require $\Psi$ to be constant on
each wall. We replace the assumptions on critical points and
global extrema by the following geometric conditions.

After translating the coordinates and, if necessary, replacing
$\Psi$ by $-\Psi$ and $G(s)$ by $-G(-s)$, assume that the
domain is symmetric about $y=0$ and
\begin{equation}\label{row}
 p(x,0)=0,\qquad p(x,y)>0
 \quad\text{in the open upper half of the domain}.
\end{equation}
In addition, require the midline trace $m(x)=\Psi(x,0)$
to satisfy at least one of the following conditions.

\begin{enumerate}[label=\textup{(\roman*)}]
\item \emph{Reflection symmetry.}
There exists a maximum point $c$ of $m$ such that $\Psi$ is
invariant under the reflection $S_c(x,y)=(2c-x,y)$.

\item \emph{Strict monotonicity.}
The function $m$ has a unique maximum and a unique minimum
per period and is strictly monotone on each of the two arcs
joining them.
\end{enumerate}

We call such an equilibrium a \emph{row}.
The first alternative allows additional critical points, while
the second implies the required reflection symmetry by
Lemma~\ref{lem:axis}. In either case, the vanishing of
$\Psi_y$ on the midline implies symmetry about $y=0$ by
uniqueness for the elliptic Cauchy problem. In particular,
the two wall values coincide in a channel.

For every row, conclusions~\textup{(ii)} and~\textup{(iii)}
of Theorem~\ref{thm:main} remain valid. For magnetic equilibria,
the instability criterion extends further to curved cuts and
unequal wall values under the hypotheses of
Theorem~\ref{thm:cut}.

The instability in individual Bloch fibers yields growing
modes on every $m$-fold cover with $m\geq2$ and growing
solutions of finite energy on the full plane or infinite strip.

\begin{corollary}[Multiple periods and finite energy]
\label{cor:plane}
Let $\Psi$ be a row as defined above. The following conclusions
hold for both the linearized ideal MHD and Euler systems.

\begin{enumerate}[label=\textup{(\roman*)}]
\item \emph{Multiple periods.}
For every integer $m\geq2$, the $m$-fold cover admits at least
$m-1$ linearly independent real growing modes arising from
nontrivial Bloch characters.

\item \emph{Finite-energy perturbations.}
On the full domain
\[
 \Omega=\R^2 \qquad\text{or}\qquad
 \Omega=\R\times(y_-,y_+),
\]
there exists a nonzero real solution of finite perturbation
energy satisfying
\[
 \|V(t)\|_{L^2(\Omega)}
 \geq e^{ct}\|V(0)\|_{L^2(\Omega)}
 \qquad (t\geq0)
\]
for some $c>0$. Here $V$ denotes the perturbation velocity
in Euler and the pair of velocity and magnetic field
perturbations in MHD. In the Euler case, the perturbation
vorticity also belongs to $L^2(\Omega)$ at every finite time.
\end{enumerate}
\end{corollary}

\subsection{Exact mode counts and the limits of the hypotheses}

\paragraph{Magnetic and Euler mode counts.}
For the explicit family~\eqref{KS}, the magnetic and Euler
problems share the same local energy form but have different
unstable dimensions. At every positive amplitude and every
nontrivial Bloch phase, the magnetic problem has exactly one
growing mode, whereas the Euler problem has either one or two.
Neither system admits growing co-periodic modes.

Table~\ref{tab:counts} summarizes the results of
Theorems~\ref{thm:counts}, \ref{thm:second}
and~\ref{thm:Msecond}, together with Corollary~\ref{cor:edge}.
Recall that $\xi=\min(\alpha,1-\alpha)$, with $\xi=1/2$
corresponding to pairing.

\begin{table}[htbp]
\centering
\caption{Numbers of growing modes per complex Bloch character
for~\eqref{KS}. All growing exponents are real and positive.
The small-amplitude and near-unit-amplitude counts hold uniformly
over all nontrivial phases. The last two rows give the general
classification at positive amplitude.}
\label{tab:counts}
\vspace{5pt}
\small
\renewcommand{\arraystretch}{1.25}
\begin{tabular}{@{}lcc@{}}
\hline
Regime & Magnetic modes & Euler modes\\
\hline
Co-periodic, $0\leq\eps<1$
  & $0$ & $0$\\
Nontrivial phase, $\eps=0$
  & $0$ & $2$\\
Nontrivial phase, $0<\eps\leq1/6$
  & $1$ & $2$\\
Nontrivial phase, $\eps$ sufficiently close to $1$
  & $1$ & $1$\\
\hline
$0<\eps<1$, $0<\xi<1/2$
  & $1$ & $1+{\bf1}_{\{\xi<\Theta(\eps)\}}$\\
$0<\eps<1$, $\xi=1/2$
  & $1$ & $1+\pair(\eps)$\\
\hline
\end{tabular}
\end{table}

\paragraph{The second Euler mode.}
For each fixed amplitude $0<\eps<1$, the existence of a second
growing Euler mode is governed by a variational threshold
$\Theta(\eps)\in[0,1/2]$, defined in~\eqref{phaseedge} and
continuous in $\eps$. For $0<\xi<1/2$, the second mode exists
if and only if
\[
 \xi<\Theta(\eps).
\]
At the pairing phase, the threshold alone does not determine
the count. The additional variational test $\pair(\eps)$
in Corollary~\ref{cor:edge} distinguishes the three possibilities
\[
\begin{array}{c|c|c|c}
 \Theta(\eps) & \pair(\eps)
 & \Ne\ \text{at pairing} & \dim\ker q_{-1}\\
 \hline
 <1/2 & 0 & 1 & 0\\
  1/2 & 0 & 1 & 1\\
  1/2 & 1 & 2 & 0
\end{array}
\]
In particular, when $\Theta(\eps)=1/2$, the second growing mode
may persist up to and including pairing or become neutral
precisely at pairing.

The dependence on phase and amplitude exhibits an important
asymmetry. At fixed amplitude, there is at most one phase
$0<\xi\leq1/2$ at which the Euler energy form has a nontrivial
kernel. At an interior crossing, the corresponding simple
energy eigenvalue has strictly positive derivative with respect
to $\xi$. At fixed nontrivial phase, the Euler count changes
at least once as $\eps$ increases from zero to one.
Whether this transition is unique in amplitude remains open.

\paragraph{Instability on multiple periods.}
The mode counts also determine the real unstable dimension
on finite covers. For the Fadeev islands, this dimension is
exactly $m-1$ on every $m$-fold cover at positive amplitude.
The corresponding Euler dimension is given by~\eqref{covercount}.
In particular, on three cells the two conjugate Bloch characters
already yield two independent real growing modes.
The contrast between instability at every nontrivial phase and
the absence of growing co-periodic modes reflects the discontinuous
change in the transport constraints at $z=1$.

\paragraph{The role of the hypotheses.}
Two examples illustrate the limitations of
Theorem~\ref{thm:main}.

First, the condition on the wall values cannot be dropped.
Section~\ref{sec:examples} gives a channel equilibrium with
exactly two interior critical points for which the common wall
level passes through the interior. The magnetic problem has
no growing mode at any nontrivial Bloch phase.

Second, the steady Euler equation alone does not require the
vorticity to take the same value on disconnected components
of a streamline level. Theorem~\ref{thm:bandrow} constructs
a smooth channel flow with one center and one saddle per period
and different vorticity laws on the two passing branches.
Its Euler spectrum in $L^2$ vorticity is purely imaginary for
every Bloch character, with fixed flux in the periodic case,
whereas its magnetic counterpart is unstable at every
nontrivial phase. Nevertheless, the linearized Euler group
is unbounded, with norm comparable to $1+|t|$ on every finite
cover by Corollary~\ref{cor:bandgrowth}. The example contains
a vorticity plateau and leaves open the case of strictly
positive vorticity derivatives on both branches.

\subsection{Main ideas and proof strategy}\label{sec:strategy}

The proof of Theorem~\ref{thm:main} rests on three main ideas.
First, we recover the geometry of the equilibrium from the
number of stagnation points. Second, we exploit the translation
symmetry of the equilibrium to construct accessible perturbations
of negative magnetic energy. Third, we develop a relative Morse
index theory that converts negative energy directions into
growing Euler modes. The two reflection symmetries obtained in
the first step play distinct roles in the subsequent analysis.

\paragraph{Geometric rigidity from two stagnation points.}
Rigidity results for steady Euler flows without stagnation
points are known in strips under suitable nonvanishing
conditions~\cite{HN}. Drivas and Nualart~\cite{DN} consider
domains foliated by noncontractible closed streamlines.
The presence of a cat's eye introduces a fundamentally different
geometry, with contractible and noncontractible streamlines
separated by a critical level. Our starting assumptions prescribe
neither the topology of these streamlines nor the nature of the
critical points.

The first difficulty is to establish reflection symmetry about
a horizontal line. In a channel, the ordering of the wall and
interior values allows us to initiate the moving plane method.
On the cylinder, however, the limiting velocities at both ends
may vanish, and a direct comparison of the two tails does not
locate the plane of symmetry.

The key observation is to compare the two ends at \emph{equal
values of the horizontally averaged streamfunction}.
A conserved quantity on horizontal slices then gives an
exponentially small difference between the squares of the
corresponding mean velocities. Combining this identity with
estimates on the decay of horizontal oscillations and lower
bounds on the outward velocities, we show that the midpoints
of opposite points on the same level converge to a common
height. This determines the limiting position of the moving
plane, even when both end velocities vanish.

The second reflection requires a different argument.
Once horizontal symmetry is established, the two critical
points divide the midline trace into two strictly monotone
arcs. An extremal midpoint of the sublevel arcs determines
a candidate vertical axis and gives a one-sided comparison
on the midline. We extend this comparison to the entire
domain by sliding one reflected half-strip vertically.
The resulting contact at zero shift forces reflection
symmetry. The Hopf lemma then yields the nondegeneracy of
both critical points.

\paragraph{From translation invariance to magnetic instability.}
Let $h=\Psi_x$. Translation invariance gives
\[
 (-\Delta-a)h=0 .
\]
The vertical reflection symmetry allows us to cut the periodic
translation mode along the line $x=0$ through the saddle.
Since $h$ vanishes on the cut, its restriction to one cell
extends to a function $h_{\rm c}\in X_z$ for every Bloch
multiplier $z$. Its energy remains zero, but its normal
derivatives match across the cut only when $z=1$.
Indeed, Green's identity gives
\[
 \ell[h_{\rm c}]=0,\qquad
 \ell(h_{\rm c},v)
 =(\bar z-1)\int h_x(0,y)\overline{v(0,y)}\dd y .
\]
Thus, whenever the second expression is nonzero, the energy
form on the span of $h_{\rm c}$ and $v$ has negative
determinant.

The main difficulty is \emph{dynamical accessibility}.
The magnetic energy principle requires both test functions
to belong to the closure of the range of the transport
operator $D$ in the energy space. The elementary identity
$D(-y)=h$ suggests a natural construction. On each passing
streamline, we add to $-y$ the height at which the streamline
intersects the cut. This correction is constant along the
streamline and enforces the required side traces. Its derivative
with respect to the streamline value, however, becomes singular
at the separatrix.

We overcome this difficulty by regularizing the primitive and
correcting the resulting trace error near the stagnation points,
where the equilibrium field is weak. The essential feature is
that the induced \emph{flux error} is small in $H^1$, even
though the displacement energy diverges. A second displacement,
localized on a regular portion of the cut, detects the derivative
mismatch. Both the error in the energy and the negative
contribution carry the factor $|z-1|^2$, allowing a uniform
construction as $z\to1$.

This argument also reveals a distinction between accessibility
and exact realizability. For a two-point row, the cut translation
belongs to the closure of the transport range but has no
finite-energy primitive in a nontrivial Bloch fiber.
Proposition~\ref{prop:price} quantifies this obstruction by
determining the leading logarithmic cost of approximation
in $H^\sigma$ for $0\leq\sigma\leq1$.

\paragraph{From the Euler dispersion operator to a self-adjoint family.}
Let $P_z$ be the orthogonal projection in $L^2_z$ onto
$\ker D_2$. The Euler energy form at zero frequency is
\[
 q_z[f]=\int|\nabla f|^2-\int a|(I-P_z)f|^2 .
\]
Since $P_zD=0$, this form agrees with the magnetic energy
on $\mathcal R_z$. Consequently,
\[
 n^-(q_z)\geq n^-(\ell|_{\mathcal R_z}).
\]
The central question is how to convert this static index
into a lower bound on the number of growing Euler modes.

For $\Rea\la>0$, put $Q_\la=\la(\la+D_2)^{-1}$. Since $a$
is constant along trajectories, multiplication by $a$ commutes
with the transport resolvent. The first equation
in~\eqref{Eulermode} therefore gives
$\omega=a(I-Q_\la)\varphi$. Substitution into $T\varphi=\omega$
yields the dispersion equation of Lin~\cite{Lin03,Lin04},
\[
 A_\la\varphi=0,\qquad A_\la=T-a+aQ_\la .
\]
See also the Birman--Schwinger formulation of Latushkin and
Vasudevan~\cite{LV}. A change of sign of a real determinant
detects only the parity of an index change. To count growing
modes even when the index changes by two, we seek a self-adjoint
family with the same kernels as $A_\la$ for real $\la>0$.

For real $\la>0$, taking the adjoint of $Q_\la$ reverses
the direction of transport. Reflection across the horizontal
midline has exactly the same effect. Indeed, $\Psi$ is even
in $y$, so $p$ is odd and $h$ is even. Thus the complex-linear
involution $Jf(x,y)=f(x,-y)$ satisfies $JD_2J=-D_2$.
Since $J$ leaves $x$ unchanged, it preserves the Bloch
multiplier even when $z$ is nonreal. Using $D_2^*=-D_2$ gives
\[
 JQ_\la J=\la(\la-D_2)^{-1}=Q_\la^* .
\]
Since $J$ commutes with $T$ and $a$, we obtain
$JA_\la J=A_\la^*$.

To see what this identity accomplishes, decompose $L^2_z$
into the even and odd subspaces in $y$. In this decomposition
$J=\operatorname{diag}(I,-I)$. The diagonal blocks of $A_\la$
are self-adjoint, while the two off-diagonal blocks are
negative adjoints of each other. Explicitly,
\[
 A_\la=
 \begin{pmatrix}
 A_{\la,e} & Z_\la\\
 -Z_\la^* & A_{\la,o}
 \end{pmatrix},
 \qquad
 JA_\la=
 \begin{pmatrix}
 A_{\la,e} & Z_\la\\
 Z_\la^* & -A_{\la,o}
 \end{pmatrix}.
\]
Here $Z_\la$ is the restriction of the skew-adjoint part
$\tfrac12 a(Q_\la-Q_\la^*)$ to odd functions and takes values
in the even subspace. Left multiplication by $J$ changes only
the sign of the odd equation. This makes the two couplings
adjoints of each other while preserving the kernel at each
$\la>0$. We thus obtain a family of
self-adjoint operator matrices on the common domain
$H_z^2\cap X_z$ within a single complex Bloch fiber.

\paragraph{A relative Morse index for Euler instability.}
The opposite signs of the leading diagonal blocks give
$JA_\la$ infinitely many positive and negative directions.
In the gradient metric on $X_z$, however, the reflected
equation is represented by a bounded self-adjoint operator
$B_\la=J+K_\la$ with $K_\la$ compact. We therefore measure
the negative subspace of $B_\la$ relative to the odd subspace,
the negative subspace of $J$, through the index of a Fredholm
pair.

As $\la$ runs from zero to infinity, $Q_\la$ varies between
the strong limits $P_z$ and $I$. Compactness of multiplication
by $a$ from $X_z$ to $L^2_z$ yields norm convergence of the
reflected family at both endpoints. At infinity the limit is
$J$, so the relative index is zero. At zero the limiting
quadratic form on $\varphi=\varphi_e+\varphi_o$ is
\[
 (B_0\varphi,\varphi)_{X_z}
 =q_z[\varphi_e]-q_z[\varphi_o].
\]
The positivity of $\Psi_y$ in the upper half of the domain
yields a ground state representation that excludes both
negative and neutral directions of $q_z$ in the odd subspace.
Thus the even negative directions contribute in full to the
relative index. Even null directions cannot reduce this
contribution for small positive $\la$.

A single finite-dimensional reduction computes the relative
index along the entire path. Each change in the index is
bounded in absolute value by the dimension of the kernel at
the crossing. Summing over positive real $\la$ gives
\[
 \Ne\geq n^-(q_z),
\]
even when $a$ changes sign, the negative index is even, or
the static form has a nontrivial kernel.

Section~\ref{sec:relneutral} relates this construction to the
finite-dimensional truncation used by Lin and Strauss~\cite{LS08}
in their study of Vlasov--Maxwell instability. The crossing
form in Proposition~\ref{prop:crossform} determines the
orientation of nondegenerate crossings and identifies the
eigenvectors that extend to Jordan chains. When $a\geq0$, a separate
self-adjoint reduction with spectral parameter $-\la^2$
gives the exact count. This reduction uses multiplication
by $\sqrt a$ and remains valid when $a$ vanishes.

\paragraph{Separating the first and second growing modes.}
For the explicit family~\eqref{KS}, fix $0<\eps<1$ and $z\ne1$.
The unrestricted elliptic form has exactly two negative directions.
The essential
question is how many survive the transport constraints.
The cut translation provides a useful reduction of this
problem. Its pairing with an arbitrary test function depends
on a single boundary moment,
\[
 \mathcal L_\eps f
 =\int_\R\frac{f(0,y)}{\cosh y+\eps}\dd y .
\]
The index formula for an accessible isotropic vector then gives
\[
 n^-(q_z)=1+n^-\big(q_z|_{\ker\mathcal L_\eps}\big),
\]
with analogous identities for the constrained magnetic forms.
Thus the first negative direction can be separated explicitly,
leaving a variational problem for the second.

For Euler, we decompose a test function on the cut cell into
its symmetric and antisymmetric parts about $x=\pi$.
The trapped-orbit projection is independent of the nontrivial
Bloch multiplier. The entire phase dependence enters through
the boundary relation between the two parts. After imposing
the boundary moment condition, the antisymmetric contribution
is nonnegative, and its cost scales as $\tan^2(\pi\xi)$ for
$0<\xi<1/2$.
This yields the monotonicity of the Euler count and the
variational threshold in Table~\ref{tab:counts}. At pairing,
the boundary relation degenerates and requires a separate
criterion.

For the magnetic problem, the vanishing of the average on
every trapped orbit provides an additional constraint.
Using the spherical representation of the explicit equilibrium,
we construct a signed measure from these orbit constraints
that annihilates the first spherical harmonics and has strictly
negative inverse elliptic energy. The resulting constrained
inequality eliminates the remaining negative direction.
The construction is particularly delicate for small islands,
when the trapped region shrinks and the limiting equatorial
measure has zero inverse elliptic energy.

\paragraph{Magnetic uniqueness beyond the explicit family.}
For general rows near a regular shear, the spherical
representation is unavailable. We instead exploit the limiting
geometry of the shrinking trapped region. After rescaling
across the islands, the vanishing orbit averages lead to an
Abel integral equation for the midline trace. Inverting this
equation forces the limiting trace to be odd about the center
of the cell, thereby excluding an additional negative
direction.

On the cylinder, a further difficulty arises from a bounded
solution of the limiting vertical equation at zero energy.
A weak limit alone cannot control this component. We retain
the energy inside the shrinking trapped region to obtain
the missing coercivity. This approach allows both the
equilibrium law and the sign of its derivative to vary.
The resulting estimate is also used in the companion
paper~\cite[Theorem~11.1]{PII} to compare optimized growth
rates at different wavelengths.

\subsection{Guide to the proofs}

Sections~\ref{sec:geometry}--\ref{sec:index} prove Theorem~\ref{thm:main}. The proof of Corollary~\ref{cor:plane} begins with finite covers at the end of Section~\ref{sec:index} and concludes with the finite-energy construction in Appendix~\ref{sec:packet}. Sections~\ref{sec:examples} and~\ref{sec:branches} examine the wall condition and the common vorticity law, respectively.

Sections~\ref{sec:counts} and~\ref{sec:order} establish the mode counts in Table~\ref{tab:counts}. At positive amplitude, formula~\eqref{KS} gives the geometry directly, so the magnetic proof can start with Propositions~\ref{prop:mag} and~\ref{prop:access}. For Euler, the positivity of~$a_\eps$ allows one to pass directly from Lemma~\ref{lem:ground} to Proposition~\ref{prop:rayE}. Neither count requires the transfer of magnetic fluxes in~\eqref{transfer}.

Table~\ref{tab:guide} lists the main results in order of appearance. Appendices~\ref{app:ends} and~\ref{app:equator} supply the estimates at the ends of the cylinder and on the sphere, respectively. 
\begin{table}[htbp]
\centering
\caption{Guide to the main results. Unless otherwise indicated, mode counts are per nontrivial Bloch character.}
\label{tab:guide}\vspace{5pt}
\small\renewcommand{\arraystretch}{1.2}
\begin{tabular}{@{}llr@{}}
\hline
Topic & Reference & Page\\ \hline
Streamline geometry & Theorem~\ref{thm:geometry} & \pageref{thm:geometry}\\
Magnetic instability from a cut & Theorem~\ref{thm:cut} & \pageref{thm:cut}\\
Logarithmic cost of approximating a cell translation & Proposition~\ref{prop:price} & \pageref{prop:price}\\
Lower bound on~$\Ne$ without a sign condition on~$a$ & Proposition~\ref{prop:Euler} & \pageref{prop:Euler}\\
Exact Euler count for~$a\geq0$ & Proposition~\ref{prop:rayE} & \pageref{prop:rayE}\\
\hline
A spectrally stable Euler flow with unequal passing laws & Theorem~\ref{thm:bandrow} & \pageref{thm:bandrow}\\
Linear growth of the Euler group norm & Corollary~\ref{cor:bandgrowth} & \pageref{cor:bandgrowth}\\
\hline
Mode counts for the explicit family & Theorem~\ref{thm:counts} & \pageref{thm:counts}\\
Two Euler modes for~$0\leq\eps\leq1/6$ & Section~\ref{sec:twotest} & \pageref{sec:twotest}\\
One Euler mode for~$\eps$ sufficiently close to one & Proposition~\ref{prop:large} & \pageref{prop:large}\\
Exclusion of growing co-periodic modes & Section~\ref{sec:periodic} & \pageref{sec:periodic}\\
Monotonicity of the Euler count for~$0<\alpha\leq1/2$ & Theorem~\ref{thm:second} & \pageref{thm:second}\\
One magnetic mode for~$0<\eps<1$ & Theorem~\ref{thm:Msecond} & \pageref{thm:Msecond}\\
Euler threshold, pairing and finite covers & Corollary~\ref{cor:edge} & \pageref{cor:edge}\\
Absence of magnetic growth at~$\eps=0$ & Section~\ref{sec:trace} & \pageref{sec:trace}\\
\hline
Magnetic mode count near a regular shear & Theorem~\ref{thm:regular} & \pageref{thm:regular}\\ \hline
\end{tabular}
\end{table}

\section{Rigidity from two stagnation points}\label{sec:geometry}

We need two reflections for different reasons. A vertical axis gives a cut where the horizontal translation vanishes. Reflection across the horizontal midline reverses transport and preserves each complex Bloch space. We find the midline first. Once the vertical ordering is known, the two critical points lie on that line and determine the horizontal order.

In this section~$\ell[v]=\int(|\nabla v|^2-a|v|^2)$ on the domain under consideration. Write~$M(y)=\av{\Psi(\cdot,y)}$ for the horizontal mean and put~$L=-\Delta-a$. Differentiation gives
\begin{equation}\label{Jacobi}
 Lh=Lp=0,\qquad h=\Psi_x,\quad p=\Psi_y\,.
\end{equation}
The equations hold weakly and give~$W^{2,r}_{\rm loc}$ regularity for every finite~$r$. In the unbounded case interior estimates and the bounds on~$a,\nabla\Psi$ give a uniform bound on~$\nabla^2\Psi$.

\begin{theorem}[Geometry of the eye]\label{thm:geometry}
Under the two-point assumptions of Theorem~\ref{thm:main}, orient the sign so that the supremum is unattained in the interior. After translations the two points, the signs of $h,p$ and the reflection axes are as in Theorem~\ref{thm:main}(i). Put $s_0=\Psi(0,0)$. For each value between the minimum and $s_0$ there is one contractible regular circle in the quotient. For each value between $s_0$ and the common end or wall value there are exactly two regular circles, each of winding number one up to orientation. The critical level $s_0$ consists of the two separatrix arcs and their common saddle.
\end{theorem}

The first comparison uses the elliptic equation alone to order the values on each vertical line. Once all critical points lie on the midline, we can use their number to compare values at different abscissas. An ordinary moving plane in $x$ has no boundary from which to start, since $x$ is periodic.

\subsection{The ends of the cylinder}

The first issue is whether a reflection comparison can start arbitrarily far from the critical points. Both end velocities may tend to zero. The following estimates separate the decay of the horizontal oscillation from that of the mean velocity.

\begin{lemma}\label{lem:tail}
Under the regularity and boundedness assumptions of Section~\ref{sec:domain} on the cylinder, including~\eqref{tail}, we have~$h\in H^2$ on the base cylinder and for some~$c>0$,
\begin{equation}\label{flat}
 |h|+|\nabla h|+|\Psi-M|+|p-M'|\leq C e^{-c|y|}\,.
\end{equation}
At any end with a uniform limit~$L_*\in\R\cup\{+\infty\}$ strictly above the values on that tail, the outward derivative is eventually positive. For each fixed profile and every~$\beta>0$ it is bounded below there by~$c_\beta e^{-\beta |y|}$.
\end{lemma}

For clarity, the choices of exponents are as follows. Once $c$ in~\eqref{flat} is fixed, the inverse comparison below uses $0<\beta<2c/3$. The scalar argument in Appendix~\ref{app:ends} then takes $0<\delta<\min\{\beta/2,c/3\}$. The constants in this comparison need not be uniform over profiles.

The two decay scales are worth distinguishing. On the horizontal mean-free space the Laplacian has a gap, and the slab bound on $a$ makes the potential a small form perturbation far out. The mean speed, on the other hand, obeys a scalar second order equation with a small coefficient and exponentially small forcing. A priori the speed could be of the same order as the forcing. To exclude this possibility at a finite upper limit $L_*$ use $G(L_*)=G'(L_*)=0$ and $L_*-\Psi>0$. Their combination gives, with $N=L_*-M$ and arbitrarily small $\sigma>0$, the estimate $|N''|\le \sigma^2 N$ on a sufficiently distant tail. In particular $N$ cannot decay at the rate of the oscillation.

The details, including the case of an infinite end value, are in Appendix~\ref{app:ends}.

\begin{proposition}\label{prop:geometry}
Suppose that the profile satisfies the equation and the regularity and boundedness conditions of Section~\ref{sec:domain}, including~\eqref{tail} on the cylinder. If the profile on the cylinder has a critical point, has uniform limits at both ends in the extended reals, and does not attain its supremum, then the limits agree. After a vertical translation the profile is even in~$y$ and~$p>0$ for~$y>0$. In a channel the same symmetry and strict inequality in the interior hold about the midpoint of the walls if both wall values are equal and exceed all interior values.
\end{proposition}

\begin{proof}
\emph{The comparison in a channel.}
Translate the walls to $y=\pm b$. For $0<s<b$ define
\[
 W_s(x,y)=\Psi(x,y)-\Psi(x,2s-y),\qquad s<y<b .
\]
Then $W_s=0$ at $y=s$ and $W_s>0$ at $y=b$ by the wall ordering. The common law gives $-\Delta W_s=c_s W_s$, where $c_s$ is the divided difference of $G$ between the two stream values. The range of $\Psi$ is an interval, so $|c_s|\le\|a\|_\infty$. The negative part vanishes at both boundaries. Testing and using the vertical Poincar\'e inequality gives
\[
 \|\nabla W_s^-\|_2^2\le \|a\|_\infty(b-s)^2\|\nabla W_s^-\|_2^2 .
\]
This starts the comparison near $b$. At a first limiting position $s>0$, the upper boundary inequality excludes equality. Harnack gives strict positivity in the interior. Hopf gives $2p(x,s)>0$ uniformly in $x$, allowing the plane to move further on a thin strip next to its lower edge. On the compact remainder strict positivity persists. This rules out a positive stopping height. Passing to $s=0$ and repeating from below gives equality. This is the moving plane argument of~\cite{GNN} on a periodic strip.

\emph{Unequal limits on the cylinder would exclude all stagnation points.}
On the cylinder, let~$L_\pm$ be the two limits. Their maximum is the supremum. If they differ, arrange by reflection that~$L_+>L_-$. Lemma~\ref{lem:tail} gives~$p>0$ far up the cylinder. For~$y>s$ put
\begin{equation*}
 W_s(x,y)=\Psi(x,y)-\Psi(x,2s-y)\,.
\end{equation*}

The difference satisfies~$-\Delta W_s=c_s W_s$ with~$|c_s|\leq\|a\|_\infty$ by divided differences. For large~$s$ we have~$W_s>0$. If both points are on the upper tail use monotonicity. Outside that tail the supremum is strictly below~$L_+$, so the comparison holds there as well. On compact intervals of~$s$ it remains strict for all sufficiently large~$y$ by~$L_+>L_-$. Thus the plane can move down through every finite height. Indeed, at any first stopping height the difference is nonnegative, solves a linear equation with bounded coefficient and is positive far out. Harnack gives strict positivity inside, and Hopf's lemma gives a positive boundary derivative uniformly in~$x$. These estimates permit a further move near the boundary and on the remaining compact strip. This contradiction proves the comparison for all~$s$. Hopf gives~$2p(x,s)>0$ everywhere, contradicting the existence of a critical point.

\emph{Locating a plane when the limits agree.}
Equality of limits by itself does not start a comparison. If the reflected point is on the opposite tail, both values can be arbitrarily close to the same limit. We will compare the heights at which a common value is reached and show that their midpoint approaches a finite number independent of $x$.

The common limit~$L$ now exceeds all values of~$\Psi$. By Lemma~\ref{lem:tail} both outward derivatives eventually have strict positive signs. We locate the limiting plane by matching equal heights of the streamfunction. Let~$F'=G$. The identity
\begin{equation}\label{slicenergy}
 H=\av{\tfrac12 p^2-\tfrac12 h^2+F(\Psi)}
   =\tfrac12 M'(y)^2+F(M(y))+O(e^{-2c|y|})
\end{equation}
follows by testing~\eqref{steady} with~$p$ on horizontal slices for the conservation of~$H$. This conservation law needs only~\eqref{steady} and periodicity. For the error use~\eqref{flat}, the zero means of the deviations and the bound on~$F''$ on the range. Here~$c$ is as in~\eqref{flat}.
Use $\lambda$ for a stream value and reserve $s$ for the height of the moving plane. For $\lambda\uparrow L$ define inverse heights $t_\pm(\lambda)>0$ by $M(\pm t_\pm(\lambda))=\lambda$ on the two tails. Put~$T_*=\min(t_+,t_-)$ and~$b_\pm=\pm M'(\pm t_\pm)$. By~\eqref{slicenergy},
\begin{equation*}
 |b_+^2-b_-^2|\leq C e^{-2cT_*}\,.
\end{equation*}
Fix~$0<\beta<2c/3$. The speed at the smaller inverse height is at least~$c_\beta e^{-\beta T_*}$ by Lemma~\ref{lem:tail}. Hence both speeds satisfy this lower bound with a smaller constant, and
\begin{equation*}
 \left|\frac{d}{d\lambda}(t_+-t_-)\right|
 =\frac{|b_+^2-b_-^2|}{b_+ b_-(b_++b_-)}
 \leq C_\beta e^{-(2c-3\beta)T_*}\,.
\end{equation*}
This is integrable up to~$L$. For infinite~$L$ use~$T_*\geq c_1\lambda-C$ by bounded velocity. Write~$2s_*$ for the limiting difference. Replacing the means by~$\Psi(x,\cdot)$ changes each inverse by~$o(1)$ uniformly in~$x$. Indeed for any fixed positive height increment the increase along the tail dominates the oscillation in~\eqref{flat}. Thus the midpoints of opposite points with equal values converge uniformly to~$s_*$.

\emph{Completion of the slide.}
For all sufficiently large~$s$ the reflected difference~$W_s$ is positive. If the reflected point is on the upper tail use monotonicity. On a fixed middle strip use the strict gap between the maximum on that strip and~$L$. For~$r=2s-y$ far down the other tail let~$u$ be the upper height with~$\Psi(x,u)=\Psi(x,r)$. Then~$y-u=2s-(r+u)=2(s-s_*)+o(1)$ as~$r\to-\infty$, uniformly in~$x$. This gives the remaining comparison. It also gives positivity for large~$y$, uniformly on compact intervals of~$s>s_*$. The preceding stopping argument applies down to~$s_*$ and gives~$W_{s_*}\geq0$ and~$p(x,s)>0$ for~$s>s_*$. For the profile reflected in~$y$ the limiting plane has height~$-s_*$. The resulting opposite comparison proves symmetry.

\end{proof}

\paragraph{Why no end limits were assumed.}
If the critical set is compact, the two limits in Proposition~\ref{prop:geometry} are automatic. Indeed by~\eqref{flat} it suffices to consider~$M$. If its upper and lower limits on a tail differed, three arbitrarily late successive sections could be chosen with the value on the middle section uniformly higher than on either outer section. The maximum on this strip would be an interior critical point. In particular, for two critical points of which one is not a local extremum, one global extremum is unattained. Choose the sign so that this is the supremum.

\subsection{A vertical axis through the highest point of the midline trace}

Here the comparison uses a shift in $y$ to implement a reflection in $x$. It is important that the shift is removed only after obtaining an inequality everywhere. A single point of contact on the midline can then be used as an interior point of the full reflected problem.

We shall use uniqueness from an open set for linear elliptic equations with bounded potential, recalled in Appendix~\ref{app:ends}. It implies evenness whenever~$p(x,0)=0$ on a symmetric strip. Indeed~$\Psi(x,y)-\Psi(x,-y)$ has zero Cauchy data there. If~$p>0$ in the open upper half, the common end value~$s_\infty$ is strictly above every interior value. On the cylinder this follows from monotonicity and~\eqref{flat}, and in a channel~$s_\infty$ denotes the wall value.

\begin{lemma}\label{lem:axis}
Suppose~$p(x,0)=0$, $p>0$ in the interior above the midline, and~$m(x)=\Psi(x,0)$ has a unique maximum and a unique minimum per period with strict monotonicity on the two arcs between them. Then the two extrema are antipodal and the vertical lines through them are reflection axes of~$\Psi$.
\end{lemma}

\begin{proof}
\emph{Order on the midline.}
Place the maximum at zero and the minimum at~$d\in(0,2\pi)$. For each intermediate value~$s$, write~$\{m<s\}=(l(s),r(s))$ on this cell. The midpoints~$M_s=(l(s)+r(s))/2$ extend continuously to the extremal values with limits~$d,\pi$. They all lie strictly between~$d/2$ and~$d/2+\pi$. Put~$t=\max_s M_s$. For~$0<\theta<\pi$,
\begin{equation*}
 \cos(t-\theta-M_s)-\cos(t+\theta-M_s)=2\sin(t-M_s)\sin\theta\geq0\,.
\end{equation*}
Membership of~$t+\theta$ in a sublevel arc therefore implies membership of~$t-\theta$. It follows that~$m(t+\theta)\geq m(t-\theta)$.

The choice of the \emph{outermost} midpoint imposes one order for all levels at once. The one-dimensional argument uses no critical point theory beyond monotonicity on two arcs. The elliptic equation enters in the next step, which makes that order rigid.
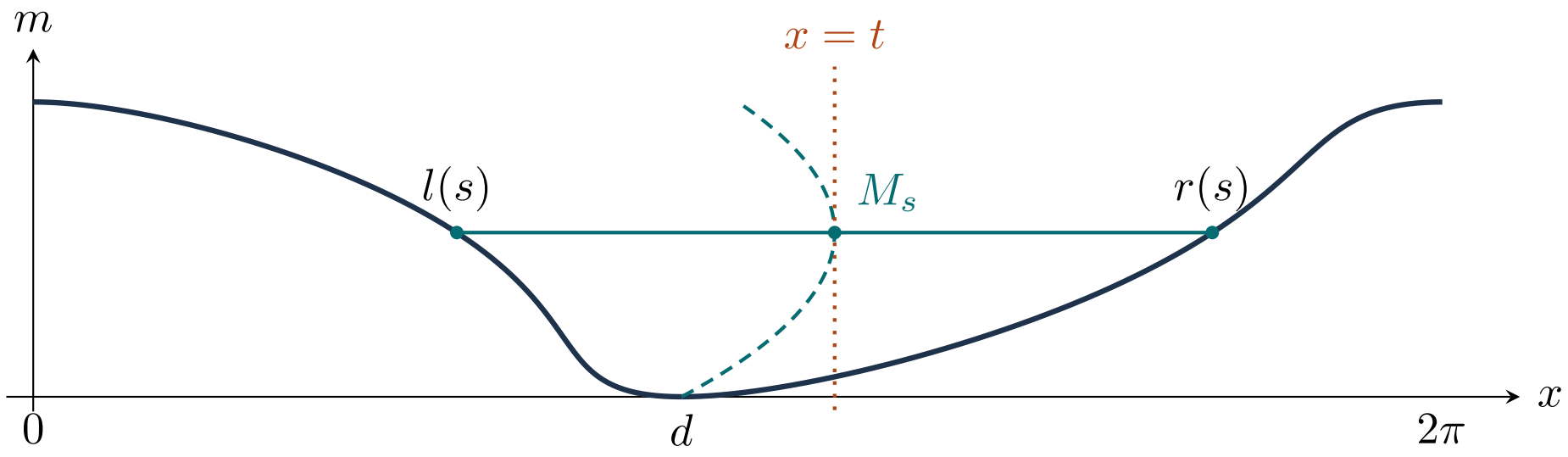
\begin{figure}[htbp]
\centering
\begin{tikzpicture}[x=1.75cm,y=1.15cm,>=stealth,font=\small]
\draw[->](-.12,0)--(6.63,0) node[right]{$x$};
\draw[->](0,-.1)--(0,2.36) node[above]{$m$};
\draw[darkslate,very thick] plot[domain=0:180,samples=80,variable=\v] ({3.14159+.55*sin(\v)^2-.125*(1+cos(\v))-.01745329*\v},{1-cos(\v)});
\draw[darkslate,very thick] plot[domain=0:180,samples=80,variable=\v] ({3.14159+.55*sin(\v)^2-.125*(1+cos(\v))+.01745329*\v},{1-cos(\v)});
\draw[sea,thick,densely dashed] plot[domain=0:180,samples=80,variable=\v] ({3.14159+.55*sin(\v)^2-.125*(1+cos(\v))},{1-cos(\v)});
\draw[ochre,dotted,thick](3.574,-.09)--(3.574,2.24) node[above]{$x=t$};
\draw[sea,thick](1.889,1.114)--(5.258,1.114);
\foreach \x in {1.889,5.258,3.574}{\fill[sea](\x,1.114)circle (1.5pt);}
\node[above] at (1.889,1.14){$l(s)$};
\node[above] at (5.258,1.14){$r(s)$};
\node[above right,sea] at (3.594,1.14){$M_s$};
\node[below] at(2.89,0){$d$};
\node[below] at(6.28,0){$2\pi$};
\node[below] at(0,0){$0$};
\end{tikzpicture}
\caption{The midpoints of the sublevel intervals for a candidate trace. Here an interior level realizes the largest midpoint. The two endpoint cases give derivative contact. The drawing precedes the elliptic comparison, which forces the dashed curve to be vertical.}
\label{fig:midpoints}
\end{figure}

\emph{Propagation off the midline.}
To propagate this order, compare
\begin{equation*}
 Z_\tau(\theta,y)=\Psi(t+\theta,y+\tau)-\Psi(t-\theta,y),
 \qquad 0<\theta<\pi,\quad y>0\,,
\end{equation*}
with both heights in the domain. On the cylinder the comparison holds above some fixed height for all~$\tau\geq\tau_0>0$. The gain over the first~$\tau_0$ dominates the horizontal oscillation by Lemma~\ref{lem:tail} with~$\beta<c$. On bounded heights large shifts work by uniform convergence to~$s_\infty$. In a channel the comparison starts as~$\tau\uparrow b$ by the strict gap between the wall and midline values. The bottom comparison is strict because the increment from height $0$ to $\tau$ strengthens the circle inequality. On $\theta=0$ the two abscissas coincide, while on $\theta=\pi$ they agree modulo $2\pi$. Both side inequalities are thus strict by vertical monotonicity. At the channel top the first value is the wall maximum and the second is interior. For the cylinder the comparison far out was uniform for shifts bounded below. On the remaining rectangle $Z_\tau$ satisfies a homogeneous elliptic equation with bounded divided difference. A first stop at positive shift would give strict positivity inside by Harnack's inequality. Compactness on the remaining rectangle then allows a smaller shift. Thus~$Z_0\geq0$, also for negative heights by evenness.

\emph{Contact at zero shift.}
If the largest midpoint comes from an intermediate level, its endpoints give an interior zero of~$Z_0$ at height zero. If~$t=d$ or~$t=\pi$, the inward derivative of~$Z_0$ at height zero vanishes on the side~$\theta=0$ or~$\theta=\pi$, respectively. Harnack's inequality in the first case and the Hopf lemma in the second give~$Z_0\equiv0$. Reflection fixes each of the two unique extrema. They therefore occupy the two fixed points of the reflection.
\end{proof}

In particular, after Proposition~\ref{prop:geometry}, two interior critical points give precisely the two monotonicity arcs of the lemma. The midline function is nonconstant since constant Cauchy data would give~$h=0$ by uniqueness. If instead all critical points lie on the two fixed lines of a reflection in~$x$, there are again precisely two. For a row with more critical points we will only use a reflection through a global maximum of~$m$.

\begin{corollary}\label{cor:morse}
Under the assumptions of Lemma~\ref{lem:axis}, the two critical points are nondegenerate. The maximum of~$m$ is a saddle of~$\Psi$ and the minimum is a center.
\end{corollary}
\begin{proof}
With the maximum at zero we have~$h(x,0)\leq0$ on~$(0,\pi)$ and~$h=0$ on both vertical sides. Test~$Lh=0$ with~$h_+$ on the upper half of this strip. It has zero trace on the boundary and finite~$H^1$ norm by~\eqref{flat} or the wall condition. Thus~$\ell[h_+]=0$ there. For interior tests~$v$ the positive solution~$p$ gives
\begin{equation*}
 \int (|\nabla v|^2-a|v|^2)=\int p^2|\nabla(v/p)|^2\,.
\end{equation*}
Approximation and restriction of the right side to compact subsets show that~$h_+/p$ is constant, hence zero by a side trace. By reflection in~$y$ and Harnack, $h<0$ in the entire open strip. Hopf's lemma gives~$h_x(0,0)<0<h_x(\pi,0)$ and~$p_y(x,0)>0$. The mixed derivative vanishes on the midline.
\end{proof}

\begin{proof}[Completion of Theorem~\ref{thm:geometry}]
After the first reflection every interior zero of the field lies on $y=0$. Hence the two zeros of $m'$ separate two strictly monotone arcs. Lemma~\ref{lem:axis} and Corollary~\ref{cor:morse} give both axes and the derivative signs. In the upper half a level $s$ below the end value is a single graph over each component of $\{x:m(x)<s\}$ by $p>0$. For $s<s_0$ above the minimum there is one proper interval. The graph and its reflection meet smoothly at its two endpoints since $h\ne0$ there. For $s>s_0$ the interval fills the circle and the two graphs are disjoint. At equality the endpoints meet at the saddle, whose two crossing directions follow from the Hessian. This proves the description of the levels and Theorem~\ref{thm:main}(i).
\end{proof}

\section{The Hamiltonian index and the magnetic displacement}\label{sec:cut}

A common translation of all the islands costs no potential energy. To test a relative translation, we cut the periodic translation along a line of zeros and give successive cells different phases. The resulting flux still has zero energy, but now its normal derivative has a jump. A small displacement of the exterior field couples to this jump and lowers the energy.

The jump must pair with an admissible flux, and the cut translation itself can require infinite kinetic energy. We address these issues separately. First we identify the range closure on which to count negative directions. Section~\ref{sec:choose} shows that the translation lies in this closure, constructs a test detecting the jump and realizes a negative direction with finite cost. Section~\ref{sec:relative-motion} compares the motions of different cells. Proposition~\ref{prop:price} gives the cost of approximating the translation itself. Section~\ref{sec:iso} isolates the underlying index argument and gives two applications.

\subsection{An index theorem for separable Hamiltonian systems}\label{sec:abstract}

Both mode problems will involve a self-adjoint energy on one space and a transport map from another. The energy is tested only on the closure of the image of that map. We give the version of the separable Hamiltonian principle~\cite{LZ,LZsep} needed here, including the operator domains and the count above a prescribed rate. The spaces are complex, as required for one Bloch character.

\begin{theorem}\label{thm:block}
Let~$B:\Dom B\subset V\to U$ be closed and densely defined between Hilbert spaces. Let~$M=I-K$ on~$U$, where~$K=K^*$ is compact, $K U\subset\Dom B^*$ and~$B^*K:U\to V$ is compact. On~$U\oplus V$ set
\begin{equation}\label{blockgen}
 \mathcal A=\begin{pmatrix}0&B\\-B^*M&0\end{pmatrix},
 \qquad \Dom\mathcal A=\Dom B^*\oplus\Dom B .
\end{equation}
Write~$n^-$ for the maximal dimension of a strictly negative subspace. The closed lower bounded form~$d[v]=(MBv,Bv)$ on~$\Dom B$ represents the self-adjoint operator
\begin{equation}\label{blockdom}
 S=B^*MB,\qquad
 \Dom S=\{v\in\Dom B: MBv\in\Dom B^*\}=\Dom(B^*B).
\end{equation}
The spectrum of~$\mathcal A$ in~$\Rea\la>0$ consists of positive semisimple eigenvalues. For~$\la>0$ their eigenspaces are parametrized by
\begin{equation}\label{blockcorr}
 Sv=-\la^2v,\qquad (u,v)=(\la^{-1}Bv,v).
\end{equation}
Writing~$N(>\rho)$ for the total multiplicity above~$\rho\geq0$, we have
\begin{equation}\label{threshold}
 N(>\rho)=n^-(d+\rho^2\|\cdot\|_V^2),\qquad
 N(>0)=n^-\big(M|_{\overline{\Ran B}^{\,U}}\big).
\end{equation}
The restriction on the right is a restriction of forms. If growth occurs, the square of the largest exponent is~$\max_{v\in\Dom B\setminus\{0\}}-d[v]/\|v\|_V^2$.
\end{theorem}

\begin{proof}
Write~$\mathcal A=\mathcal J\operatorname{diag}(M,I)$ with~$\mathcal J$ given by~\eqref{blockgen} at~$M=I$. Since~$B^*K$ is bounded,
\[
 |(KBv,Bv)|\leq\|B^*K\|\|Bv\|\|v\|
 \leq\tfrac12\|Bv\|^2+C\|v\|^2 .
\]
After a shift the form norm is equivalent to the graph norm. The representation theorem for closed forms~\cite[Chap.~VI, Section~2]{Kato} and the definition of the adjoint give~\eqref{blockdom}, since~$KBv\in\Dom B^*$. Likewise~$\Dom(B^*M)=\Dom B^*$. The block operator~$\mathcal J$ is skew-adjoint by testing the two components separately and using~$B^{**}=B$. Its bounded compact perturbation~\eqref{blockgen} is a closed group generator. The resolvent identity and analytic Fredholm theorem give discreteness and finite algebraic multiplicity in the right half-plane, with invertibility for sufficiently large positive real parameter.

Elimination of~$u$ for~$\la\ne0$ gives~\eqref{blockcorr} in both directions. In particular~$\la^2$ is real. If~$(u_2,v_2)$ is a second chain vector after~$(u_1,v_1)$ at~$\la>0$, then~$Bv_2=\la u_2+u_1\in\Dom B^*$. Elimination yields
\[
 (S+\la^2)v_2=-2\la v_1 ,
\]
contradicting self-adjointness upon pairing with~$v_1$.

Transport by~$B$ is injective on a strictly negative subspace of~$d$. Conversely a basis of any finite-dimensional negative subspace of the range closure can be approximated in~$U$ by range vectors while preserving the negative definiteness of its Gram matrix. Lifting the approximating vectors gives equality of the indices. They are finite since~$K$ is compact. The spectral theorem identifies the negative form index with the dimension of the negative spectral space of~$S$, which therefore consists of eigenvectors. Applying the same observation to~$S+\rho^2$ proves the threshold formula and the maximum principle.
\end{proof}

\subsection{The magnetic energy space}
\label{sec:transport}

The following spaces will also enter the Euler problem. Let~$P_z$ denote orthogonal projection in~$L^2_z$ onto the kernel of~$D_2$. Write
\begin{align}
 \D_z&=\{\chi\in X_z:D\chi\in X_z\},\qquad
 \mathcal R_z=\overline{\{D_X\chi:\chi\in\D_z\}}^{X_z},\label{domain}\\
 \ell[f]&=\int\big(|\nabla f|^2-a|f|^2\big),\qquad
 q_z[f]=\int\big(|\nabla f|^2-a|(I-P_z)f|^2\big)\,.\label{forms}
\end{align}
All integrals are over a physical cell unless otherwise specified. We also use~$\ell$ on single cells without prescribing a multiplier. The kernel of a form is the null space of its polarized form.

The translates of a cell bounded by~$x=d(y)$ and~$x=d(y)+2\pi$ give the same integrals of periodic densities as rectangular cells. On each horizontal slice,
\begin{equation}\label{gap}
 \xi\|v\|_2\leq\|v_x\|_2,\qquad
 \xi=\min(\alpha,1-\alpha)\,,
\end{equation}
by the frequencies~$k\in\alpha+\Z$. Put~$u=(p,-h)$. Its complete flow preserves area, commutes with horizontal period shifts and preserves~$\Psi$. Composition with the lifted flow gives a unitary group on~$L^2_z$. Strong continuity follows first on smooth functions compactly supported in height by bounded displacement and then by density. Its skew-adjoint generator is~$D_2$ with domain
\begin{equation*}
 \Dom D_2=\{v\in L^2_z:u\cdot\nabla v\in L^2_z\text{ in distributions}\}\,.
\end{equation*}
Indeed if the distributional derivative is~$g$, testing against inverse translates along the flow gives~$v\circ\Phi_t-v=\int_0^t g\circ\Phi_s\dd s$ in~$L^2_z$, where~$\Phi_s$ denotes the flow. Compact interior tests stay away from channel walls on bounded time intervals and the transported tests can be approximated in~$C^1$. Differentiation against tests gives the converse. Bounded functions of~$\Psi$ commute with the group and with~$P_z$. In particular~$P_zD_2 v=0$ for~$v\in\Dom D_2$.

The same differential expression has a second realization. Define $D_X\chi=D\chi$ in $X_z$ on the domain $\D_z$ from~\eqref{domain}. Closedness follows from distributional convergence, and its graph norm is equivalent to~$\|\nabla v\|_2+\|\nabla Dv\|_2$. For the closure of its range in~$X_z$ we have
\begin{equation}\label{inclusion}
 \mathcal R_z\subset X_z\cap\ker P_z,\qquad q_z|_{\mathcal R_z}=\ell|_{\mathcal R_z}\,.
\end{equation}

Lemma~\ref{lem:graphdensity} in Appendix~\ref{app:operators} proves that smooth interior tests are dense in $\D_z$ in the graph norm of $D_X$. This lets us test the mode equations against any $\chi\in\D_z$. The inclusion~\eqref{inclusion} need not be an equality. An example occurs already at zero island width in Section~\ref{sec:trace}.
\subsection{The magnetic index}

The map~$j:X_z\to L^2_z$ denotes inclusion. Both~$aj$ and~$|a|^{1/2}j$ are compact. On bounded strips this follows from Rellich's theorem. On the ends the unit slab estimate in Appendix~\ref{app:ends} has a coefficient tending to zero by~\eqref{tail}. Summing and using~\eqref{gap} makes the tail operator norm arbitrarily small. It follows in particular that~$\ell$ and~$q_z$ are compact perturbations of the squared gradient norm, with finite negative index and finite nullity.

\begin{proposition}\label{prop:mag}
All growing magnetic exponents are real and semisimple. Their count and, when~$\Nm>0$, the largest exponent are given by
\begin{align}
 \Nm&=n^-(\ell|_{\mathcal R_z})\leq n^-(q_z)\,,\label{magindex}\\
 \gamma_{\rm M}^2&=\max_{0\ne\chi\in\D_z}
 \frac{-\ell[D\chi]}{\|\nabla\chi\|_2^2}\,.\label{magRayleigh}
\end{align}
\end{proposition}

\begin{proof}
Write the velocity streamfunction as~$\la\chi$. The induction equation in~\eqref{MHDmode} gives~$f=D\chi$. Thus~$\chi\in\D_z$ and the curl equation gives
\begin{equation}\label{weakMHD}
 \la^2(\chi,v)_{X_z}=-\ell(D\chi,Dv)\qquad(v\in\D_z)\,.
\end{equation}
First test $\la^2 T\chi=DL f$ against smooth functions supported away from the walls and compactly supported in height. Lemma~\ref{lem:graphdensity} extends the identity to $\D_z$ by density in the graph norm. The converse follows by restriction to these tests. In particular~$\la^2$ is real, so~$\Rea\la>0$ implies~$\la>0$.

Apply Theorem~\ref{thm:block} with~$U=V=X_z$, $B=D_X$ the closed realization of transport on~$\D_z$, and~$K=j^*aj$. Smooth interior tests give density. For~$v\in\D_z$,
\[
 |(Kf,D_Xv)_{X_z}|\leq\|af\|_2\|u\|_\infty\|v\|_{X_z}.
\]
Thus~$KX_z\subset\Dom D_X^*$ and~$D_X^*K$ is compact by compactness of~$aj$. More explicitly, a field~$f\in X_z$ belongs to~$\Dom D_X^*$ precisely when~$-D(Tf)$, initially defined on smooth interior tests, extends to a bounded functional on~$X_z$. In that case~$T D_X^* f=-D(Tf)$ in the dual space. Integration by parts on smooth interior tests and the density assertion of Lemma~\ref{lem:graphdensity} give this characterization. Here $D_X^*$ is the adjoint in the energy space, whereas $D_2$ is skew-adjoint in $L^2_z$.

Testing the distributional curl equation against the same smooth functions gives $-D_X^*(I-K)f=\la\psi$. Thus the generator in the variables $(f,\psi)$ has the block form~\eqref{blockgen}. The scalar form is~$\ell[D\chi]$ and the range closure is~$\mathcal R_z$. Now~\eqref{threshold} and~\eqref{inclusion} prove the proposition.
\end{proof}

\subsection{A cut criterion without reflection symmetry}

On the cylinder take~$I=\R$ and in a channel take~$I=(y_-,y_+)$ with~$y_-<0<y_+$. The following result allows a curved cut and different wall values. In its statement~$d$ is a graph in the lift, so the sides of the cell are~$x=d(y)$ and~$x=d(y)+2\pi$.

\begin{theorem}[Magnetic cut criterion]\label{thm:cut}
Assume~\eqref{steady}, $h\not\equiv0$ and the regularity and boundedness conditions of Section~\ref{sec:domain}. Require constant values on each wall separately in a channel and~\eqref{tail} on the cylinder. Suppose there is a~$C^2$ graph~$x=d(y)$, up to the walls when present, such that~$s(y)=\Psi(d(y),y)$ satisfies
\begin{equation}\label{cutconditions}
 \begin{gathered}
 h(d(y),y)=0,\qquad ys'(y)>0\quad(y\in I,\ y\ne0),\\
 s''(0)>0,\qquad \Psi(x,0)\leq s(0)\quad\text{for all }x\,.
 \end{gathered}
\end{equation}
On the cylinder assume that on each half the profile converges uniformly at the corresponding end to a limit in~$\R\cup\{+\infty\}$ strictly greater than every value on that half. In a channel, at each endpoint where~$s'=0$ assume~$s''<0$. Then for every~$0<\alpha<1$ there is a growing magnetic mode, and
\begin{equation*}
 \gamma_{\rm M}\geq c_\Psi |z-1|\,.
\end{equation*}
\end{theorem}

For a row satisfying~\eqref{row} take~$d$ constant on the vertical axis through the highest point. The condition~$s''(0)>0$ follows by the Hopf lemma for~$p$. If~$p$ vanishes where this line meets the upper wall, the same lemma gives~$p_y<0$ there. Reflection gives the lower wall condition. Thus the theorem includes stagnation at the walls.

\subsection{From the periodic translation kernel to an accessible isotropic vector}\label{sec:choose}

For an incompressible displacement~$X_\chi=(\chi_y,-\chi_x)$, advection changes the flux to first order by
\begin{equation*}
 -X_\chi\cdot\nabla\Psi=p\chi_x-h\chi_y=D\chi\,.
\end{equation*}
In a Bloch fiber both~$\chi$ and~$D\chi$ must have finite Dirichlet integral and the prescribed traces. In particular the time integral of~$D\chi$ over each regular trapped orbit vanishes. To see this for a fixed regular trapped circle, approximate $\chi$ in the graph norm of $D_X$ by Lemma~\ref{lem:graphdensity}. For a smooth primitive the integral is its net change over one period, hence zero. The fluxes converge in $H^1$, hence in $L^2$ trace on the circle, where the time density $1/|u|$ is bounded. This orbit condition by itself controls neither the transverse derivative of~$\chi$ nor its matching across a cut.

Write~$\Omega_{\rm c}$ for the cell between the graphs in Theorem~\ref{thm:cut}. We distinguish two extensions of the same function on~$\Omega_{\rm c}$. The periodic translation~$h=\Psi_x$ satisfies~$Lh=0$ and has matching normal derivatives in the same coordinate direction on the two sides. For~$z\ne1$ set
\begin{equation*}
 h_{\rm c}(x+2\pi j,y)=z^j h(x,y)\qquad ((x,y)\in \Omega_{\rm c},\ j\in\Z)\,.
\end{equation*}
Since~$h$ vanishes on both sides, the new extension is still in the form domain. Its energy on a cell is unchanged. Its derivatives, however, retain the old matching rule inside~$\Omega_{\rm c}$. Green's formula will detect the discrepancy with the new phase.

For clarity, call a nonzero vector~$u$ \emph{isotropic} for a Hermitian form if~$\ell[u]=0$. It is a kernel vector on a test space only if~$\ell(u,v)=0$ for every vector~$v$ of that space. The distinction is decisive here. If~$h_{\rm c}\in\mathcal R_z$ and some~$v=Dg_z$ has~$\ell(h_{\rm c},v)\ne0$, the energy on their span has determinant
\begin{equation*}
 \det\begin{pmatrix}0&\ell(h_{\rm c},v)\\
 \overline{\ell(h_{\rm c},v)}&\ell[v]\end{pmatrix}
 =-|\ell(h_{\rm c},v)|^2<0\,.
\end{equation*}
This would give a negative direction on the closure. For a growth estimate uniform up to~$z=1$ we must also control the kinetic energy of an actual displacement.

\begin{proposition}[A negative accessible flux]\label{prop:access}
Assume the hypotheses of Theorem~\ref{thm:cut}. For every~$z\ne1$ on the unit circle,
\begin{equation*}
 h_{\rm c}\in\mathcal R_z,\qquad \ell[h_{\rm c}]=0,\qquad
 h_{\rm c}\notin\ker(\ell|_{\mathcal R_z})\,.
\end{equation*}
There are displacements~$\chi_z\in\D_z$ and positive constants~$c,C$ independent of~$z$ such that
\begin{equation}\label{trialuniform}
 \|\chi_z\|_{H^1}\le C,\qquad \ell[D\chi_z]\le-c|z-1|^2\,.
\end{equation}
\end{proposition}

\begin{proof}
\emph{Where to look for the second test.}
The side and wall traces of~$h$ vanish. On the cylinder~\eqref{flat} gives the required integrability. Testing the periodic equation~$Lh=0$ with~$h$ gives~$\ell[h_{\rm c}]=0$, since the energy density is periodic. For~$v\in X_z$ compactly supported in height in the interior, Green's formula on~$\Omega_{\rm c}$ gives
\begin{equation}\label{jump}
 \ell(h_{\rm c},v)=(\bar z-1)\int_I(1+d'(y)^2)h_x(d(y),y)
                  \overline{v(d(y),y)}\dd y\,.
\end{equation}
Indeed the right outward normal times the line element is~$(1,-d')\dd y$, and~$h_y=-d'h_x$ on the graph. The right trace of~$\overline v$ supplies~$\bar z$ and the left normal supplies the minus sign. For a straight cut the weight is simply~$h_x(0,y)$.

Choose a short interior arc above~$y=0$ where~$h_x(d(y),y)$ has a strict sign. Otherwise $h_x=0$ there, and differentiating $h(d(y),y)=0$ gives $h_y=-d^\prime h_x=0$ as well. Extension by zero from one side across a small piece of the graph, followed by unique continuation for~$L$ as in Appendix~\ref{app:ends}, would imply~$h\equiv0$. On this arc~$p(d(y),y)=s'(y)>0$. Thus we can prescribe the trace of a \emph{flux} while keeping its displacement stream function zero there. In a narrow two-sided neighborhood of the left cut in the lift take
\begin{equation*}
 g(x,y)=(x-d(y))\eta(y)\zeta(x-d(y)),\qquad
 g_z(x,y)=\sum_{j\in\Z}z^j g(x-2\pi j,y)\,,
\end{equation*}
where~$\eta$ is real and smooth with support in the arc, and~$\zeta$ is a smooth cutoff equal to one near zero and supported in $(-\pi,\pi)$. Thus the copies of $g$ have disjoint supports. At the left cut~$g_z=0$ but~$Dg_z=p\eta$. Choose the sign of~$\eta$ so that
\begin{equation*}
 \ell(h_{\rm c},Dg_z)=(\bar z-1)c_0,\qquad
 c_0=\int_I (1+d'^2) h_x(d(y),y)p(d(y),y)\eta(y)\dd y>0\,.
\end{equation*}
These tests have uniformly bounded graph norm. We keep the support away from all stationary points of the cut. For a two-point row we take the neighborhood entirely in the passing region. Figure~\ref{fig:two-tests} shows where this test acts relative to the correction constructed below.

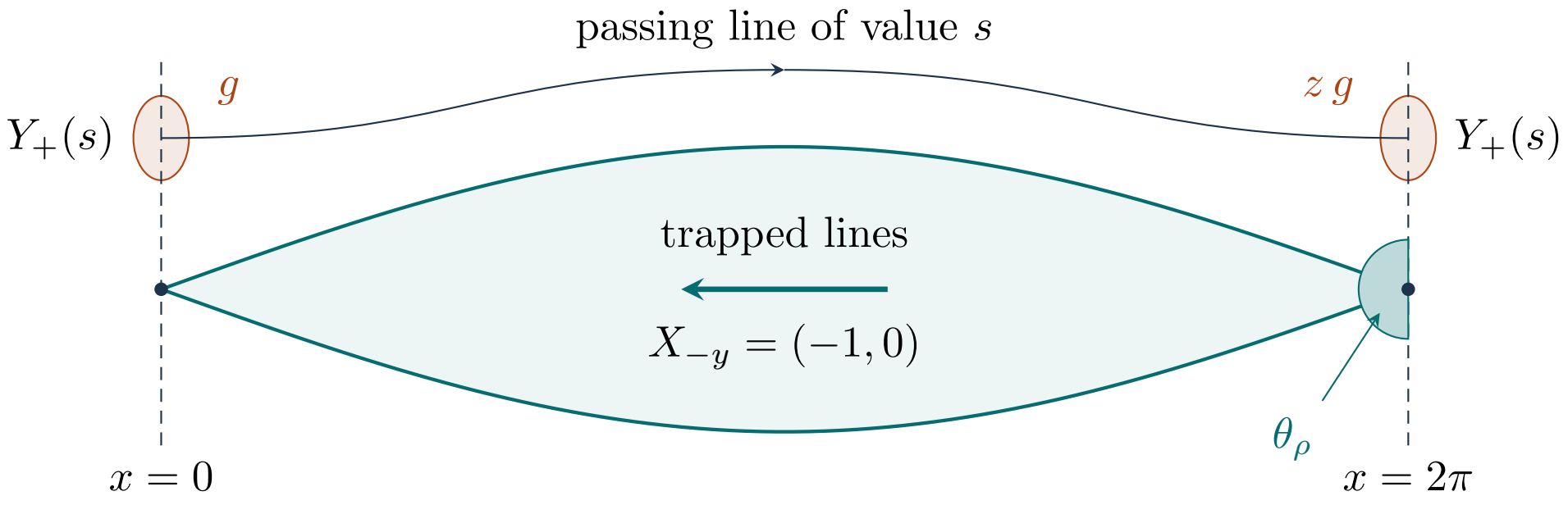
\begin{figure}[htbp]
\centering
\begin{tikzpicture}[x=1.6cm,y=1cm,>=stealth,font=\small]
\fill[sea!7] plot[domain=0:360,samples=80,variable=\t]({.01745329*\t},{1.15*sin(.5*\t)})--plot[domain=360:0,samples=80,variable=\t]({.01745329*\t},{-1.15*sin(.5*\t)})--cycle;
\foreach \s in {1,-1}{
 \draw[sea,thick] plot[domain=0:360,samples=80,variable=\t]({.01745329*\t},{\s*1.15*sin(.5*\t)});
}
\foreach \a in {0,6.283185}{
 \filldraw[draw=ochre,fill=ochre!12] (\a,1.22) ellipse (.14 and .34);
 \draw[darkslate,densely dashed] (\a,-1.26)--(\a,1.86);
}
\filldraw[draw=sea,fill=sea!26] (6.283185,.40) arc[start angle=90,end angle=270,x radius=.25,y radius=.40]--cycle;
\foreach \a in {0,6.283185}{\fill[darkslate] (\a,0)circle(1.55pt);}
\draw[darkslate,->] (0,1.22) ..controls (1.56,1.22) and (1.56,1.77)..(3.14,1.77);
\draw[darkslate] (3.14,1.77)..controls(4.72,1.77) and (4.72,1.22)..(6.283185,1.22);
\node[above] at (3.14,1.81) {passing line of value $s$};
\node[left] at (-.15,1.22) {$Y_+(s)$};
\node[right] at (6.43,1.22) {$Y_+(s)$};
\node[ochre] at (.34,1.60) {$g$};
\node[ochre] at (5.88,1.60) {$z\,g$};
\node at (3.14,.43) {trapped lines};
\draw[->,line width=1.25pt,sea] (3.66,0)--(2.62,0);
\node at (3.14,-.46) {$X_{-y}=(-1,0)$};
\draw[sea,<-] (6.14,-.19)--(5.85,-.90);
\node[sea,below] at (5.70,-.90) {$\theta_\rho$};
\node[below] at (0,-1.26) {$x=0$};
\node[below] at (6.283185,-1.26) {$x=2\pi$};
\end{tikzpicture}
\caption{The two corrections for a straight cut. The equal heights of a passing line fix its integration constant. The small disk at the right saddle repairs the phase of the primitive. The two orange patches form one test across the identified sides, away from the saddle. Its flux detects the derivative jump. A stationary wall endpoint requires a separate repair.}
\label{fig:two-tests}
\end{figure}

\emph{How the passing field fixes the integration constant.}
The identity~$D(-y)=h$ expresses the fact that~$X_{-y}=(-1,0)$ translates the whole row. We may add to~$-y$ any function constant along the field lines. To see how to use this freedom, first consider the straight cut through the saddle of a two-point row. Let~$s_0=s(0)$ and let~$Y_\pm$ be the inverse heights of~$s$ on~$\pm y>0$. A passing field line of value~$s>s_0$ enters and leaves the cell at the same height~$Y_\pm(s)$. If~$D\chi=h$ along that line, then~$\chi+y$ is constant and hence the two endpoint values of~$\chi$ agree. They must also differ by the multiplier~$z$. For~$z\ne1$ both values must be zero. This determines the constant on each passing branch. On trapped lines we can retain the rigid translation. The resulting candidate is
\begin{equation*}
 \chi_*=
 \begin{cases}
 -y,&\Psi\le s_0,\\
 -y+Y_\pm(\Psi),&\Psi>s_0,\quad \pm y>0 .
 \end{cases}
\end{equation*}
The constants agree at the separatrix. The cost of matching appears on differentiating \emph{across} the field lines.

Indeed, with~$\beta=s''(0)>0$ and~$t=s-s_0\downarrow0$,
\begin{equation*}
 Y_\pm(s_0+t)\sim\pm\sqrt{2t/\beta},\qquad
 |Y_\pm'(s_0+t)|^2\sim(2\beta t)^{-1}\,.
\end{equation*}
Take a small neighborhood~$V$ of any regular point on the upper separatrix. The coarea formula gives
\begin{equation*}
 \int_{V\cap\{0<\Psi-s_0<t_0\}}|\nabla Y_+(\Psi)|^2
 =\int_0^{t_0}|Y_+'(s_0+t)|^2
       \left(\int_{V\cap\{\Psi=s_0+t\}}|\nabla\Psi|\dd l\right)\dd t\,.
\end{equation*}
The inner integral is bounded below by a positive constant for small~$t_0$. Thus even the local kinetic energy diverges logarithmically. The singularity originates at the saddle and is felt along the entire separatrix. We next regularize the primitive in two different variables.

\emph{First repair, in the stream value.}
Return to the general cut. We use only the inverse functions on the cut and the inequalities in~\eqref{cutconditions}. The other level curves need not be graphs. Denote the critical height~$0$ and any stationary wall endpoints by~$y_j$, and set~$s_j=s(y_j)$. By the nonzero second derivatives at these heights, on the relevant branch
\begin{equation}\label{inverse}
 |Y_\pm(s)-y_j|\le C\sqrt{|s-s_j|},\qquad
 |Y_\pm'(s)|\le C|s-s_j|^{-1/2}\,.
\end{equation}
For small~$\rho>0$ replace~$Y_\pm$ by~$y_j$ for~$|s-s_j|\le b_0\rho^2$ and interpolate smoothly back to~$Y_\pm$ for~$|s-s_j|\ge2b_0\rho^2$, with a fixed cutoff in~$|s-s_j|/(b_0\rho^2)$. Extend below~$s_0$ by zero. In a channel extend each branch above its wall value in~$C^1$, by a constant at a stationary endpoint. The resulting~$Y_{\pm,\rho}$ have derivative bounded by~$C/\rho$ near each~$s_j$. Put
\begin{equation*}
 B_\rho=-y+Y_{\pm,\rho}(\Psi)\quad\text{on }\ \pm y>0\,.
\end{equation*}
The two formulas agree with~$-y$ near the midline by~\eqref{cutconditions}, and~$B_\rho=0$ at the walls. Since~$D\Psi=0$, this entire regularization leaves the flux unchanged,
\begin{equation*}
 DB_\rho=h\quad\text{throughout the open cell}\,.
\end{equation*}
Only the side values of~$B_\rho$ have been disturbed. They vanish outside disks of radius~$\rho$ about the copies of~$(d(y_j),y_j)$ if~$b_0$ is fixed sufficiently small. Indeed~$|s(y)-s_j|\ge c|y-y_j|^2$ locally and the graph has bounded slope near each of these points.

We check~$B_\rho\in H^1$ at an infinite end, including when the limiting value is finite. Write~$Y=Y_\pm(\Psi(x,y))$ there. By Lemma~\ref{lem:tail}, for~$0<\beta<c/3$ the increase of~$s$ over a unit step outwards is bounded below by~$c_\beta e^{-\beta|y|}$, whereas~$|s(y)-\Psi(x,y)|\leq C e^{-c|y|}$. Here~$s'=p(d(y),y)$ since~$h=0$ on the cut. The inverse height first lies within one unit of~$y$, and then
\begin{equation*}
 |Y-y|\leq C e^{-(c-\beta)|y|},\qquad
 |\nabla B_\rho|\leq C e^{-(c-2\beta)|y|}\,.
\end{equation*}
For the second estimate divide~$(h(x,y),p(x,y)-p(d(Y),Y))$ by~$p(d(Y),Y)$. Use~\eqref{flat} for the horizontal difference at height~$y$ and bounded~$p_y$ for the change in height. No bound on the slope of the graph at infinity enters this calculation.

\emph{Second repair, in physical space.}
The same saddle that forced the singular derivative now makes this repair inexpensive. In a disk of radius~$2\rho$ about a stationary point of the cut, the field is~$O(\rho)$. This compensates for a cutoff derivative of order~$\rho^{-1}$. Choose~$\theta_\rho$ equal to one in the indicated disks on the \emph{right} side only and zero outside the disks of twice their radii, with derivatives of orders one and two bounded by~$C/\rho$ and~$C/\rho^2$. Define on the cell
\begin{equation}\label{cuterror}
 \chi_z^0=B_\rho+(z-1)\theta_\rho B_\rho,\qquad
 D\chi_z^0=h+(z-1)F_\rho,\qquad F_\rho=D(\theta_\rho B_\rho)\,.
\end{equation}
Wherever the two equal side values of~$B_\rho$ are nonzero, the right one has now been multiplied by~$z$. Moreover
\begin{equation*}
 F_\rho=\theta_\rho h+(D\theta_\rho)B_\rho
\end{equation*}
has zero trace on both sides. Indeed~$h$ vanishes there and the cutoff is constant wherever the side trace of~$B_\rho$ is nonzero. Both terms also vanish at the walls. Thus the displacement and its flux have the required traces.

In the disks~$|\Psi-s_j|\le C\rho^2$. From the regularization and~\eqref{inverse} we have
\begin{align*}
 |B_\rho|&\le C\rho,&|\nabla B_\rho|&\le C,\\
 |D\theta_\rho|&\le C,&|\nabla D\theta_\rho|&\le C/\rho\,.
\end{align*}
For the last estimate use~$|\nabla^2\Psi||\nabla\theta_\rho|+|\nabla\Psi||\nabla^2\theta_\rho|$. Hence~$|F_\rho|\le C\rho$ and~$|\nabla F_\rho|\le C$. The disks have total area~$O(\rho^2)$, so
\begin{equation*}
 \|F_\rho\|_2\le C\rho^2,\qquad
 \|F_\rho\|_{H^1}\le C\rho,\qquad
 \|D\chi_z^0-h_{\rm c}\|_{H^1}\le C|z-1|\rho\,.
\end{equation*}
This proves~$\chi_z^0\in\D_z$ and~$h_{\rm c}\in\mathcal R_z$. The earlier pairing with~$Dg_z$ now shows that the accessible isotropic vector~$h_{\rm c}$ lies outside the kernel of the restricted form.

\emph{A strictly negative test at fixed accuracy.}
The error has two useful orthogonalities. Its zero side traces give $\ell(h_{\rm c},F_\rho)=0$ by~\eqref{jump} for interior support in height. If the error reaches a stationary wall, it also has zero wall trace and lies in $H^1_0(\Omega_{\rm c})$. Test the cell equation $Lh=0$ directly with $F_\rho$ in that case. Its support is disjoint from that of~$Dg_z$, so~$\ell(F_\rho,Dg_z)=0$. Thus
\begin{equation*}
 \ell[D\chi_z^0]=|z-1|^2\ell[F_\rho],\qquad
 \ell(D\chi_z^0,Dg_z)=(\bar z-1)c_0\,.
\end{equation*}
Take
\begin{equation*}
 \boxed{\ \chi_z=B_\rho+(z-1)\theta_\rho B_\rho
                        -\delta(\bar z-1)g_z\ }\,,\qquad \delta>0\,.
\end{equation*}
With the form linear in its first argument, this phase makes the cross term equal to~$-2\delta\Rea((z-1)(\bar z-1)c_0)$. Thus
\begin{align*}
 \ell[D\chi_z]
 &=|z-1|^2\big(\ell[F_\rho]-2\delta c_0+\delta^2\ell[Dg_z]\big)\\
 &\le |z-1|^2\big(C\rho^2-2\delta c_0+C\delta^2\big)\,.
\end{align*}
Choose~$\delta$ so that~$C\delta^2\le c_0\delta/2$, then fix~$\rho$ small enough that~$C\rho^2\le c_0\delta/2$ and the supports are disjoint. Both choices are independent of~$z$. With this fixed regularization~$B_\rho$ has finite~$H^1$ norm. All phase factors are bounded, proving~\eqref{trialuniform}.
\end{proof}

Proposition~\ref{prop:mag} now gives~$\gamma_{\rm M}\ge c_\Psi|z-1|$ and proves Theorem~\ref{thm:cut}. Two limits have different purposes. Sending~$\rho$ to zero proves membership in the closure. Keeping~$\rho$ fixed gives the growth bound even when~$z$ tends to one.

\paragraph{The two tests for a Fadeev island.}
For~\eqref{KS} the passing region is given by~$\cosh y>1+\eps(1-\cos x)$. In that region the constant added to~$-y$ is explicitly
\begin{equation*}
 Y_\pm(\Psi(x,y))=\pm\operatorname{arcosh}\big(\cosh y-\eps(1-\cos x)\big)
 \quad(\pm y>0)\,.
\end{equation*}
The inverse hyperbolic cosine exhibits the square-root singularity at the separatrix. For the other test, $h_x(0,y)=-\eps/(\cosh y+\eps)$. Taking~$\eta$ nonpositive and nonzero on a compact interval in~$y>0$ gives
\begin{equation*}
 c_0=\int_0^\infty\frac{\eps\sinh y}{(\cosh y+\eps)^2}|\eta(y)|\dd y>0\,.
\end{equation*}

\subsection{The magnetic energy of relative translations}\label{sec:relative-motion}

There is a direct interpretation of the factor~$|z-1|^2$. Give the islands on an~$m$-fold cover arbitrary translation amplitudes~$A_j$, with indices taken modulo~$m$. Write~$C_j$ for cell~$j$, and~$\Delta A_j=A_{j+1}-A_j$. In the following computation the energy~$\ell_m$ is integrated over the whole cover. We use the fixed~$\delta,\rho$ of Proposition~\ref{prop:access}.

First prescribe the displacement on each cell, using local coordinates for~$B_\rho$ and~$\theta_\rho$,
\begin{equation*}
 \chi^0[A]\big|_{C_j}=A_j B_\rho+\Delta A_j\,\theta_\rho B_\rho\,.
\end{equation*}
At the right edge the coefficient of the nonzero trace is now~$A_{j+1}$. Let~$g_j$ be the translate of the real two-sided test~$g$ centered on the left edge of~$C_j$, periodized on the cover. Set
\begin{equation*}
 \chi[A]=\chi^0[A]+\delta\sum_j(A_j-A_{j-1})g_j\,.
\end{equation*}
For~$A_j=z^j$ with~$z^m=1$ this is exactly the preceding construction, since~$A_j-A_{j-1}=-z^j(\bar z-1)$.

\paragraph{An exact identity on the trial space.}
Let~$H[A]$ equal~$A_j h$ in~$C_j$. The two sides meeting at~$g_j$ contribute with opposite normals, so
\begin{equation*}
 \ell_m(H[A],Dg_j)=c_0(A_{j-1}-A_j)\,.
\end{equation*}
The flux correction~$\Delta A_j F_\rho$ in~$C_j$ pairs to zero with~$H[A]$ and all~$Dg_i$. The supports of distinct~$g_i$ are disjoint. Since~$\ell_m[H[A]]=0$, expansion gives
\begin{equation}\label{chain:energy}
 \boxed{\ \ell_m[D\chi[A]]=-\kappa\sum_{j=0}^{m-1}|A_{j+1}-A_j|^2\ }\,,\qquad
 \kappa=2\delta c_0-\ell[F_\rho]-\delta^2\ell_m[Dg_0]>0\,.
\end{equation}
Here~$\ell[F_\rho]$ is taken on one cell. The integral for~$Dg_0$ sees just one two-sided neighborhood, so~$\kappa$ is independent of~$m$. The displacement energy is at most~$C\sum_j|A_j|^2$ by bounded overlap. In particular the amplitudes with~$\sum_j A_j=0$ give an explicit negative space of dimension~$m-1$.

\paragraph{What moves and what releases energy.}
For a straight cut in a two-point row, the displacement near the center of~$C_j$ is~$(-A_j,0)$ for real amplitudes. Away from the small repair disks the same rigid displacement acts on the trapped region, with the regular test chosen on passing lines. A common translation costs zero energy. When two adjacent amplitudes differ, the cellwise translated fields have a mismatch in their tangential magnetic components at the cut. Indeed the normal component is determined by the tangential derivative of the flux trace, whereas the tangential component involves its normal derivative. The test~$g_j$ lets the exterior field adjust on a regular arc. The decrease in energy is linear in the strength~$\delta$ of this adjustment, and its own energy cost is quadratic. Near the saddle the field is weak enough to match the displacement with a smaller error. These are spatially separate parts of the mechanism.

To see the energetic meaning of the sign, first take a smooth real displacement, compactly supported in height if necessary, and let~$\Phi_\tau$ be its area-preserving flow. With~$\Psi_\tau=\Psi\circ\Phi_\tau^{-1}$ and~$f=D\chi$ one has~$\dot\Psi_0=f$ and~$\ddot\Psi_0=-X_\chi\cdot\nabla f$. Differentiating the magnetic energy change gives
\begin{align*}
 \left.\frac{d^2}{d\tau^2}\right|_0
 \frac12\int\big(|\nabla\Psi_\tau|^2-|\nabla\Psi|^2\big)
 &=\int\big(|\nabla f|^2-G(\Psi)X_\chi\cdot\nabla f\big)\\
 &=\int\big(|\nabla f|^2-a f^2\big)=\ell_m[f]\,.
\end{align*}
The first variation vanishes by integration of a primitive of~$G$ along~$X_\chi$. In the second variation use incompressibility, tangency and~$X_\chi\cdot\nabla\Psi=-f$. For a $C^2$ profile this differentiation only requires first derivatives of~$\dot\Psi_\tau$. In the difference quotient of~$\int\nabla\Psi_\tau\cdot\nabla\dot\Psi_\tau$, pair~$\nabla(\Psi_\tau-\Psi)$ with~$\nabla\dot\Psi_\tau$ and integrate the remaining term against~$-\Delta\Psi$ before passing to the limit. The quadratic form extends by graph approximation to the trials above, using the cutoff and commutator proof of Lemma~\ref{lem:graphdensity} with the full $H^1$ norm on the cover.

At~$z=-1$ neighboring island centers move in opposite directions, narrowing one gap and widening the next as in Figure~\ref{fig:row}. For a long wave the displacements on either side of a gap are nearly equal. Formula~\eqref{chain:energy} describes the onset of coalescence within ideal, flux-preserving dynamics. It makes no assertion of magnetic reconnection or completed merger.

\paragraph{Which phase does this family favor?}
For~$A_j=z^j$ the squared difference per cell is~$s_z=|z-1|^2=4\sin^2(\pi\alpha)$. The numerator in~\eqref{magRayleigh} for the constructed trial is exactly~$\kappa s_z$, also at irrational phases, by the one-cell calculation. Its kinetic denominator is affine in~$s_z$. Indeed, write~$g_z=g_L+zg_R$ on one cell, with the real left and right pieces supported near opposite edges. Then
\begin{equation*}
 \chi_z=B_\rho+(z-1)(\theta_\rho B_\rho+\delta g_R)
                      -\delta(\bar z-1)g_L\,.
\end{equation*}
The two corrections have disjoint supports. Since~$2\Rea(z-1)=-s_z$ and all profiles are real, we get
\begin{equation*}
 \frac{-\ell[D\chi_z]}{\|\nabla\chi_z\|_2^2}
 =\frac{\kappa s_z}{K_0+K_1s_z}\,,\qquad
 K_0=\|\nabla B_\rho\|_2^2>0,\quad K_1\in\R\,.
\end{equation*}
More explicitly let $U=\theta_\rho B_\rho+\delta g_R$, $V=-\delta g_L$ and $K(u,v)=\int\nabla u\cdot\overline{\nabla v}$. Then
\[
 K_1=K(U,U)+K(V,V)-K(B_\rho,U+V),\qquad
 \|\nabla\chi[A]\|_{L^2(m\ {\rm cells})}^2
 =K_0\sum_j|A_j|^2+K_1\sum_j|\Delta A_j|^2 .
\]
The second equality follows by the discrete Fourier transform. The denominator is positive, and the derivative with respect to~$s_z$ is~$\kappa K_0/(K_0+K_1s_z)^2>0$. Thus pairing maximizes the quotient \emph{within this trial family}. For the actual growth rate one must optimize over all displacements.
Paper~II~\cite[Corollary~10.4 and Theorem~11.1]{PII} announces that pairing is fastest for sufficiently small islands in the classes considered there.
For the Fadeev family at arbitrary positive amplitude, the proposed criterion is a two-trace inequality~\cite[Theorem~19.2]{PII}.

\subsection{The cost of approximating a cell translation}\label{sec:price}

Can one realize the cut translation itself by a finite-energy displacement? A passing orbit determines the integration constant in its primitive. Near the saddle this constant varies like the square root of the distance in stream value. The resulting singularity is felt even on a regular arc of the separatrix. We compute the cost, including the case of a stagnation point on a wall.

Let $h_{\rm c}$ denote the translation $h$ on $0<x<2\pi$ extended by $z$, and $d_z=|1-z|$. With $0\le\sigma\le1$ put
\[
 K_z^\sigma(\eta)=\inf\left\{\|\nabla\chi\|_2^2:
 \chi\in\D_z,\quad \|D\chi-h_{\rm c}\|_{H^\sigma}\le d_z\eta\right\},
\]
using the ordinary Sobolev norm on the cell. In particular $K_z^1$ measures the cost in the topology defining $\mathcal R_z$.

\begin{proposition}[Cost of translation]\label{prop:price}
Take a two-point row of Section~\ref{sec:geometry} in the orientation~\eqref{row}, with a straight cut through the saddle $(0,0)$. Let $\Sigma$ be the two separatrix arcs in the cell together and put
\[
 A_s=\frac{\int_\Sigma|\nabla\Psi|\dd l}{2\Psi_{yy}(0,0)} .
\]
Set $A_b=0$ on the cylinder and in a channel with $p(0,b)>0$.
In a channel $|y|<b$ with $p(0,b)=0$ put
\[
 A_b=\frac{\int_{y=\pm b}|\nabla\Psi|\dd l}{2|\Psi_{yy}(0,b)|}.
\]
For each fixed $\sigma\in[0,1]$, uniformly for $|z|=1$, $z\ne1$,
\begin{equation}\label{logprice}
 \frac{K_z^\sigma(\eta)}{\log(1/\eta)}
 \longrightarrow \frac{2 A_s}{2-\sigma}+\frac{8 A_b}{9-4\sigma}
 \qquad(\eta\downarrow0).
\end{equation}
In particular $h_{\rm c}\in\mathcal R_z\setminus D\D_z$.
\end{proposition}

For instance on the cylinder a tolerance measured in $H^1$ costs twice as much to leading order as the same tolerance in $L^2$. The cell and the row are fixed in this statement. No uniformity in the width of a shrinking eye is required.

\begin{proof}
We first give the geometry behind the two coefficients. Work in the upper passing region. At the saddle use $t=\Psi-s_0$, $s_0=\Psi(0,0)$. At a stationary wall endpoint use $t=S-\Psi$, where $S$ is the wall value. In either band $0<t<t_0$ the level has height $y(x,t)$ and cut height $Y(t)=y(0,t)=y(2\pi,t)$. Write $\beta$ for $|\Psi_{yy}|$ at the corresponding endpoint. Then
\begin{equation}\label{price:area}
 \dd x\dd y=\frac{\dd x\dd t}{p},\qquad
 |Y'(t)|\sim(2\beta t)^{-1/2},\qquad
 W(t):=\int_0^{2\pi}\frac{|\nabla\Psi|^2}{p}\dd x
 \longrightarrow W(0)=\int_{\Sigma_+}|\nabla\Psi|\dd l ,
\end{equation}
where $\Sigma_+$ denotes the upper limiting arc or wall as appropriate.
Near the saddle let $X=\operatorname{dist}(x,2\pi\Z)$. By evenness and nondegeneracy, $p\asymp y$, $|h|\le CX$ and $y(x,t)\asymp X+\sqrt t$. The last comparison follows by integrating $p$ from zero and using $s_0-m(x)\asymp X^2$. In particular $|\nabla\Psi|\le Cp$ there. Off the saddle the limiting arc is regular.

\paragraph{The stationary wall.}
This paragraph is needed only when $A_b\ne0$. With $n=b-y$ we have near the cut
\begin{equation}\label{price:corner}
 |h|\asymp Xn,\qquad |\nabla h|\le C(X+n),\qquad
 p\asymp X^2+n,\qquad t\asymp n(X^2+n).
\end{equation}
Indeed $-h>0$ in the quarter cell $0<x<\pi$, vanishes on the two sides at this corner, and solves $Lh=0$. In a small quadrant disk, compare $-h$ with multiples of $xn(1\pm C_0(x^2+n^2))$. Since $\Delta(xn(x^2+n^2))=12xn$, the plus sign gives a subsolution and the minus sign a supersolution for large $C_0$ and small radius. On the circular arc the multiples can be chosen by positivity and Hopf's lemma at its endpoints. The small-domain maximum principle follows by testing the negative part. Odd extension of $h$ across the straight sides with even extension of the bounded potential and the interior gradient estimate at scale $X+n$ give the derivative bound. Thus $p_x=h_y\asymp x$ on the wall near $x=0$ from the right, by dividing the two-sided bound by $n$ and letting $n$ decrease to zero. Also $p_y(0,b)<0$ by Hopf's lemma. Integration gives the last two estimates. Away from the cut $p(x,b)>0$, since $p_x(x,b)=h_y(x,b)>0$ on $(0,\pi)$ and the other half follows by reflection. In particular $p(x,y(x,t))\asymp X^2+\sqrt t$ near the cut. These estimates also imply $|\nabla\Psi|\le Cp$. Thus in both bands the last assertion of~\eqref{price:area} follows by dominated convergence and the length formula for a graph.

\paragraph{Upper bound by two choices of scale.}
Use the primitive and the right-side correction of~\eqref{cuterror}. The regularizations can be chosen independently at distinct endpoint values. At each use a height parameter $\rho$, smoothing $Y$ only for $t\le C\rho^2$ with derivative bounded by $C/\rho$. In each band the energy of the uncorrected primitive is
\begin{equation}\label{price:leading}
 \int_{C\rho^2}^{t_0}|Y'(t)|^2 W(t)\dd t+O(1)
 =\left(\frac{W(0)}{2\beta}+o(1)\right)\log\frac1{\rho^2}.
\end{equation}
The smoothed region costs $O(1)$ by boundedness of $W$. The mixed term with $-y$ is bounded by $C\int_0^{t_0}|Y_\rho'|\dd t$ by the Jacobian. Outside the bands the energy is uniformly bounded, including at infinite ends by the tail estimates in the proof of Proposition~\ref{prop:access}.

At the saddle keep the disk correction. Its flux error after division by $z-1$ has $L^2$ and $H^1$ norms bounded by $C\rho^2,C\rho$. At a stationary wall use a cutoff in a rectangle of width $O(\sqrt\rho)$ and depth $O(\rho)$ at the right cut. Take a product of rescaled smooth cutoffs equal to one on a smaller rectangle covering the trace error. On its support,
\[
 |B_\rho|\le C\rho,\quad |\nabla B_\rho|\le C,\quad
 |D\theta_\rho|\le C\sqrt\rho,\quad |\nabla D\theta_\rho|\le C/\sqrt\rho .
\]
Indeed $p=O(\rho)$ and $h=O(\rho^{3/2})$ by~\eqref{price:corner}, while a cutoff derivative costs $\rho^{-1/2}$ horizontally or $\rho^{-1}$ vertically. Hence $F_\rho=D(\theta_\rho B_\rho)$ and its gradient are $O(\rho^{3/2})$ and $O(\rho^{1/2})$, respectively. The traces still match, and the rectangle has area $O(\rho^{3/2})$. This gives $L^2$ and $H^1$ errors $C\rho^{9/4},C\rho^{5/4}$ before multiplication by $z-1$.

Interpolation gives error bounds $C\rho^{2-\sigma}$ and $C\rho^{9/4-\sigma}$ in the respective regions. Take
\[
 \rho_s=c\eta^{1/(2-\sigma)},\qquad
 \rho_b=c\eta^{1/(9/4-\sigma)}
\]
with $c$ small. Each correction has bounded gradient on its support, as does the uncorrected primitive there. Substitution in~\eqref{price:leading} and reflection give the desired upper bound.

\paragraph{How a flux error changes the orbit constant.}
For an admissible $\chi$ put $E=D\chi-h_{\rm c}$ and $U=\chi+y$. In either band, writing $U$ also in the $(x,t)$ coordinates, we have
\[
 \partial_x U=E/p,\qquad
 U(2\pi,t)-U(0,t)=(z-1)(U(0,t)-Y(t)).
\]
The identities follow on compact subbands by Sobolev slicing and the trace theorem. Thus for almost every $t$
\begin{equation}\label{price:orbit}
 \sup_x|U(x,t)-Y(t)|\le\frac{3}{d_z}
 \int_0^{2\pi}|E(x,y(x,t))|\frac{\dd x}{p(x,y(x,t))}.
\end{equation}
Let $J_r$ be the integral in $t$ of the left side over $(r,2r)$. For arbitrarily small $\epsilon>0$,
\begin{equation}\label{price:errors}
 J_r\le C_\epsilon\eta
 \begin{cases}
 r^{(1+\sigma)/2-\epsilon} &\text{at the saddle},\\
 r^{3/8+\sigma/2-\epsilon} &\text{at a stationary wall}.
 \end{cases}
\end{equation}
Indeed the right side of~\eqref{price:orbit} integrates to $3/d_z$ times the physical $L^1$ error in the layer. At the saddle its area is $O(r\log(1/r))$ by the bound on $p$. Use H\"older and the two-dimensional $H^\sigma$ embedding into $L^{2/(1-\sigma)}$, using any finite exponent for $\sigma=1$.

At the wall this layer lies in $0<n<C r/(X^2+\sqrt r)=:l(x)$ by~\eqref{price:corner}. For $\sigma'<\sigma$ arbitrarily close to $\sigma$, or $\sigma'=0$ when $\sigma=0$, one has
\[
 \int_0^{l(x)} |E(x,b-n)|\dd n
 \le C l(x)^{1/2+\sigma'}\|E(x,\cdot)\|_{H^\sigma(-b,b)} .
\]
For $\sigma\le1/2$ use the one-dimensional Sobolev embedding and H\"older. For $\sigma>1/2$ use the zero wall trace of $E$ and the H\"older embedding with exponent $\sigma'-1/2>0$. By extension and the Fourier norm, the $L^2_x$ norm of the slice norms is bounded by $C\|E\|_{H^\sigma}$. Cauchy--Schwarz and $\int l^{1+2\sigma'}\dd x\le C r^{3/4+\sigma'}$ prove~\eqref{price:errors}.

\paragraph{Recovering the whole leading coefficient.}
A test on a single regular arc would give the order of divergence. To obtain the coefficient, test on the entire band. Let $\zeta$ be a smooth cutoff between zero and one supported in $R<t<t_0$, equal to one on $2R<t<t_0/2$, with $|\zeta'|\le C/t$. Use the physical vector field $V=\zeta(t)\nabla Y(t)$. Its normal component at the vertical sides vanishes because $h=0$ there. Integration by parts on the cut cell gives
\[
 \int\nabla(U-Y)\cdot V=-\int (U-Y)\operatorname{div} V .
\]
On $r<t<2r$ the right side in absolute value is bounded by $C r^{-3/2}J_r$. Indeed $|Y''|\le Ct^{-3/2}$ by inverse differentiation, $W$ is bounded and $\int_0^{2\pi}p^{-1}\dd x\le C/t$ by the bounds above. In fact
\begin{equation*}
 \int_0^{2\pi}\frac{|\operatorname{div}V|}{p}\dd x
 \le |(\zeta Y')'|W(t)+|\zeta Y'|\|\Delta t\|_\infty
       \int_0^{2\pi}\frac{\dd x}{p}\le Ct^{-3/2}\,.
\end{equation*} Summing the dyadic bounds from~\eqref{price:errors} gives $C_\epsilon\eta R^{-a_*-\epsilon}$, where
\[
 a_*=(2-\sigma)/2\ \text{at the saddle},\qquad
 a_*=(9-4\sigma)/8\ \text{at the wall}.
\]
Take $R=\eta^\kappa$ with $0<\kappa<1/a_*$ and then choose $\epsilon$ small, so this error is $o(1)$. Also $\int|V|\le C$ since $|\nabla t|/p$ is bounded. Completing the square against $V$ gives
\[
 \begin{aligned}
 \int_{\rm band}|\nabla\chi|^2
 &\ge 2\Rea\int\nabla\chi\cdot V-\int|V|^2\\
 &\ge\int_R^{t_0}(2\zeta-\zeta^2)|Y'|^2 W(t)\dd t-O(1)\\
 &=\left(\frac{W(0)}{2\beta}+o(1)\right)\kappa\log(1/\eta).
 \end{aligned}
\]
Here $\nabla\chi=\nabla U-\nabla y$. The lower passing bands give the same estimates with the signs of the velocities reversed. Sum over the disjoint bands and increase each $\kappa$ to $1/a_*$. All estimates after~\eqref{price:orbit} are independent of $z$. This proves~\eqref{logprice}.
\end{proof}

\paragraph{Example for the explicit family.}
For~\eqref{KS}, $\Psi_{yy}(0,0)=1/(1+\eps)$ and the upper arc is
$\cosh y=1+2\eps\sin^2(x/2)$. Therefore
\[
 \int_{\Sigma_+}|\nabla\Psi|\dd l
 =\int_0^{2\pi}\frac{2\sqrt\eps\sin(x/2)}
                    {\sqrt{1+\eps\sin^2(x/2)}}\dd x
 =8\arctan\sqrt\eps .
\]
The last step uses $u=\cos(x/2)$. Thus $A_s=8(1+\eps)\arctan\sqrt\eps$.
For the $H^1$ tolerance the leading coefficient in~\eqref{logprice} is $2A_s$.

The divergent cost concerns increasingly accurate reproduction of one flux. The strict negative test in~\eqref{trialuniform} needs only a fixed accuracy relative to $d_z$, so its kinetic energy stays bounded as $z\to1$.

\subsection{An index formula for accessible isotropic vectors}\label{sec:iso}

A symmetry of a periodic state gives a vector in the kernel of its second variation. To use it at a different phase, three questions suffice. Can one cut the vector into pieces in the new form domain without changing their zero energy? Do these pieces belong to the closure of the accessible space in the form topology? How many independent boundary terms can admissible variations detect? The last question determines exactly how much of the negative index is accounted for by the cuts.

\begin{proposition}[Index contributed by an isotropic subspace]\label{prop:isotropic}
Let~$m$ be a continuous Hermitian form on a complex Hilbert space~$U$. Let~$\mathcal R=\overline{\Ran B}^{\,U}$ for a linear map~$B:\Dom B\to U$. Suppose~$E\subset\mathcal R$ is finite dimensional and totally isotropic, that is,~$m(e,e')=0$ for all~$e,e'\in E$. Put
\begin{equation*}
 \mathcal C=\{u\in\mathcal R:m(e,u)=0\ \text{for all }e\in E\},\qquad
 r=\dim E-\dim(E\cap\ker(m|_{\mathcal R}))\,.
\end{equation*}
Then
\begin{equation}\label{iso:index}
 \begin{aligned}
 n^-(m|_{\mathcal R})&=r+n^-(m|_{\mathcal C}),\\
 \ker(m|_{\mathcal C})&=E+\ker(m|_{\mathcal R})\,.
 \end{aligned}
\end{equation}
The number~$r$ is the maximal rank of the matrices~$(m(e_i,Bv_j))$ for a basis~$(e_i)$ of~$E$ and finitely many~$v_j\in\Dom B$. For every finite $k\le n^-(m|_{\mathcal R})$, there exists a $k$-dimensional negative subspace in~$\Ran B$.
\end{proposition}

\begin{proof}
Choose~$e_1,\ldots,e_r$ in~$E$ independent modulo the restricted kernel and spanning~$E$ modulo that kernel. The map~$u\mapsto(m(u,e_i))_{i=1}^r$ sends~$\mathcal R$ onto~$\C^r$ by independence. Its image on~$\Ran B$ is a dense linear subspace of~$\C^r$, hence the whole space. Take~$w_j=Bv_j$ with~$m(e_i,w_j)=\delta_{ij}$. This proves the rank assertion.

On~$P=\operatorname{span}\{e_i,w_i:1\le i\le r\}$ the matrix is
\begin{equation*}
 \begin{pmatrix}0&I\\ I&H\end{pmatrix},\qquad H_{ij}=m(w_i,w_j)\,.
\end{equation*}
Replacing~$w_i$ by~$w_i-\tfrac12\sum_j H_{ij}e_j$ sets the lower right block to zero. Thus~$P$ is nondegenerate and has~$r$ directions of each sign. Solving this finite Gram system splits~$\mathcal R=P\oplus P^{\perp_m}$, where the complement is taken in~$\mathcal R$. In this splitting~$\mathcal C=\operatorname{span}\{e_i\}_{i=1}^r\oplus P^{\perp_m}$, and the first summand pairs to zero with all of~$\mathcal C$. The kernel on the second summand is exactly~$\ker(m|_{\mathcal R})$. This proves both identities, including the case of a degenerate form. Approximate a basis of any finite-dimensional strictly negative subspace by vectors in~$\Ran B$. Its Gram matrix stays negative definite.
\end{proof}

\paragraph{What remains after removing one direction.}
For a row, take~$E=\C h_{\rm c}$ and define the continuous linear functional~$\mathcal J_z(f)=\ell(f,h_{\rm c})$ on~$X_z$. On tests supported in an interior strip this is the conjugate of~\eqref{jump}. Proposition~\ref{prop:access} gives~$r=1$ on~$\mathcal R_z$. Also~$P_z h_{\rm c}=0$, and multiplication by~$a$ preserves~$\ker D_2$ and its orthogonal complement. Hence~$q_z(f,h_{\rm c})=\mathcal J_z(f)$ on all of~$X_z$. The two identities
\begin{equation}\label{iso:row}
 \begin{aligned}
 \Nm&=1+n^-\big(\ell|_{\mathcal R_z\cap\ker\mathcal J_z}\big),\\
 n^-(q_z)&=1+n^-\big(q_z|_{\ker\mathcal J_z}\big)
 \end{aligned}
\end{equation}
follow from~\eqref{iso:index} and Proposition~\ref{prop:mag}. In particular, uniqueness of the growing magnetic mode reduces to nonnegativity under \emph{one additional linear condition}. If equality in that restriction occurs only for multiples of~$h_{\rm c}$, then the original restricted form has trivial kernel. For~\eqref{KS} the condition is precisely the vanishing weighted trace in~\eqref{cancel}. Sections~\ref{sec:counts} and~\ref{sec:order} show how a second Euler direction can survive this condition while magnetic accessibility excludes it.

\paragraph{From an index to dynamics.}
For the separable system of Theorem~\ref{thm:block}, put~$m(u,u')=(Mu,u')$. Formula~\eqref{iso:index} counts growing modes through~\eqref{threshold}. The rank calculation alone supplies no bound on the norms of the preimages under~$B$. In the magnetic problem precisely this extra control, at one fixed accuracy, yields the rate in Theorem~\ref{thm:cut}. For a general Hamiltonian generator one also needs a mechanism converting negative directions into growth. The following examples separate these issues.

\paragraph{Two cuts in a periodic wave.}
Let~$W\in C^3(\R)$ and let~$U$ be a nonconstant real periodic solution of~$-U''+W'(U)=0$ of least period~$P$. Consider the two Hamiltonian equations
\begin{equation}\label{iso:waves}
 u_{tt}=u_{xx}-W'(u),\qquad
 u_{tt}=\partial_x^2\big(-u_{xx}+W'(u)\big)\,.
\end{equation}
The first is a nonlinear Klein--Gordon equation. The second is a Boussinesq equation for the strain, obtained by eliminating~$v$ from~$u_t=v_x$, $v_t=\partial_x(-u_{xx}+W'(u))$. For both equations the stationary profile~$U$ has \emph{exactly two growing modes}, counted with multiplicity, for each unit multiplier~$z\ne1$ over~$P$.

Indeed the common potential form on~$H^1_z(0,P)$ is
\begin{equation*}
 m[f]=\int_0^P\big(|f'|^2+W''(U)|f|^2\big)\dd x\,.
\end{equation*}
Place a turning point at~$0$ and the next at~$b$. Both are simple zeros of~$U'$ by uniqueness of the ordinary differential equation. Reflection about each turning point gives~$P=2b$ by minimality. Cut~$U'$ into~$e_1,e_2$ supported on~$[0,b]$ and~$[b,P]$, respectively. The two pieces are totally isotropic since~$(-\partial_x^2+W''(U))U'=0$ and their endpoint values vanish. Write~$a_0=U''(0)$, $a_b=U''(b)$. Integration by parts gives
\begin{equation*}
 \begin{pmatrix}m(e_1,f)\\ m(e_2,f)\end{pmatrix}
 =
 \begin{pmatrix}-a_0&a_b\\ \bar z a_0&-a_b\end{pmatrix}
 \begin{pmatrix}\overline{f(0)}\\ \overline{f(b)}\end{pmatrix}.
\end{equation*}
The traces can be assigned independently. The determinant~$a_0a_b(1-\bar z)$ is nonzero, so the cancellation space consists of functions vanishing at both cuts. On each interval~$U'$ has one sign. For tests supported in its interior the form equals~$\int |U'|^2|(f/U')'|^2\dd x$, so it is nonnegative on that interval with Dirichlet data by density. Formula~\eqref{iso:index} gives index two on the full fiber.

For the first equation the displacement is~$f$ itself. For the second it is a primitive~$w$ with~$w'=f$. Every~$f\in H^1_z$ has such a primitive in~$H^2_z$ because
\begin{equation*}
 w(x)=\frac{1}{z-1}\int_0^P f(s)\dd s+\int_0^x f(s)\dd s\,.
\end{equation*}
Thus the strain constraint preserves the full index for~$z\ne1$. For a mode of exponent~$\la$ the scalar eigenvalue is~$-\la^2$, with form~$m[f]$ in the first case and~$m[w']$ in the second, both in the respective~$L^2$ displacement metric. In the second case use~$u-U=w'$ and~$v=\la w$ for the mode amplitudes. The forms are closed and lower bounded on~$H^1_z$ and~$H^2_z$ since the lower order term in the latter is controlled by~$\|w'\|_2^2\le\eta\|w''\|_2^2+C_\eta\|w\|_2^2$. Both form domains embed compactly in~$L^2$, proving the claimed count. At~$z=1$ the primitive additionally requires zero mean and the boundary matrix loses rank.

\paragraph{Why the Hamiltonian structure matters.}
Take~$W(u)=-u^2/2$ and~$U=\cos x$. The same second variation has two negative directions in every nontrivial fiber. Yet the Hamiltonian equation~$u_t=\partial_x(-u_{xx}-u)$ has only imaginary exponents~$\I k(k^2-1)$ for~$k\in\Z+\alpha$. Even full accessibility under~$\partial_x$ does not settle the spectral question for a first-order Hamiltonian equation. For Euler we address this issue by reflection and a relative index in the next section.

\section{Euler growth from the magnetic index}\label{sec:index}

We use two reductions for Euler. The first composes the dispersion operator with midline reflection to obtain a self-adjoint family for real $\la>0$. The orbit projection determines its limit at $\la=0$. Even and odd directions enter the relative index with opposite signs, so we start by excluding odd negative and null directions. The second reduction, available for $a\ge0$, identifies the entire growing spectrum and counts rates above a prescribed threshold.

\subsection{The sign on the odd space}

Consider a symmetric row as in Section~\ref{sec:geometry}, with midline at zero. Put~$Jv(x,y)=v(x,-y)$. The operator~$J$ preserves each complex fiber, reverses~$D_2$ and commutes with~$T$ and~$a$. The reflection~$S_c$ instead interchanges the characters~$z$ and~$\bar z$.

\begin{lemma}\label{lem:ground}
On the vertically odd space in~$X_z$ we have~$P_zv=0$ and~$q_z[v]=\ell[v]>0$ for~$v\ne0$.
\end{lemma}

\begin{proof}
For a regular value~$s<s_\infty$ the upper part of the level is a graph over~$\{m<s\}$. Each proper interval of this set gives, upon reflection across the midline, a closed trajectory in the lift. It is fixed by~$J$, which preserves its time measure. When the set is the whole circle, there are two passing trajectories in the lift, each traversing one period on the base. By coarea the area element on a regular family is~$\dd s\dd l/|\nabla\Psi|$, where~$l$ denotes arc length. In local time coordinates~$Dv=0$ becomes~$\partial_t v=0$ distributionally. Fubini and overlapping flow boxes give constancy on almost every regular orbit. On a passing orbit the constant must vanish since one circuit multiplies it by~$z$ or~$\bar z$. On trapped orbits the projection is time averaging and kills odd functions. Critical points lie on the midline and the remaining points of critical levels form a null set by Sard's theorem and coarea. This proves the projection claim, also when there are several sublevel intervals.

On the upper half the positive solution~$p$ of~\eqref{Jacobi} gives
\begin{equation}\label{ground}
 \int_{y>0}(|\nabla v|^2-a|v|^2)=\int_{y>0}p^2|\nabla(v/p)|^2
\end{equation}
for smooth tests supported away from the midline and ends or walls. The side terms cancel since~$|v|^2$ is periodic. Odd functions have zero trace on the midline. Approximate their upper restrictions by these tests in~$H^1$ and use the right side on compact subsets. A zero of the form forces~$v/p$ constant on the connected lifted upper half. The multiplier~$z\ne1$ makes the constant zero.
\end{proof}

\subsection{A dispersion operator on one complex fiber}\label{sec:reflected}

The comparison~\eqref{magindex} leaves a dynamical question. If~$q_z$
is negative definite on a two-dimensional subspace, must there be at least two
growing Euler modes? The magnetic argument counts the negative
directions of a fixed operator. In Euler the orbit averages defining
$q_z$ describe the response to a \emph{stationary} perturbation. A
mode growing at rate~$\la$ samples the flow over a time of order
$\la^{-1}$, and the corresponding operator varies with~$\la$. We
will use the two parities differently. Reflection first makes this
response accessible to a self-adjoint crossing argument. Positivity
on the odd space will enter only at the end, to determine the sign
of the crossings counted in aggregate.

\begin{proposition}\label{prop:Euler}
Under the row hypotheses,
\begin{equation}\label{count}
 \Ne\geq n^-(q_z)\,.
\end{equation}
For signed $a$ the left side of~\eqref{count} may take the value $+\infty$ under our counting convention. If~$a\geq0$, equality holds, every growing Euler eigenvalue is real and there are no nontrivial Jordan chains at these eigenvalues in~$L^2_z$ vorticity.
\end{proposition}

We prove the lower bound first. The equality and the assertions on
multiplicity require the second reduction in Section~\ref{sec:direct}.

\paragraph{Elimination of the vorticity.}
For $\Rea\la>0$ let
\[
 Q_\la=\la(\la+D_2)^{-1},\qquad
 Q_\la v=\int_0^\infty\la e^{-\la t}\,v\circ\Phi_{-t}\dd t .
\]
Here $\Phi_t$ is the equilibrium flow and the integral converges in
$L^2_z$. In particular $Q_\la$ averages over the past for positive
real~$\la$. Multiplication by the bounded real function~$a$ commutes
with every $\Phi_t$ pullback and hence with the resolvent. This uses
only constancy on particle paths and requires no derivative of~$a$.
Every $\varphi\in X_z$ belongs to $\Dom D_2$ by the boundedness of the
equilibrium velocity. The first equation of~\eqref{Eulermode} gives
\[
 \omega=(\la+D_2)^{-1}aD\varphi=a(I-Q_\la)\varphi\in\Dom D_2 .
\]
Consequently the dispersion operator of Lin~\cite{Lin03,Lin04}
and its reflected version in $L^2_z$ are
\begin{equation}\label{physicalpencil}
 A_\la=T-a(I-Q_\la),\qquad J A_\la,\qquad
 \Dom A_\la=\Dom(JA_\la)=H_z^2\cap X_z .
\end{equation}
The wall condition is Dirichlet. A weak solution of
$T\varphi=a(I-Q_\la)\varphi$ in $X_z$ lies in this domain by elliptic
regularity, since the right hand side belongs to $L^2_z$. Conversely,
a vector in $\ker A_\la$ determines a mode by the formula for
$\omega$. This correspondence preserves geometric multiplicities
since $T$ is injective by~\eqref{gap}. The pressure in the velocity
equation is recovered from the curl-free residual by inverting
$\partial_x$ on this fiber. All horizontal frequencies are nonzero,
so the same argument applies to the magnetic equations in distributions.

\paragraph{Reversing the particle paths.}
Taking an adjoint replaces the past in the integral by the future.
If $\rho(x,y)=(x,-y)$ and $u=(\Psi_y,-\Psi_x)$, then
$u(\rho X)=-\rho u(X)$. Uniqueness of the particle paths gives
\[
 \rho\Phi_t\rho=\Phi_{-t},\qquad
 Je^{tD_2}J=e^{-tD_2},\qquad JD_2J=-D_2
\]
with equality of generator domains. Since $J$ acts only on height,
$(Jv)(x+2\pi,y)=z(Jv)(x,y)$ even for a nonreal multiplier.
Complex conjugation and reflection in a vertical axis each replace
$z$ by $\bar z$. Thus the horizontal midline is the symmetry that
allows an adjoint relation \emph{within} the prescribed complex space.

The identities $JTJ=T$, $JaJ=a$ and commutation with the resolvent give
\begin{equation}\label{eq:reversibility}
 JQ_\la J=Q_{\bar\la}^*,\qquad
 JA_\la J=A_{\bar\la}^*,\qquad
 (JA_\la)^*=JA_{\bar\la}.
\end{equation}
For the last two identities $J$ preserves $\Dom T$ and acts unitarily.
In particular, for real $\la>0$ the operator $JA_\la$ is self-adjoint
on the common domain~\eqref{physicalpencil}. Indeed its leading part
$JT=T_e\oplus(-T_o)$ is self-adjoint, and the remaining term is bounded
and self-adjoint. Left multiplication by $J$ preserves the kernel.
This is the only feature of the spectrum of $A_\la$ that we need
to preserve at a fixed~$\la$.

To see the change of sign explicitly, split the real-parameter resolvent as
\[
 Q_\la=S_\la+R_\la,\qquad
 S_\la=\la^2(\la^2-D_2^2)^{-1},\qquad
 R_\la=-\la D_2(\la^2-D_2^2)^{-1}.
\]
The self-adjoint part $S_\la$ preserves parity. The skew-adjoint part
$R_\la$ exchanges the parities. Let $A_{\la,e}$ and $A_{\la,o}$ be the
even and odd parts of $T-a+aS_\la$ and put
$Z_\la=aR_\la|_{L^2_{z,o}}$. Then
\[
 A_\la=\begin{pmatrix} A_{\la,e}&Z_\la\\-Z_\la^*&A_{\la,o}\end{pmatrix},
 \qquad
 JA_\la=\begin{pmatrix} A_{\la,e}&Z_\la\\Z_\la^*&-A_{\la,o}\end{pmatrix}.
\]
Changing the sign of the odd equation makes the two couplings adjoints
of one another. If $a$ changes sign, $S_\la\ge0$ gives no sign for
$(aS_\la v,v)$. In particular Lemma~\ref{lem:ground}, which concerns
the static form, does not by itself justify elimination of the whole
odd block for every~$\la$. We retain both parities.

\paragraph{The bounded realization and the two endpoints.}
The price of self-adjointness is that $JA_\la$ has infinitely many
positive and infinitely many negative directions. This already follows
from tests of high spatial frequency in the two parities. To compare
inertias we keep the same reference operator along the entire path.
Use the gradient inner product on $X_z$ and the inclusion $j:X_z\to L^2_z$.
In this metric the weak equation on the right half-plane reads
\begin{equation}\label{pencil}
 F_\la\varphi=0,\qquad F_\la=I-j^*a(I-Q_\la)j,\qquad j^*=T^{-1}:L^2_z\to X_z .
\end{equation}
The reflection is also a self-adjoint unitary on $X_z$. By~\eqref{eq:reversibility},
for positive real~$\la$ we have the bounded self-adjoint family
\begin{equation}\label{Bpath}
 B_\la=JF_\la=J+K_\la,\qquad K_\la=-Jj^*(I-Q_\la)aj .
\end{equation}
Under the unitary map $T^{1/2}:X_z\to L^2_z$ this is
$T^{-1/2}(JA_\la)T^{-1/2}$ in the sense of forms. In particular the
bounded realization comes from the weak equation and keeps its nullity.
The compactness of $aj$ proved above gives compactness of $K_\la$.

For real $\la>0$ the spectral multiplier of $Q_\la$ for $-\I D_2$ is
$\la/(\la+\I\tau)$. Its modulus is at most one. The spectral theorem
therefore gives the strong limits
\[
 Q_\la\longrightarrow P_z\quad(\la\downarrow0),\qquad
 Q_\la\longrightarrow I\quad(\la\to\infty).
\]
The first limit retains all stationary components, even in the
absence of a gap in the transport frequencies. We need a norm limit
of the elliptic family. In~\eqref{Bpath} the resolvent acts on the
relatively compact image by $aj$ of the unit ball, where the bounded
strong convergence is uniform. In particular
\[
 \|B_\la-B_0\|\le\|j^*\|\,\|(Q_\la-P_z)aj\|\longrightarrow0,\qquad
 B_0=JF_0,\qquad F_0=I-j^*a(I-P_z)j .
\]
The same reasoning gives $B_\infty=J$ in norm. Since $a$ commutes
with the orthogonal projection $P_z$, we have
$(F_0\varphi,\varphi)_{X_z}=q_z[\varphi]$. Thus $B_\la$ is a norm
continuous path on the compactified interval $[0,\infty]$ with the
two limiting forms explicitly known.

On $\Rea\la>0$ the compact perturbation of the identity in
\eqref{pencil} depends analytically on~$\la$. Invertibility for large
positive~$\la$ and the analytic Fredholm theorem imply that singular
parameters are isolated in this half-plane. In particular for every
$\delta>0$ there are only finitely many on the real interval
$[\delta,\infty)$. This gives local finiteness away from zero. We count by increasing finite partial sums, since this argument does not exclude accumulation at zero.

\subsection{The relative Morse index of the reflected family}\label{sec:relmorse}

We count the excess of negative directions over those of~$J$.
The reference negative space is the entire odd space. We give two
ways to compute this excess, one by projections and one by a matrix
whose size can be fixed for the entire path. The latter will also
allow a singular endpoint.

\paragraph{Convention for the index.}
Let $B$ be any self-adjoint compact perturbation of~$J$ on $X_z$.
Write $P^-_B={\bf1}_{(-\infty,0)}(B)$, $P^-_J=(I-J)/2$ and
$E^-(B)=\Ran P^-_B$. Our convention excludes the kernel, even at
an endpoint. Define
\begin{align}
 \mathfrak i(B;J)
 &=\operatorname{ind}\big(P^-_J:E^-(B)\longrightarrow X_{z,o}\big)
 \label{eq:relindex}\\
 &=\dim\big(E^-(B)\cap X_{z,e}\big)
   -\dim\big(E^-(B)^\perp\cap X_{z,o}\big).\nonumber
\end{align}
This is the index of the ordered pair $(P^-_B,P^-_J)$ in the convention
of Avron, Seiler and Simon~\cite[Section~3, p.~224]{ASS94}.
For the general relation with spectral flow for strongly indefinite
functionals see Fitzpatrick, Pejsachowicz and Recht~\cite{FPR99}.
We give the details needed here, including the orientation of the count.

In fact the essential spectrum of $B$ consists of $-1,1$, so zero
is either regular or an isolated eigenvalue of finite multiplicity.
On $\sigma(B)\cup\sigma(J)$ the negative spectral indicator agrees
with a continuous function on the real line that vanishes at zero.
Polynomial approximation on a compact interval containing both
spectra shows $P^-_B-P^-_J$ is compact. The reverse projection
$P^-_B:X_{z,o}\to E^-(B)$ is consequently an inverse modulo compact
operators. The two terms on the second line of~\eqref{eq:relindex}
are the dimensions of the kernel and cokernel of the first projection.
This argument uses no trace-class assumption.

The index is constant along a norm continuous path of such operators
of constant nullity. Indeed, near each parameter, the spectral
projection onto a small interval around zero has constant finite
rank equal to the nullity there, so no nonzero eigenvalue can enter
this interval locally. It follows that $P^-_B$ varies in norm.
Two orthogonal projections at distance less than one identify their
ranges isomorphically by projection, and the Fredholm index is locally
constant under this identification.

\paragraph{One reduction valid at every frequency.}
Choose an orthogonal finite-rank projection $\Pi$ commuting with~$J$
such that, with $R=I-\Pi$,
\[
 \sup_{0\le\la\le\infty}\|RK_\la R\|<\tfrac12 .
\]
A finite norm net for the compact family of compact operators
$K_\la$ suffices. Approximate the elements of the net by finite-rank
operators and take the span of their ranges together with their
reflections. On $\Ran R$ the operator $H_\la=RB_\la R$ is invertible
with $\|H_\la^{-1}\|\le2$, since $RJR$ is an involution there.
Define the self-adjoint matrix on $\Ran\Pi$ by
\begin{equation}\label{Schur}
 C_\la=\Pi B_\la\Pi-\Pi B_\la R(RB_\la R)^{-1}R B_\la\Pi .
\end{equation}
Write $b=\dim(\Ran\Pi\cap X_{z,o})$. We claim
\begin{equation}\label{eq:relmatrix}
 \mathfrak i(B_\la;J)=n^-(C_\la)-b,\qquad
 \dim\ker F_\la=\dim\ker C_\la .
\end{equation}
To see this set $W_\la=RB_\la\Pi$ and use the invertible triangular maps
\[
 U_t=\begin{pmatrix} I&0\\-t H_\la^{-1}W_\la&I\end{pmatrix},
 \qquad 0\le t\le1,\qquad
 U_1^* B_\la U_1=C_\la\oplus H_\la.
\]
The congruence along $U_t$ preserves nullity and differs from $B_\la$
by finite rank. On the complement the straight path from $H_\la$ to
$RJR$ is invertible throughout by the same norm bound. Hence the
relative index equals that of $C_\la\oplus RJR$. On $\Ran R$ the
negative projection is now the reference projection. On $\Ran\Pi$
a map between the two negative spaces has Fredholm index equal to
the difference of their dimensions, proving the first assertion.
Solving for the complementary coordinate gives the kernel isomorphism
$x\mapsto x-H_\la^{-1}W_\la x$ for $x\in\ker C_\la$, since $J$ is
invertible.

In particular the integer on the right of~\eqref{eq:relmatrix}
is independent of the particular choice of $\Pi$. Simply restricting
$B_\la$ to $\Ran\Pi$ would omit the second term in~\eqref{Schur}.
Here the complementary equation is solved exactly. This is useful
near a neutral mode, where even a small error may decide the sign.

\paragraph{Net crossings and geometric multiplicities.}
At a singular $\la_*>0$ let
\[
 d(\la_*)=n^-(C_{\la_*-\eta})-n^-(C_{\la_*+\eta})
\]
for $\eta>0$ sufficiently small. A negative eigenvalue passing to the
positive side contributes $+1$. Only eigenvalues zero at $\la_*$
can contribute, whence $|d(\la_*)|\le\dim\ker C_{\la_*}$.
Since $B_\infty=J$, $C_\infty=\Pi J\Pi$ on $\Ran\Pi$ and
$\mathfrak i(B_\infty;J)=0$. For every regular $\delta>0$ we get
\begin{equation}\label{eq:relflow}
 \mathfrak i(B_\delta;J)
 =\sum_{\la_*>\delta}d(\la_*),\qquad
 |\mathfrak i(B_\delta;J)|
 \le\sum_{\la_*>\delta}\dim\ker F_{\la_*}\le\Ne ,
\end{equation}
where the sums run over singular real parameters. The equality is
a telescoping sum. It is the spectral flow from $\delta$ to infinity
with the orientation just specified. Tangencies and oppositely
oriented crossings can reduce the net count. No monotonicity of the
eigenbranches or simplicity at a crossing is required.

\subsection{The static endpoint and neutral directions}\label{sec:relneutral}

\begin{proof}[Proof of the lower bound in Proposition~\ref{prop:Euler}]
For the moment assume only reversal by $J$, invariance of $a$ under $J$ and transport, and the boundedness and compactness hypotheses used above. The projection $P_z$ onto $\ker D_2$ commutes
with $J$ by reversibility, so $F_0$ preserves parity. Put
\[
 n_e=n^-(q_{z,e}),\quad n_o=n^-(q_{z,o}),\quad
 k_e=\dim\ker q_{z,e},\quad k_o=\dim\ker q_{z,o}.
\]
As $B_0=F_{0,e}\oplus(-F_{0,o})$, its even negative space has
dimension $n_e$. On the odd space the reference counts every
direction as negative. Precisely $n_o+k_o$ of these directions
are lost, because the nonpositive space of $F_{0,o}$ becomes
nonnegative for $B_0$. Consequently
\begin{equation}\label{eq:relzero}
 \mathfrak i(B_0;J)=n_e-n_o-k_o,\qquad
 \dim\ker C_0=k_e+k_o .
\end{equation}
Equivalently, $n^-(C_0)=b+n_e-n_o-k_o$. The odd kernel has already
been subtracted at this stage.

The endpoint~$\la=0$ is outside the growth interval. Each nonzero eigenvalue of the fixed matrix~$C_0$ keeps its sign under a sufficiently small perturbation, and at most~$k_e+k_o$ further eigenvalues can become negative. Thus for every sufficiently small regular~$\delta>0$,
\begin{equation}\label{neutral}
 n_e-n_o-k_o\leq n^-(C_\delta)-b\leq n_e-n_o+k_e .
\end{equation}
This estimate does not differentiate $Q_\la$ at zero. It holds even
if the null directions cannot be followed by analytic eigenbranches
to the endpoint. Taking the distance of the interval in~\eqref{neutral}
from zero in~\eqref{eq:relflow} gives
\begin{equation}\label{relative}
 \Ne\geq\max\{0,n_e-n_o-k_o,n_o-n_e-k_e\}.
\end{equation}
For a row, Lemma~\ref{lem:ground} gives $n_o=k_o=0$.
The lower end of~\eqref{neutral} is then $n_e=n^-(q_z)$ for
\emph{every} value of $k_e$. This proves~\eqref{count}.
\end{proof}

Together with~\eqref{magindex} this gives $\Ne\ge\Nm$. In particular
a two-dimensional accessible subspace of strictly negative energy forces at least two real
growing Euler modes counted geometrically. This includes the case
of even negative index, for which a criterion using only a change
of parity of the Morse index would be inconclusive. For the earlier
dispersion criteria and their Birman--Schwinger formulation see
\cite{Lin03,Lin04,LV}.

\paragraph{Relation to Vlasov--Maxwell instability.}
In their proof of instability for three-dimensional cylindrically symmetric equilibria, Lin and Strauss~\cite{LS08} face a similar counting problem. As the growth parameter $\la$ tends to zero, a characteristic resolvent converges to the projection onto transport invariants. Under their monotonicity assumption on the particle energy distribution, they eliminate the scalar potential. The resulting self-adjoint field matrix has diagonal blocks $\mathcal L^\la$ and $-\mathcal A_4^\la$. The latter contributes infinitely many negative directions.

Lin and Strauss restrict the second field variable to an $n$-dimensional space. Under their instability hypothesis, for sufficiently large $n$ the truncated matrix has at least $n+1$ negative eigenvalues at small positive $\la$ and at most $n$ at large $\la$. The change in index forces a kernel at an intermediate parameter (see Lemmas~5.3, 6.1 and 6.2 in the preprint version of~\cite{LS08}). They use these kernels to construct approximate growing modes and obtain a nonzero mode in the limit. For periodic magnetic equilibria, the three-component formulation in~\cite[\S9]{LS08} also accounts for the sign of a scalar block in addition to the difference of two elliptic indices.

The subtraction of $b$ in~\eqref{eq:relmatrix} plays the role of
subtracting the background dimension $n$. Two features of the present
equations allow a direct implementation. The two blocks here come from
the parity of a single streamfunction. Their opposite signs result
from reversing the direction of transport. Also the fixed nontrivial
Bloch frequency gives the gap~\eqref{gap}. Together with compactness
of $aj$ this makes the whole reflected family a norm continuous compact
perturbation of one involution, including both endpoints. We may solve
the complementary equation with a single finite-dimensional space
held fixed. In this setting the matrix nullities already count exact
modes, and~\eqref{eq:relzero} identifies the correction when the
limiting odd block has a kernel.

\paragraph{What the relative index can miss.}
A finite-dimensional example isolates a limitation of the argument.
On two copies of $\C^2$, corresponding to the two parities, take
\[
 J=\begin{pmatrix}I&0\\0&-I\end{pmatrix},\quad
 D=\begin{pmatrix}0&-V\\ V&0\end{pmatrix},\quad
 a=\begin{pmatrix}A&0\\0&A\end{pmatrix},\quad
 V=\operatorname{diag}(3,1),\quad A=\operatorname{diag}(6,-6).
\]
Let $v=(1,1)/\sqrt2$, let $\Pi_v$ project onto $\C v$, and put
$T_e=\Pi_v+100(I-\Pi_v)$, $T_o=100I$. These matrices obey the commutation
and reversal identities used above. Since $D$ is invertible,
$F_0$ in the energy metric represents $T-a$. Both parity blocks of
this form are positive. Indeed $T_e-A$ has determinant $100-36$
and positive trace. The endpoint relative index is zero.

For real $\la\ge0$ put
\[
 W_\la=A V^2(\la^2+V^2)^{-1},\qquad
 Z_\la=A\la V(\la^2+V^2)^{-1}.
\]
The odd block $T_o-W_\la$ is bounded below by $94I$, so elimination
in the reflected problem gives the even matrix
\[
 T_e-W_\la+Z_\la(T_o-W_\la)^{-1}Z_\la^* .
\]
It is positive at zero and at infinity. At $\la=\sqrt3$ its value
on $v$ is at most $1-3/2+9/94<0$, since $\|Z_\la\|\le3$.
In fact, writing $q=\lambda^2$, the determinant of the even matrix is
\[
 \frac{4(62500q^2-806375q+358704)}{(50q+53)(50q+423)}.
\]
The numerator changes sign twice on $q>0$. Thus the two simple
crossings contribute $-1$ and $+1$ in order. The endpoint index
misses both. This finite example concerns the operator identities
alone. The next formula detects such cancellations in the row problem.
Nonreal growing eigenvalues are outside this real-axis calculation.

\subsection{The sign of an individual crossing}\label{sec:orient}

The endpoint inequality measures a net change. One can also tell which
modes contribute with the opposite sign, without following eigenvalue
branches or differentiating the eigenfunctions.

\begin{proposition}[Crossing form]\label{prop:crossform}
For a row in a nontrivial character and a positive real singular parameter $\lambda$, put
$G_\lambda=\ker F_\lambda$. For $\varphi\in G_\lambda$ let
$g=(\lambda+D_2)^{-1}\varphi$ and denote its odd part by $g_o$.
Write $L_o$ for the odd part of $T-a$. On $G_\lambda$ the crossing
form is
\begin{equation}\label{eq:orientation}
 \Gamma_\lambda[\varphi]=(B'_\lambda\varphi,\varphi)_{X_z}
 =2\lambda\big((a g_o,g_o)_2+(a g_o,L_o^{-1}a g_o)_2\big).
\end{equation}
Its radical corresponds to the eigenvectors that extend to a Jordan
chain of length at least two in vorticity. In particular a nondegenerate
crossing contributes
$d(\lambda)=n^+(\Gamma_\lambda)-n^-(\Gamma_\lambda)$.
For every row,
\begin{equation}\label{eq:extra}
 \Ne\ \ge\ n^-(q_z)+2\sum_{\lambda>0}n^-(\Gamma_\lambda),
\end{equation}
where the sum runs over the real crossings, with the convention of
increasing finite partial sums. If $a\ge0$ all these crossing forms
are positive definite.
\end{proposition}

\begin{proof}
Lemma~\ref{lem:ground} and compactness make the odd form coercive
in $X_z$, so~\eqref{gap} gives a bounded positive odd inverse.
For $R=(\lambda+D_2)^{-1}$, differentiation gives $A'_\lambda=aD_2R^2$.
Since $JR=R^*J$ and $a$ commutes with $R$, the derivative pairing is
\[
 (JaDg,g)_2=-2\Rea(a g_o,Dg_e)_2 .
\]
Here $Dg_e=\varphi_o-\lambda g_o$ and the odd equation reads
$L_o\varphi_o=-\lambda a g_o$. Substitution proves~\eqref{eq:orientation}.
For $a\ge0$, equality forces $a g_o=0$ and then $aDg_o=D(a g_o)=0$.
The even equation $T\varphi_e=aDg_o$ gives $\varphi_e=0$, while the
odd inverse gives $\varphi_o=0$.

For the chain assertion, write $\omega=T\varphi=aDR\varphi$.
A second vector with potential $\psi$ must satisfy
$(\lambda+D_2)T\psi=aD_2\psi-\omega$.
Solving the transport equation gives the equivalent equation
$A_\lambda\psi=-R\omega=-A'_\lambda\varphi$.
In the gradient metric this is
$B_\lambda\psi=-B'_\lambda\varphi$.
The weak equation gives $\psi\in\Dom T$ and $T\psi\in\Dom D_2$ by
the same inversion, so it loses no domain conditions.
Self-adjoint Fredholm solvability is exactly membership of $\varphi$
in the radical of the polarized form.

Finally use the fixed finite-dimensional reduction~\eqref{Schur}.
The lift $x\mapsto x-H_\lambda^{-1}W_\lambda x$ identifies
$\ker C_\lambda$ with $G_\lambda$. Differentiating the form on
the lifted vectors gives $C'_\lambda$ on this kernel, since both
derivatives of the lift pair with zero. Thus its derivative there
is congruent to $\Gamma_\lambda$. Eliminate the orthogonal complement
of $\ker C_\lambda$ in $\Ran\Pi$ for $C_{\lambda+s}$. This block
has locally constant inertia. The remaining matrix in the lifted
coordinates is $s\Gamma_\lambda+O(s^2)$ since the off-diagonal
blocks vanish at zero.

If $m=\dim G_\lambda$, at least $n^-(\Gamma_\lambda)$ directions
are positive on the left and negative on the right. Hence
\[
 d(\lambda)\le m-2n^-(\Gamma_\lambda).
\]
For a nonsingular derivative the counts on each side are exact.
Sum from a small regular $\delta$ to infinity and use
\eqref{eq:relflow} and~\eqref{neutral} with $n_o=k_o=0$.
Letting $\delta$ approach zero through regular values gives~\eqref{eq:extra}.
\end{proof}

The second term of~\eqref{eq:orientation} is nonnegative.
A reversed crossing therefore requires~$\int a|g_o|^2<0$ for some kernel vector. When $a\ge0$ we still
need to exclude nonreal growth and count all rates. The next reduction
does both.

\subsection{A fixed self-adjoint operator for Euler}\label{sec:direct}

Assume now that~$a\geq0$. There is a second reduction in which the spectral parameter is~$-\la^2$. It gives the equality case of Proposition~\ref{prop:Euler} and a variational principle for each growing rate. We use~$R_0=I-P_z$, $W=\Ran R_0$ in~$L^2_z$ and put
\[
 C=R_0\sqrt a\,j:X_z\longrightarrow W,\qquad M_W=I-CC^*.
\]
The subscripts~$e,o$ denote vertical parities, also on~$W$. The compact map~$C$ preserves parity. Since~$I-C^*C$ represents~$q_z$, the singular-value correspondence on each parity gives
\begin{equation}\label{singindices}
 n^-(M_W)=n^-(q_z),\qquad M_o\geq c_z I\quad(c_z>0).
\end{equation}
In the second assertion we used Lemma~\ref{lem:ground} and compactness to exclude both eigenvalues above one and an eigenvalue at one of~$C_oC_o^*$. No uniform lower bound in~$z$ is assumed.

\begin{proposition}\label{prop:rayE}
Write~$D_o:\Dom D_2\cap W_o\to W_e$ for the restriction of $D_2$ to odd functions, and let
\[
 B=-D_o M_o^{1/2},\qquad
 \Dom B=M_o^{-1/2}(\Dom D_2\cap W_o).
\]
The growing eigenvalues in vorticity correspond with multiplicities to the negative eigenvalues~$-\la^2$ of~$B^*M_eB$ on~$W_o$ with domain~\eqref{blockdom}. They are real and semisimple, and~$\Ne=n^-(q_z)$. For $\eta\in\Dom D_2\cap W_o$ put
\begin{align}
 \mathcal N[\eta]&=(\sqrt a\,D_2\eta,T^{-1}\sqrt a\,D_2\eta)_2-\|D_2\eta\|_2^2,\label{Enum}\\
 \mathcal H[\eta]&=(M_o^{-1}\eta,\eta)_2
 =\|\eta\|_2^2+(\sqrt a\,\eta,L_o^{-1}\sqrt a\,\eta)_2,\label{Eden}
\end{align}
where~$L_o$ is the odd part of~$T-a$ on~$L^2_z$. The number of exponents above~$\rho\geq0$ is the positive index of~$\mathcal N-\rho^2\mathcal H$. In particular, when growth occurs,
\begin{equation}\label{rayE}
 \gamma_{\rm E}^2=\max_{0\ne\eta\in\Dom D_2\cap W_o}\frac{\mathcal N[\eta]}{\mathcal H[\eta]} .
\end{equation}
\end{proposition}

\begin{proof}
\emph{Lifting vorticity.}
The vorticity generator~$-D_2+aD_2T^{-1}$ on~$\Dom D_2$ is a compact perturbation of~$-D_2$, since~$T^{-1}:L^2_z\to H^2_z$ is bounded, $\nabla u$ is bounded and~$aj$ compact. In a channel~$DT^{-1}\omega$ has zero trace because~$T^{-1}\omega$ has constant wall trace and transport is tangent to the wall. Its spectrum in the open right half-plane consists of isolated eigenvalues of finite algebraic multiplicity, by the resolvent identity and analytic Fredholm theory.

Let~$\omega_j$ be a chain for such an eigenvalue~$\la$, with~$\omega_0=0$ and~$(\la+D_2)\omega_j=aD\varphi_j-\omega_{j-1}$, where~$\varphi_j=T^{-1}\omega_j$. Starting with~$w_0=0$, set
\begin{equation*}
 w_j=\sqrt a\,(I-Q_\la)\varphi_j-(\la+D_2)^{-1}w_{j-1}\,.
\end{equation*}
Then~$w_j\in W\cap\Dom D_2$, $\sqrt a\,w_j=\omega_j$, $C^*w_j=\varphi_j$ and
\begin{equation*}
 -D_2M_W w_j=\la w_j+w_{j-1}\,.
\end{equation*}
The equality~$C^*w_j=\varphi_j$ follows from~$C^*=j^*\sqrt a$ on~$W$. All these identities follow inductively from the commutation of multiplication by~$\sqrt a$ with the resolvent and~$P_z$. Here~$M_W w_j\in\Dom D_2$ since~$D_2 C=\sqrt a\,D_2j$ is bounded from~$X_z$ to~$L^2_z$. This identity uses commutation with the flow, so no derivative of~$\sqrt a$ in a transverse direction is needed. In particular~$\Dom(D_2 M_W)=\Dom D_2\cap W$. Conversely a growing eigenvector~$w$ of~$-D_2M_W$ yields~$\omega=\sqrt a\,w$ by multiplication. If~$\omega=0$ then~$C^*w=0$ and~$(\la+D_2)w=0$, forcing~$w=0$. The two eigenvector maps are inverse by solving this resolvent equation with the forcing~$\sqrt a\,D\varphi$. The lift preserves independence of chains, even if~$a$ vanishes.

\emph{Domains of the parity blocks.}
The projections onto~$W$ and onto the two parities preserve~$\Dom D_2$. The first commutes with transport and the other two are interchanged through it. Thus~$D_o$ is densely defined and closed, with~$D_o^*=-D_2|_{\Dom D_2\cap W_e}$ by skew-adjointness on~$W$. In particular~$\overline{\Ran D_o}=W_e$. Since~$M_o^{1/2}$ is boundedly invertible, $B$ is closed and densely defined,
\[
 B^*=-M_o^{1/2}D_o^*,\qquad \Dom B^*=\Dom D_2\cap W_e .
\]
For~$K=C_e C_e^*$ the operator~$B^*K$ is compact, since~$D_2 C_e$ is bounded and~$C_e^*$ compact. Under the bounded invertible change
\[
 (u,v)=(w_e,M_o^{1/2}w_o)
\]
the generator~$-D_2M_W$ becomes~\eqref{blockgen} with~$M=M_e$. Indeed~$M_o^{1/2}v=M_o w_o$ lies in~$\Dom D_2$ exactly when~$w_o$ does, and~$u\in\Dom B^*$ exactly when~$w_e\in\Dom D_2$. Its equations are~$\la u=Bv$, $\la v=-B^*M_eu$. Theorem~\ref{thm:block} and~\eqref{singindices} prove the spectral assertions, using~$\overline{\Ran B}=W_e$.

\emph{The two energies.}
Put~$\eta=M_o^{1/2}v$. Then~$Bv=-D_2\eta$ and~$\|v\|^2=\mathcal H[\eta]$. The negative of the scalar form in Theorem~\ref{thm:block} is~\eqref{Enum}. Every odd function belongs to~$W$ by Lemma~\ref{lem:ground} and density. On this space
\[
 M_o^{-1}=I+C_o(I-C_o^*C_o)^{-1}C_o^*
          =I+\sqrt a\,L_o^{-1}\sqrt a .
\]
The first identity follows by multiplication. For the second, solve the odd form equation with right side~$\sqrt a\,\eta$ in~$X_z$. The coercivity from~\eqref{singindices} and~\eqref{gap} gives the bounded odd inverse on~$L^2_z$. This proves~\eqref{Eden} and the assertion follows from~\eqref{threshold}.
\end{proof}

Together with~\eqref{magindex} and Theorem~\ref{thm:cut} this gives the comparison
\begin{equation}\label{mainbound}
 1\leq\Nm=n^-(\ell|_{\mathcal R_z})\leq n^-(q_z)\leq\Ne
\end{equation}
on every row. At~$\alpha=1/2$, whenever the row has the reflection symmetry $S_c$, this reflection also preserves the character. The two horizontal parity blocks of~$q_{-1}$ then contribute the sum of their negative indices to the Euler lower bound, even if either block has a kernel. The periodic sector of the double cover plays no role.

\subsection{Compact intervals of phases and multiple periods}

The proofs so far give the index comparison, including all the claims about reality and multiplicity. Reversing the orientation of~$\Psi$ changes~$D$ to~$-D$ while preserving the magnetic form. For Euler this reversal is implemented by~$J$. The magnetic estimate in Theorem~\ref{thm:cut} holds for arbitrary signs of~$a$. We give the compact-interval Euler estimate without a sign assumption.

For Euler, fix a regular~$\delta$ as in~\eqref{neutral} at~$\alpha_0$. On periodic representatives use the unitary identification from~$L^2$ to the gradient space given by~$T_\alpha^{-1/2}$, where~$T_\alpha=-(\partial_x+\I\alpha)^2-\partial_y^2$ with Dirichlet conditions in a channel. Horizontal Fourier series and the spectral theorem in~$y$ give norm continuity of~$T_\alpha^{-1/2}:L^2\to H^1$ locally in~$\alpha$. Indeed the symbol is~$((n+\alpha)^2+\eta^2)^{-1/2}$ with vertical spectral variable~$\eta$ and a uniform gap. Transport becomes~$D+\I\alpha p$ and the resolvent identity gives
\begin{equation*}
 \|Q_{\la,\alpha}-Q_{\la,\alpha_0}\|\leq |\alpha-\alpha_0|\|p\|_\infty/\la
 \qquad(\la\geq\delta)\,.
\end{equation*}
Thus~\eqref{Bpath} in the fixed space varies continuously in~$\alpha$ uniformly on~$[\delta,\infty]$. The same finite projection as at~$\alpha_0$ works there for nearby phases, with complementary norm bound less than one. The endpoint inertias persist and force a positive real root above~$\delta$. Covering the compact phase interval by finitely many such neighborhoods and taking the smallest of their bounds gives the assertion.

On an~$m$-fold cover the shift by one period has characters~$z=e^{2\pi\I j/m}$, $0\leq j<m$. Distinct characters give independent modes. Conjugate characters pair into real modes by real and imaginary parts and the character~$-1$, when present, admits a real mode by conjugation. This proves the real dimension bound.

The same argument yields perturbations of finite energy on the entire plane or infinite strip. Their construction by integration over phases is given in Appendix~\ref{app:operators}. This completes the proofs of the linear instability assertions in Section~\ref{sec:intro} for general rows.

\section{The role of the walls and the current law}\label{sec:examples}
The examples show how the wall geometry and the sign of the current derivative enter the proof. Stagnation at a wall can increase the cost of the displacement. A wall level crossing the interior can eliminate magnetic growth in every nontrivial character. In the cylinder, a change of sign of the current derivative is compatible with the geometry and the instability of Theorem~\ref{thm:main}.
\subsection{Stagnation at a wall}\label{rmk:channel}

Take~$|y|\leq1/2$, $\kappa=\sqrt{1+\pi^2}$ and
\begin{equation*}
 \Psi(x,y)=\cos x\cos(\pi y)-A\cos(\kappa y),\qquad
 A\geq\frac{\pi}{\kappa\sin(\kappa/2)}\,.
\end{equation*}
Then~$-\Delta\Psi=\kappa^2\Psi$ and the two walls have the same value. The ratio~$\sin(\kappa y)/\sin(\pi y)$ is strictly decreasing on~$0<y\leq1/2$, since~$t\cot t$ decreases on~$(0,\pi)$. Thus
\begin{equation*}
 p(x,y)\geq A\kappa\sin(\kappa y)-\pi\sin(\pi y)>0\quad(0<y<1/2).
\end{equation*}
The midline extrema are at~$0$ and~$\pi$. Both channel theorems apply even at equality in the lower bound on~$A$, when the field vanishes at~$(0,\pm1/2)$. This realizes the additional wall cost in Proposition~\ref{prop:price}. At equality $p(x,1/2)=\pi(1-\cos x)$ and $\Psi_{yy}(0,1/2)=A\kappa^2\cos(\kappa/2)$. The two wall integrals together give $4\pi^2$, so
\[
 A_b=-\frac{2\pi}{\kappa}\tan(\kappa/2)>0 .
\]
For each strictly larger $A$ the coefficient $A_b$ vanishes. The logarithmic equivalent is for a fixed profile and need not be uniform up to wall stagnation.

At~$A=0$ each connected level component on the closed base channel is fixed by~$x\mapsto2\pi-x$, including the connected zero level formed by the walls and nodal segments. The common wall level now passes through the interior. In every nontrivial fiber the magnetic index is zero. Indeed split the strip between consecutive vertical zeros of~$\cos x$ into rectangles of width~$\pi$. Transport is tangent to the boundary of each rectangle, so every accessible flux has zero integral there. In one rectangle write~$f=b(y)+r(x,y)$ with~$b$ its horizontal mean. Both parts vanish at the walls and are orthogonal in energy and in~$L^2$. The mean~$b$ has zero integral and extends periodically in~$H^1$ with period one, hence~$\|b'\|_2^2\geq4\pi^2\|b\|_2^2$. Neumann Poincar\'e in~$x$ and Dirichlet Poincar\'e in~$y$ give~$\|\nabla r\|_2^2\geq(1+\pi^2)\|r\|_2^2$. Summation gives~$\ell[f]\geq0$. This example also illustrates why the lift of a contour to the perturbed period matters.

\subsection{Rows beyond the Liouville equation}

The sign of the derivative of the current law can change even for rows arbitrarily close to a fixed Fadeev profile. We construct these examples at fixed period. The far-field slope is allowed to vary, which removes one scalar obstruction in the horizontal mean.

\begin{proposition}\label{prop:examples}
Fix~$0<\eps<1$. Suppose~$H\in C^\infty(\R)$ is real and~$H^{(j)}(s)=O((1+s)^{-3-j})$ as~$s\to+\infty$ for~$0\leq j\leq2$. For all sufficiently small real~$\eta$ there are smooth solutions of
\begin{equation}\label{laws}
 -\Delta\Psi=-e^{-2\Psi}+\eta H(\Psi)
\end{equation}
satisfying~\eqref{row} with exactly two critical points and unbounded above, even in each variable, with minimal horizontal period~$2\pi$. They converge to~$\Psi_\eps$ in~$C^2$ on compact strips as~$\eta\to0$ and their limiting outward speeds tend to one.
\end{proposition}

\begin{proof}
Work in the real even-even spaces. Let~$\tau$ be smooth and even with~$\tau(y)=|y|$ for~$|y|\geq2$. Define
\begin{align*}
 \mathcal Y&=\{f:(1+y^2)f\in L^2\}\,,\\
 \X&=\{b\tau+v:b\in\R,\ v\in H^2,\ \Delta v\in\mathcal Y\}\,,
\end{align*}
with the weighted norm on~$\mathcal Y$ and norm~$|b|+\|v\|_{H^2}+\|\Delta v\|_{\mathcal Y}$ on~$\X$. The free map~$-\Delta:\X\to\mathcal Y$ is an isomorphism. For the nonzero horizontal frequencies use Fourier inversion with gap one. For the mean~$f_0$ the solution on~$y\geq0$ is
\begin{equation*}
 b y-\int_y^\infty(s-y)f_0(s)\dd s,\qquad b=-\int_0^\infty f_0(s)\dd s\,.
\end{equation*}
It has derivative zero at the origin. After subtracting~$b\tau$, its~$H^2$ bound follows by applying the tail Hardy inequalities
\begin{equation*}
 \left\|t^j\int_t^\infty g(s)\dd s\right\|_2
 \leq\frac{2}{2j+1}\|t^{j+1}g\|_2,\qquad j=0,1\,,
\end{equation*}
obtained by integration by parts and Cauchy--Schwarz first for compactly supported functions. The prescribed mean asymptotics exclude a constant ambiguity.

The map~$L_\eps=-\Delta-a_\eps:\X\to\mathcal Y$ is Fredholm of index zero by exponential decay of~$a_\eps$ and local compactness. If~$L_\eps(b\tau+v)=0$, pair with~$r=\partial_\eps\Psi_\eps$, which solves~$L_\eps r=0$ and tends to~$\eps/(1-\eps^2)$ at the two ends. Its derivative in~$y$ decays exponentially. Green's formula on expanding strips gives~$4\pi b\eps/(1-\eps^2)=0$, since~$v,v_y$ tend to zero in horizontal~$L^2$ by~$H^2$ regularity. Thus~$b=0$. For the remaining periodic kernel use the elementary identity~\eqref{jets} in the proof of Lemma~\ref{lem:local}. The harmonic expressions vanish also in periodic~$L^2$, so~$v$ is a combination of~\eqref{three}. Only the last is even in both variables, and its limit is~$\eps\ne0$. Thus~$v=0$ and~$L_\eps$ is invertible.

Substitute~$\Psi=\Psi_\eps+b\tau+v$ in~\eqref{laws}. Near zero in~$\X$ this function is bounded below by~$|y|/2-C$. Each variation is bounded pointwise by~$C(1+|y|)$ times its~$\X$ norm. Thus the residual defines a~$C^1$ map into~$\mathcal Y$. Indeed the nonlinear terms and their first two variations have tails bounded by~$C(1+|y|)^{-3}$ for variations in the unit ball. The derivative in the unknown at~$\eta=0$ and zero correction is~$L_\eps$. The implicit function theorem supplies a small solution.

Interior estimates give convergence in~$C^2$ on compact strips and uniform smallness of~$\nabla v$ at the ends by the equation for~$v$ and the~$H^2$ bound. In particular the outward derivative approaches~$1+b$, since the local~$H^2$ norms of~$v$ and the supremum of~$|\Delta v|$ on translated end strips tend to zero. Near the midline use evenness and the positive lower bound of~$\partial_y^2\Psi_\eps(x,0)$. On intermediate strips use~$\partial_y\Psi_\eps>0$, and on the tails use convergence of the derivative perturbation uniformly to zero as~$\eta\to0$. This proves the vertical sign. The two simple midline critical points persist on the two axes by evenness and~$C^2$ convergence. Uniqueness of the minimum gives the minimal period. Finally~$G'(\Psi)=O((1+|y|)^{-4})$ on the tails, which implies~\eqref{tail}.
\end{proof}

For sufficiently small~$\eta>0$, $H(s)=-e^{-4s}$ yields a law with positive derivative, whereas~$H(s)=e^{-s}$ gives~$G'(\Psi)=e^{-\Psi}(2e^{-\Psi}-\eta)$, positive near the center and negative on both distant ends. With~$H(s)=-(1+s^2)^{-3/2}$ the derivative has algebraic tails of order~$|y|^{-4}$. The same geometric construction produces growth in both equations for all three laws.

\section{The common vorticity law and a spectrally stable flow}\label{sec:branches}

The common law in~\eqref{steady} relates the two passing streamlines at the same stream value. Steadiness alone only fixes the vorticity along each streamline. This distinction matters even for a smooth flow with just one center and one saddle. We construct such a flow with all vorticity variation on the upper passing branch. The magnetic field is unstable in every nontrivial character. For Euler the static form still has two negative directions in each such character, yet the spectrum stays on the imaginary axis.

\subsection{Where the common law enters}

For the local calculation assume $\Psi\in C^3$ and write $\omega_0=-\Delta\Psi$. We use $Da=0$ to mean invariance under the flow, which makes sense even for continuous $a$. On the regular set the steady equation $D\omega_0=0$ implies
\begin{equation}\label{br:local}
 \nabla\omega_0=a\nabla\Psi,\qquad
 a=\frac{\nabla\omega_0\cdot\nabla\Psi}{|\nabla\Psi|^2},\qquad Da=0 .
\end{equation}
Indeed $\omega_0$ is a function of $\Psi$ in a flow box, and $a$ is its derivative there. For smooth data the quotient extends smoothly through an interior Morse critical point. Use $v=\nabla\Psi$ as coordinates and write $b(v)=\nabla\omega_0$. The relation $b_1v_2=b_2v_1$ gives $b_i=0$ on $v_i=0$. Smooth division gives $b_i=v_i a_i$, and the two factors agree by continuity.

Elgindi, Huang, Said and Xie~\cite{EH} give a related classification for analytic steady flows on bounded simply connected domains with analytic boundary. Here there are two passing branches. We assume a bounded real invariant $a$ whenever we use~\eqref{br:local} globally.

For the continuation argument assume $\Psi$ is smooth. In the usual one-eye geometry, with the center a minimum, write $G_0$ on the trapped family and $G_\pm$ on the two passing families. Near a regular point of either separatrix arc, a transverse section with coordinate $\Psi$ gives a smooth continuation of $G_0$ to the adjacent passing law. Thus all jets of the two passing laws match at the saddle value. For real analytic profiles the two continuations agree, first near that value and then on their common interval of regular values by analytic continuation. This observation concerns the interior. Endpoint bounds in~\eqref{steady} still have to be checked. In the smooth category even agreement throughout a neighborhood of the eye leaves freedom on the outer levels.

\paragraph{Geometry.}
In Section~\ref{sec:geometry} the comparison across a horizontal line involves reflected points which may lie in different families. Writing $\Psi^r(x,y)=\Psi(x,2s-y)$, the common law gives
\[
 -\Delta(\Psi-\Psi^r)=
 \left(\int_0^1G'\big(\Psi^r+\theta(\Psi-\Psi^r)\big)\dd\theta\right)
 (\Psi-\Psi^r).
\]
With different laws the left side can be nonzero where the difference vanishes. On the cylinder the comparison of inverse heights also cancels the values of a common primitive of $G$ in the slice energy at equal stream heights. Separate primitives need not cancel. A comparison confined to a single family can still use its own divided differences. In particular, reflection in a vertical line preserving the two families separately is compatible with unequal laws.

\paragraph{The cut and the magnetic equation.}
The Jacobi equations~\eqref{Jacobi} follow directly from~\eqref{br:local}. In a channel the proof of Theorem~\ref{thm:cut} therefore applies under~\eqref{br:local} in place of~\eqref{steady}, with the same regularity and cut assumptions. The field $B=\nabla^\perp\Psi$ admits a periodic equilibrium pressure because the closed one-form $\omega_0\,\dd\Psi$ has zero period along a wall, and
$(B\cdot\nabla)B=\nabla(|B|^2/2)+\omega_0\nabla\Psi$.
In Proposition~\ref{prop:access} the primitive is corrected by a function of the stream value on \emph{each} side of the critical height. The matching calculation uses the vanishing velocity at the saddle and the Jacobi equation for $h$. Neither step compares vorticities at opposite heights. On the cylinder the estimates justifying the primitive at infinity would also be needed.

\paragraph{The Euler pencil.}
Equation~\eqref{Eulermode}, the transport resolvent and its zero-frequency projection follow from~\eqref{br:local}. What is lost is the route from a negative direction to a crossing. Reflection in the horizontal midline preserves every complex fiber, reverses transport and provides a positive odd block by the sign of $\Psi_y$ above the midline. Reflection in a vertical axis sends $z$ to $\bar z$. Composing it with conjugation gives an antilinear map, whereas the self-adjoint pencil uses a complex-linear involution. Even at pairing, where the vertical reflection itself preserves the fiber, its two parity indices can balance.

To see how cancellation can occur, take $z=-1$ in a channel and use reflection about the straight saddle cut of Theorem~\ref{thm:cut}. The cut translation $h_{\rm c}$ is even under this reflection. Indeed $h$ changes sign under reflection inside the cell, and antiperiodic extension across the cut supplies a second minus sign. Accessibility gives $q_z[h_{\rm c}]=0$. The conormal jump makes $q_z(h_{\rm c},\cdot)=\ell(h_{\rm c},\cdot)$ nonzero, and projecting a test onto its even part preserves this pairing. Thus $n_e\ge1$. Strict positivity of the odd form would give pairing instability by~\eqref{relative}, which uses only reversibility and the operator hypotheses. In the next example the odd form has one negative direction as well.

\begin{theorem}[Unequal passing laws]\label{thm:bandrow}
There exist smooth steady Euler flows of least horizontal period $P$ in a finite flat channel with all the following properties.
\begin{enumerate}[label=\textup{(\roman*)}]
\item The streamfunction vanishes on the walls, is strictly negative inside and has no wall stagnation. There is one Morse minimum and one Morse saddle per period. In suitable coordinates $\Psi(-X,y)=\Psi(X,y)$ and $\Psi_X<0$ for $0<X<P/2$ in the interior.
\item The coefficient in~\eqref{br:local} is smooth and nonnegative. It is supported in an upper passing band. The two passing laws differ, and the streamfunction is not symmetric about any horizontal line.
\item The Euler spectrum on $L^2$ vorticity is contained in $\I\R$ for \emph{every} character, including the periodic one at fixed flux. For each $z\ne1$, $n^-(q_z)=2$ and $\ker q_z=0$. At $z=-1$ there is one negative direction of each parity under reflection across the vertical axis.
\item The static magnetic field with the same streamfunction has a growing mode for every $z\ne1$.
\end{enumerate}
\end{theorem}

\paragraph{Proof strategy.}
We start with a shear whose vorticity varies only in a narrow band and bifurcate at the first horizontal harmonic. The cut then gives (iv). For (iii), a vorticity eigenfunction with $\Rea\la\ne0$ must be supported in the band. In streamline coordinates the eigenvalue equation there becomes a self-adjoint pencil for real wave speed. At a suitable speed $g$ its quadratic form has just one negative direction. A real wave accounts for that direction and excludes every nonreal speed.

The difficulty is uniformity as the phase approaches zero. The two first harmonics become neutral at the limiting shear. We separate the translation, which stays neutral at zero phase, from the other harmonic, whose sign is decided by a quadratic correction in the amplitude. The same separation will control the Euler group in Corollary~\ref{cor:bandgrowth}.

\paragraph{Parameters in Theorem~\ref{thm:bandrow} and Corollary~\ref{cor:bandgrowth}.}
Choose the half-width $d>0$ of the band sufficiently small. In particular this isolates a simple vertical eigenvalue. Next fix $0<\kappa<\kappa_0(d)$ and tune the upper wall so that this eigenvalue vanishes at wave number $\kappa$. There is then a common $t_0(d,\kappa)>0$ for which the theorem holds at every amplitude $-t_0<t<0$ and every phase. We use $t$ for amplitude and $\tau$ for time throughout the construction. Remainders in the amplitude expansion may depend on $d,\kappa$.

The corollary fixes one such $t$. The upper bound $C(1+|\tau|)$ for the vorticity group is uniform in phase. The periodic sector supplies a matching lower bound on every finite cover. As $\alpha\to0$ the inverse of the shifted operator stays bounded after rescaling the translation coordinate. At zero phase the unscaled operator is invertible on the orthogonal complement of the translation. Both inverse bounds deteriorate as $t\to0$, when a second neutral direction appears. We quantify this loss in the proof of the corollary.

\subsection{Tuning a shear at one horizontal frequency}

Use $x=kX$ of period $2\pi$, so $P=2\pi/k$ and $\Delta_k=k^2\partial_{xx}+\partial_{yy}$. Horizontal integrals in the construction use $\dd x/(2\pi)$. We use $k$ for the wave number along the branch and $\kappa$ for its value at bifurcation. A common rescaling of both spatial coordinates restores period $2\pi$ when applying the cut theorem.

The walls are at $-L,R$, where $L=3$ and $R$ is near $3/2$. Let $\dd\varpi(s)=\rho(s)\dd s$ be a smooth even probability density obtained by dilating a fixed bump to $[-d,d]$, positive inside. Put
\begin{equation}\label{br:shear}
 U_*=\frac{L^2+\int s^2\dd\varpi(s)}{2(L+R)},\qquad
 U(y)=U_*+y-\int (y-s)_+\dd\varpi(s),\qquad
 \Psi_b(y)=\int_{-L}^y U(r)\dd r .
\end{equation}
Integration gives $\Psi_b(R)=0$. Below the band $U=U_*+y$, above it $U=U_*$, and on it $U\ge c>0$ for small $d$. Its only zero $-U_*$ lies well below the band. Since $U''=-\rho$, the shear vorticity varies only on the upper branch, with derivative $\rho/U$ in stream value.

In the limit $d\to0$ the shear has two layers of constant vorticity separated by a single interface. Doak, Matthies, Sewell and Wheeler~\cite{DMSW} construct periodic waves for such two-layer flows in a rigid channel. Here the width stays positive during bifurcation and in the subsequent spectral and evolution estimates.

\paragraph{The vertical eigenvalue.}
We seek a neutral first harmonic of the steady equation. The vertical operator on a harmonic of squared physical wave number $r$ is $-\partial_{yy}+r-\rho/U$, with the potential set to zero off the band. It is convenient to solve its kernel equation by restricting the unknown to the band.

Let $G_r$ be the Dirichlet inverse of $-\partial_{yy}+r$ and use the same letter for its kernel. On $E=L^2(\dd\varpi)$ consider
\[
 M(r)f=U f-G_r(\rho f)\big|_{[-d,d]} .
\]
In particular $M(r)f=0$ is equivalent to $v=G_r(\rho f)$ solving the vertical kernel equation with $f=v/U$ on the band.

On rescaling $s=d\sigma$ to a fixed probability space, the limit at $d=0$ is $U_* I-G_r(0,0)P_1$, with $U_*$ evaluated at $d=0$ and $P_1$ the projection onto constants. Convergence in norm with $R,r$ derivatives near $(3/2,0)$ follows from uniform convergence of the rescaled coefficients and the formula
\[
 G_r(y,y')=
 \frac{\sinh(\sqrt r\,(L+\min(y,y')))\sinh(\sqrt r\,(R-\max(y,y')))}
      {\sqrt r\,\sinh(\sqrt r\,(L+R))}
\]
with the removable value at zero. At $r=0$ the limiting low eigenvalue $L(L/2-R)/(L+R)$ has a simple zero in $R$, and the rest of the spectrum is bounded away from zero on the positive side. The isolated simple eigenvalue $m(r)$ and a normalized real eigenvector $f_r$ therefore persist for small $d>0$. We suppress the wall and width parameters. The vector can be chosen positive by the strictly positive Green kernel and minimization. At fixed walls
\[
 m'(r)=\|G_r(\rho f_r)\|_{L^2_y}^2>0 .
\]
Here the norm is on the full vertical interval, since $\partial_rG_r=-G_r^2$ before restriction. The same inverse differentiation shows $M'(r)>0$ in quadratic form on nonzero vectors.

The gap above $m(0)$ and monotonicity imply that $M(r)$ has at most one nonpositive direction for every $r\ge0$. Fix $d$ small. For $\kappa>0$ sufficiently small, choose $R=R(d,\kappa)$ by $m(\kappa^2)=0$ using the implicit function theorem. At this wall $m(0)<0$. For $r>\kappa^2$ the operator $M(r)$ is strictly positive with a gap by monotonicity and compactness of the Green term.

\paragraph{Dependence on frequency and wave number.}
Let $R_*=R(d,0)$, $\nu=m'(0)|_{R_*}>0$ and $f_*=f_0|_{R_*}$. Henceforth $m(r),f_r$ without a wall specification refer to $R(d,\kappa)$. A prime on $m$ differentiates in $r$. To measure phase variations, define
\[
  \mu(j)=m(\kappa^2 j^2)
\]
for bounded real $j$, with primes on $\mu$ denoting $j$ derivatives. Variations of the wave number $k$ along the branch will be taken at fixed wall. Since $R-R_*=O_d(\kappa^2)$ and $\mu(1)=0$, Taylor expansion gives, also after differentiation on bounded $j$ intervals,
\begin{equation}\label{br:disp}
 \begin{aligned}
 \mu(j)&=\nu\kappa^2(j^2-1)+O_d(\kappa^4),\\
 g=\mu'(1)&=2\nu\kappa^2+O_d(\kappa^4),\qquad
 D_*=g+\tfrac12 \mu''(1)=3\nu\kappa^2+O_d(\kappa^4).
 \end{aligned}
\end{equation}

\subsection{Bifurcation and the magnetic cut}

Define $H(\Psi_b(s))=\int_{r<s}\dd\varpi(r)$ on the band and continue by its constant endpoint values zero and one. Choose a smooth cutoff $\chi(y)$ rising from zero to one near $-U_*$, where $\Psi_b<\Psi_b(-d)$ by a fixed margin. At fixed walls solve
\begin{equation}\label{br:bif}
 -\Delta_k\Psi=-1+\chi(y)H(\Psi),\qquad \Psi|_{y=-L,R}=0 .
\end{equation}
Near $\Psi_b$ we have $\chi'H(\Psi)=0$ identically. Thus~\eqref{br:bif} gives steady Euler flows with $a=\chi H'(\Psi)\ge0$. The cutoff distinguishes the upper and lower occurrences of the same value without introducing any force along a streamline.

On harmonic $n$ the shear linearization is the vertical operator above with $r=k^2n^2$. The kernel correspondence with $M(r)$ gives invertibility on the horizontal mean and all $|n|\ge2$ at $k=\kappa$. Restricting to even periodic functions removes the sine, leaving the one-dimensional kernel spanned by $v C_1$, where
\[
 C_j=\sqrt2\cos(jx),\qquad S_j=\sqrt2\sin(jx),\qquad
 v=G_{\kappa^2}(\rho f_{\kappa^2}) .
\]
The $k$ derivative of the linearization pairs on this vector to $2\kappa\|v\|_2^2>0$. In the even Dirichlet spaces $C^{2,\beta}\to C^{0,\beta}$, $0<\beta<1$, solve on the orthogonal complement by elliptic Fredholm theory and the implicit function theorem. The projected scalar equation vanishes at zero amplitude for all $k$. After division by the amplitude its $k$ derivative at the bifurcation point is the preceding nonzero pairing. This yields a smooth branch $\Psi_t,k(t)$, smooth also in space by elliptic regularity.

Use the upper levels to parametrize the branch. Write $Y_t(x,s)$ for the graph where $\Psi_t(x,Y_t)=\Psi_b(s)$ on a slightly enlarged band. In $\mathcal H=L^2(\dd x/(2\pi)\,\dd\varpi)$ put
\[
 e=f_{\kappa^2}C_1,\qquad \widehat e=f_{\kappa^2}S_1,\qquad
 t=(Y_t-s,e)_{\mathcal H} .
\]
Along the variation $v C_1$ the level graph varies by $-v C_1/U=-e$, so this parameter has derivative $-1$ in that direction. Uniqueness of the branch and translation by $\pi$ give $Y_{-t}(x,s)=Y_t(x+\pi,s)$ and $k(-t)=k(t)$. Thus
\begin{equation}\label{br:Y}
 Y_t=s+t e+t^2Y_2+O(t^3),\qquad
 k(t)=\kappa+k_2t^2+O(t^4),\qquad
 \Psi_t=\Psi_b-t v C_1+O(t^2)
\end{equation}
for fixed $d,\kappa$. Only the mean and second cosine occur in $Y_2$ by the quadratic expansion and the normalization.

\paragraph{Location of the eye.}

Take $t<0$. Since $v>0$ inside with strictly positive inward derivatives at the walls, $\Psi_{t,x}<0$ for $0<x<\pi$ in the interior. Indeed the smooth derivative remainder vanishes on both axes and walls, so it is bounded by $C t^2\sin x\,\operatorname{dist}(y,\{-L,R\})$ on that half-cell.

Each column has a unique vertical minimum since $\Psi_{t,yy}$ stays positive near $-U_*$ and $\Psi_{t,y}$ stays away from zero elsewhere. Both wall velocities remain nonzero. The two critical points are on the axes. The mixed derivative vanishes there and the horizontal second derivatives have opposite strict signs by~\eqref{br:Y}. Hence the saddle is on $x=0$ and the minimum on $x=\pi$. The first harmonic fixes the least period.

The column minima vary strictly monotonically between the axes, so their sublevel intervals give one trapped family and two passing families by following the two branches in each column. The interior lies strictly below the walls and the vorticity band stays strictly above the saddle in stream value. On the lower component at the same values the vorticity is $-1$. This excludes a common law. Reflection in the wall midline is impossible as well, since it would preserve stream value and vorticity while interchanging upper and lower branches.

Translate the saddle height to zero temporarily. On the line $X=0$ the unique column minimum is nondegenerate, the horizontal derivative vanishes, and $\Psi(X,0)\le\Psi(0,0)$ by horizontal monotonicity. The normal derivatives at the walls are nonzero. These are precisely~\eqref{cutconditions} and the wall assumptions for the straight cut. The branchwise magnetic argument above gives conclusion (iv) of Theorem~\ref{thm:bandrow}. It remains to show that the Euler dynamics have no corresponding growing mode.

\subsection{Reducing the Euler equation to the upper band}

Let $s$ label the upper streamline $\Psi_t=\Psi_b(s)$. Use periodic representatives with $\partial_\alpha=\partial_x+\I\alpha$, put $k=k(t)$, $Y=Y_t$ and set
\[
 T_\alpha=-k^2\partial_\alpha^2-\partial_{yy},\quad
 E_Y\phi(x,s)=\phi(x,Y(x,s)),\quad p=E_Y\Psi_{t,y}.
\]
All adjoints below use normalized horizontal measure on the physical channel and on the label space. The map $E_Y$ from physical $L^2$ into $\mathcal H$ is bounded since $Y_s$ is bounded below by a positive constant. The change of vertical variable and the level identity give
\[
 (E_Y^*\eta)(x,Y(x,s))=\frac{\rho(s)}{Y_s(x,s)}\eta(x,s),\qquad
 pY_s=U(s),\qquad E_Y a=\frac{\rho(s)}{U(s)} .
\]
The adjoint vanishes off the band. In particular $a=E_Y^*p^{-1}E_Y$ as operators on physical $L^2$. Define the bounded self-adjoint operator
\begin{equation}\label{br:M}
 \mathcal M(t,\alpha)=p-E_Y T_\alpha^{-1} E_Y^*\quad\text{on }\mathcal H .
\end{equation}
It is a compact perturbation of a strictly positive multiplication operator. Its blocks at $t=0$ are $M(\kappa^2(n+\alpha)^2)$.

Write $D_\alpha=k(\Psi_{t,y}\partial_\alpha-\Psi_{t,x}\partial_y)$, skew-adjoint with its maximal transport domain in physical $L^2$. The generator is $-D_\alpha+aD_\alpha T_\alpha^{-1}$, with the same domain. The Dirichlet inverse fixes the flux also at $\alpha=0$.

\paragraph{Localization.}
Consider an Euler eigenmode with $\Rea\la\ne0$ and stream $\phi=T_\alpha^{-1}w$. Commutation of $a$ with transport yields
\[
 w=a(\la+D_\alpha)^{-1}D_\alpha\phi=-E_Y^*\eta,\qquad
 \eta=-p^{-1}E_Y\big((\la+D_\alpha)^{-1}D_\alpha\phi\big).
\]
The label $s$ is constant along the flow. For $r\in\Dom D_\alpha$ the change of variables gives $E_YD_\alpha r=kp\partial_\alpha E_Yr$ in distributions on the band. Indeed the Jacobian is $Y_s$ and $pY_s=U(s)$ is independent of $x$. As $p$ is bounded away from zero, $E_Yr\in H^1(\T;E)$. Applying this to $r=(\la+D_\alpha)^{-1}D_\alpha\phi$ gives $\eta\in H^1(\T;E)$.

For such $\eta$ and $\phi\in H^1$ we have
\[
 D_\alpha E_Y^*\eta=kE_Y^*\partial_\alpha(p\eta),\qquad
 aD_\alpha\phi=kE_Y^*\partial_\alpha E_Y\phi .
\]
The first identity follows by duality and integration by parts in $x$, the second from $a=E_Y^*p^{-1}E_Y$. Neither uses division by $\rho$ at a band edge. Substituting $w=-E_Y^*\eta$ and $\phi=-T_\alpha^{-1}E_Y^*\eta$ in $\la w+D_\alpha w=aD_\alpha\phi$ and using the injectivity of $E_Y^*$ (since $\rho>0$ almost everywhere in the band) gives
\begin{equation}\label{br:transport}
 \la\eta=-k\partial_\alpha\big(\mathcal M(t,\alpha)\eta\big).
\end{equation}

\paragraph{The wave speed.}

By complex conjugation it suffices to take $0<\alpha\le1/2$ and then treat zero separately. Write $\la=-\I k\alpha c$. Then $\Rea\la\ne0$ is equivalent to $c\notin\R$. Inverting the horizontal derivative on each Fourier mode in~\eqref{br:transport} gives
\begin{equation}\label{br:pencil}
 \mathcal P(t,\alpha,c)\eta=0,\qquad
 \mathcal P(t,\alpha,c)=\mathcal M(t,\alpha)-cB_\alpha,\qquad
 B_\alpha(n)=\frac{\alpha}{n+\alpha}.
\end{equation}
Conversely, for $\alpha>0$ a pencil vector has $\mathcal M\eta=cB_\alpha\eta$ in $H^1$ in $x$, since $(n+\alpha)B_\alpha(n)=\alpha$. The elliptic term in~\eqref{br:M} maps into $H^2$ in $x$, so $\eta$ has one horizontal derivative in $\mathcal H$. Thus $w=-E_Y^*\eta$ solves the vorticity equation in distributions. There is no boundary term at either band edge since transport has no label derivative, and $E_Y^*$ is injective on the band space.

Write $\Pi$ for horizontal averaging at fixed label. For continuation in $\alpha$ only, set $B_0=\Pi$. This is the norm analytic extension, by a geometric series on the nonzero harmonics. We never divide the periodic equation by $\alpha$.

\begin{lemma}\label{lem:bandshift}
Suppose $\mathcal P(t,\alpha,g)$ is invertible of negative index one, and there is a real $c_0<g$ with kernel vector $v_0$ of $\mathcal P(t,\alpha,c_0)$ satisfying $(B_\alpha v_0,v_0)>0$. Then~\eqref{br:pencil} has no nonreal characteristic value.
\end{lemma}
\begin{proof}
Write $\mathcal P(c)=\mathcal M-c B_\alpha$ and suppose $\mathcal P(c)v=0$ for $c\notin\R$, $v\ne0$. Real and imaginary parts of the equation paired with $v$ give
\[
 (\mathcal M v,v)=(B_\alpha v,v)=0.
\]
Pairing instead with $v_0$ gives $(c-c_0)(B_\alpha v,v_0)=0$ by self-adjointness. Thus $v$ is neutral for $\mathcal P(g)$ and orthogonal to $v_0$ for that form. But $(\mathcal P(g)v_0,v_0)=(c_0-g)(B_\alpha v_0,v_0)<0$. The orthogonal complement of this line is positive by invertibility and index one, a contradiction.
\end{proof}

At the shear the two modes $n=\pm1$ test the function $j\mu(j)$ near $j=1$. Choosing $g=\mu'(1)$ in~\eqref{br:disp} cancels their first-order variation in $\alpha$. Their remaining energy is of order $\alpha^2$, so a perturbation argument at fixed phase alone cannot give a common amplitude interval. We next compute the competing term of order $t^2$.

\subsection{The sign of the quadratic amplitude correction}

The calculation has two parts. First we vary the level graphs along the steady branch, including the variation of $k$. Then we shift the pencil to $c=g$. The shift alters the contribution of the horizontal mean. Its effect on the sign is essential.

\paragraph{Differentiating the steady equation.}

For a smooth increasing graph family $Y$ near $s$ define the level equation by
\[
 \mathcal F(Y,k)=E_Y\Psi[Y,k]-\Psi_b(s),\qquad
 -\Delta_k\Psi[Y,k]=-1+\int{\bf1}_{\{y>Y(x,r)\}}\dd\varpi(r)
\]
with zero wall values. For the steady branch this is exactly $\mathcal F(Y_t,k(t))=0$, since all vorticity transitions occur on the indicated upper levels. Indeed above the unique minimum in each column the indicator integral counts precisely the labels with $\Psi_b(r)<\Psi_t(x,y)$. Below the minimum both the integral and $\chi H(\Psi_t)$ vanish.

Differentiating the source gives $-E_Y^*\delta Y$. Differentiating the evaluation gives $p[Y,k]\delta Y$ with $p[Y,k]=E_Y\partial_y\Psi[Y,k]$. Consequently
\begin{equation}\label{br:shape}
 \mathcal F_Y=p[Y,k]-E_Y T_0^{-1}E_Y^*,\qquad
 \mathcal F_Y(Y_t,k(t))=\mathcal M(t,0),\qquad
 \mathcal M(t,0)Y_{t,x}=0 .
\end{equation}
The last identity follows by translation. Here derivatives in the graph variable are taken along smooth variations. Since the first derivative is symmetric at every graph, the real trilinear pairing of the second derivative on smooth inputs is symmetric in all entries.

\paragraph{Regularity of the expansions.}
Extend $Y$ to a diffeomorphism $y=Z(x,s)$ of the whole strip equal to $s$ near the walls, by cutting off the small displacement on an enlarged label interval. Pulling back the elliptic form in~\eqref{br:M} gives
\[
 \int Z_s\left(k^2|\partial_\alpha u-Z_x u_s/Z_s|^2+
                           |u_s/Z_s|^2\right)\frac{\dd x}{2\pi}\dd s .
\]
The vertical Dirichlet inequality controls $\|u\|_2$ for all real $\alpha$. For fixed $k>0$ the form is coercive on Dirichlet $H^1$ and smooth in bounded form norm. The load for band input $\eta$ is now the fixed functional $(\eta,u)_{\mathcal H}$, and the output is restriction. Inverting this form gives smooth dependence of $E_Y T_\alpha^{-1} E_Y^*$ in operator norm. For the steady stream the transformed source density is $Z_s(-1+\int_{r<s}\dd\varpi(r))$, so elliptic regularity gives smooth dependence of $p[Y,k]$ as well. These arguments apply along the branch and on smooth finite-parameter families of graphs. They avoid differentiating a moving evaluation on arbitrary $L^2$ data.

We also need some bounds as $\kappa\downarrow0$ with $d$ fixed. Only derivatives of $\mathcal F$ at the shear, through third order on finitely many smooth harmonics, require this limit. Each differentiation of the transformed equation introduces products with the input harmonics and their derivatives. Thus one solves only finitely many vertical problems with operators $-\partial_{ss}+k^2n^2$. The vertical Dirichlet gap gives smooth dependence in $k^2$ down to zero. The eigenvectors $f_r$ and inverses on the gapped vertical complements have the same regularity on smooth data by their Green equations, bootstrapping after division by $U-m(r)$ or $U$. The moving wall can be straightened away from the band. In particular the $C^j$ estimates for these inputs are uniform as $k\downarrow0$ for each fixed $j,d$. We use no inverse for a two-dimensional elliptic problem at $k=0$.

\paragraph{The unshifted cosine coefficient.}
Evaluate $\mathcal B=\mathcal F_{YY}$ and $\mathcal C=\mathcal F_{YYY}$ at $(s,\kappa)$, and write
\[
 e_0=f_0,\qquad e_2=f_{4\kappa^2} C_2,\qquad
 b_m=(\mathcal B[e,e],e_0)_{\mathcal H},\qquad b_2=(\mathcal B[e,e],e_2)_{\mathcal H}.
\]
In the bifurcation equation we differentiate in the physical wave number $k$, keeping the wall fixed. Thus $\dot m_\kappa=(\partial_k m(k^2))|_{k=\kappa}=2\kappa m^\prime(\kappa^2)=g/\kappa$. Since $\mathcal F(s,k)=0$ for every $k$, the second-order equation is
\[
 \mathcal M(0,0)Y_2=-\tfrac12 \mathcal B[e,e].
\]
The right side contains only the mean and the second cosine. Projecting onto their lowest vertical modes, then pairing the third-order equation with $e$, gives
\begin{equation}\label{br:carrier}
 \begin{aligned}
 Y_2&=-\frac{b_m}{2\mu(0)}e_0-\frac{b_2}{2\mu(2)}e_2+O_d(1),\\
 0&=k_2\dot m_\kappa+(\mathcal B[e,Y_2],e)_{\mathcal H}
                       +\tfrac16(\mathcal C[e,e,e],e)_{\mathcal H}.
 \end{aligned}
\end{equation}
The remainder uses only gapped vertical inverses on the mean and second cosine, so is bounded in each needed smooth norm at fixed $d$.

In the even space let $Q$ project orthogonally off $e$. Write $S(t,c)$ for the scalar Schur complement of $\mathcal P(t,0,c)$ on $\C e$ and put $L_c=Q\mathcal P(0,0,c)Q$ on the complement. For $c=0,g$ the complementary block stays invertible near $t=0$ at fixed $\kappa$. Since $\Pi e=0$, the shift $-c\Pi$ affects neither the diagonal entry on $e$ nor its coupling to the complement. By~\eqref{br:Y} and~\eqref{br:shape} the coefficient of $t^2$ in the diagonal entry is
\[
 k_2\dot m_\kappa+(\mathcal B[e,Y_2],e)_{\mathcal H}
  +\tfrac12(\mathcal C[e,e,e],e)_{\mathcal H}
 =\tfrac13(\mathcal C[e,e,e],e)_{\mathcal H},
\]
where the last equality uses~\eqref{br:carrier}. The coupling is $tq+O_{d,\kappa}(t^2)$ with $q=Q\mathcal B[e,e]$. Hence, writing $[t^2]$ for a Taylor coefficient,
\[
 [t^2]S(t,c)=\tfrac13(\mathcal C[e,e,e],e)_{\mathcal H}
                         -(L_c^{-1}q,q)_{\mathcal H}.
\]
At $c=0$ we have $L_0^{-1}q=-2Y_2$. By symmetry of the trilinear pairing and~\eqref{br:carrier},
\[
 [t^2]S(t,0)=-2k_2\dot m_\kappa
 =-\frac{b_m^2}{\mu(0)}-\frac{b_2^2}{\mu(2)}+O_d(1).
\]

\paragraph{The shift of the mean.}
Only the horizontal mean contributes to $((L_0^{-1}-L_g^{-1})q,q)_{\mathcal H}$. Its small denominator changes from $\mu(0)$ to $\mu(0)-g$, while the other vertical modes of the mean have bounded inverses. Consequently
\begin{equation}\label{br:H}
 \begin{aligned}
 H_\kappa:=[t^2]S(t,g)
 &=-2k_2\dot m_\kappa+
     b_m^2\left(\frac{1}{\mu(0)}-\frac{1}{\mu(0)-g}\right)+O_d(1)\\
 &=\frac{b_m^2}{g-\mu(0)}-\frac{b_2^2}{\mu(2)}+O_d(1).
 \end{aligned}
\end{equation}

\paragraph{Comparing the two contributions.}

In the limit $k=0$ the vertical equation acts pointwise in $x$. Since $C_1^2=1+C_2/\sqrt2$, we have $b_m=b_*+O_d(\kappa^2)$ and $b_2=b_*/\sqrt2+O_d(\kappa^2)$, where $b_*$ is the vertical trilinear pairing on three copies of $f_*$ at $R_*$. To check its sign, for an increasing vertical graph integrate the stream equation twice to obtain
\[
 p[Y,0](s)=-\frac{L+R}{2}+\frac{\int(R-Y(r))^2\dd\varpi(r)}{2(L+R)}
             +Y(s)+L-\int_{r<s}(Y(s)-Y(r))\dd\varpi(r).
\]
As $d\downarrow0$ at $R_*$, $f_*\to1$ uniformly in rescaled labels by spectral convergence followed by $U f_*=G_0(\rho f_*)$. The derivative of the displayed expression in direction $f_*$ tends to $1-R/(L+R)$ at the limiting walls. The evaluated kernel $G_0(Y(s),Y(r))=(L+Y(\min(s,r)))(R-Y(\max(s,r)))/(L+R)$ has directional derivative tending to $(R-L)/(L+R)$. The kernel enters~\eqref{br:shape} with a minus sign. Thus the difference of these derivatives gives $b_*\to(2L-R)/(L+R)=1$.

Choose $d>0$ sufficiently small, then $\kappa>0$ sufficiently small. By~\eqref{br:disp} both $g-\mu(0)$ and $\mu(2)$ equal $3\nu\kappa^2+O_d(\kappa^4)$. The factor $1/\sqrt2$ in $b_2$ now determines the sign in~\eqref{br:H}, giving
\begin{equation}\label{br:Hpos}
 H_\kappa=\left(\frac13-\frac16\right)\frac{b_*^2}{\nu\kappa^2}
                         +O_d(1)>0 .
\end{equation}
The shifted mean supplies the positive term. Keeping only the second harmonic would reverse the sign.

\subsection{A single amplitude interval for all phases}

\paragraph{Three critical harmonics.}

Fix $d,\kappa$. We use the same reduction three times. At $c=g$ we need a shifted form of index one. Near $c=\mu(0)$ we seek the real wave in Lemma~\ref{lem:bandshift}. At $c=0$ we will read off the original Euler index.

For real $c$ in these neighborhoods, eliminate the orthogonal complement of $e_0,e,\widehat e$ in~\eqref{br:pencil}. At $t=\alpha=0$ the complement has a positive gap by the vertical estimates and $\mu(2)>0$. The gap persists nearby. Thus the negative index and nullity are those of the three by three Hermitian Schur complement $K(t,\alpha,c)$ in the ordered basis $(e_0,e,\widehat e)$.

\paragraph{Removing the translation zero.}
The sine row and column vanish at $\alpha=0$. To see this, normalize the translation by
\[
 W=-Y_{t,x}/t,\qquad W|_{t=0}=\widehat e .
\]
This smooth family satisfies $\mathcal P(t,0,c)W=0$ by~\eqref{br:shape} and zero mean. Its orthogonal projection onto the three coordinates is exactly $\widehat e$ by integration by parts and the normalization in~\eqref{br:Y}. Hence the sine row and column of $K$ vanish at $\alpha=0$ for every small $t$. Reflection in $x$ changes $\alpha$ to $-\alpha$ and negates the sine coordinate. The sine diagonal is even and the other entries in that column are odd in $\alpha$.

To justify the division at zero, recall that for a smooth scalar or Banach-space valued function $F$ with $F(0)=0$ one has
\[
 \begin{aligned}
 \frac{F(\alpha)}{\alpha}&=\int_0^1 F'(s\alpha)\dd s,\\
 \frac{F(\alpha)}{\alpha^2}&=\int_0^1(1-s)F''(s\alpha)\dd s
 \quad\text{if also }F'(0)=0.
 \end{aligned}
\]
These formulas preserve smooth dependence on the other parameters. Use the second identity on the sine diagonal and the first on the other entries of the sine column and row. The matrix
\[
 \widetilde K=\operatorname{diag}(1,1,\alpha^{-1})\,K\,
                      \operatorname{diag}(1,1,\alpha^{-1})
\]
extends smoothly through zero, with all entries even in $\alpha$. For $\alpha\ne0$ it has the same inertia as $K$. At $\alpha=0$ we use only the limit of this rescaled problem.

At $t=\alpha=0$ the mean decouples with entry $\mu(0)-c$, and the cosine and sine block is
\begin{equation}\label{br:twoblock}
 \begin{pmatrix}
  0&-\I(g-c)\\
  \I(g-c)&\tfrac12 \mu''(1)+c
 \end{pmatrix}.
\end{equation}
Indeed, at $t=0$ the low eigenvalues on the traveling harmonics $n=\pm1$ are
\[
 \mu(1\pm\alpha)\mp\frac{c\alpha}{1\pm\alpha}
   =\pm(g-c)\alpha+\big(\tfrac12\mu''(1)+c\big)\alpha^2+O(\alpha^3).
\]
They determine the two diagonal entries in the traveling basis up to $O(\alpha^3)$. To justify using the fixed vertical vector $f_{\kappa^2}$, consider a block $\left(\begin{smallmatrix}a_1&b^*\\ b&H_1\end{smallmatrix}\right)$ with gapped $H_1$, $b=O(\alpha)$, and small eigenvalue $\theta=O(\alpha)$. Its scalar Schur complement differs from $\theta$ by
\[
 b^*\big((H_1-\theta)^{-1}-H_1^{-1}\big)b=O(|\theta|\alpha^2).
\]
Changing to cosine and sine gives the half sum on the diagonal and the half difference times $\mp\I$ off the diagonal. Scaling the sine yields~\eqref{br:twoblock}.

We can now verify the two hypotheses of Lemma~\ref{lem:bandshift} near $t=\alpha=0$.
\begin{enumerate}[label=\textup{(\roman*)}]
\item \emph{The real wave.} At $c=\mu(0)$ the determinant in~\eqref{br:twoblock} is $-(g-\mu(0))^2<0$. Eliminate this block. The remaining scalar has $c$ derivative $-1$ at the origin, so a real root $c_0<g$ with negative derivative persists in a common neighborhood. For $\alpha>0$ lift the unit mean coordinate by solving the eliminated equations and undoing the scaling. If the resulting vector at the root is $v_0$, the scalar derivative there is $-(B_\alpha v_0,v_0)$. Indeed the scaling is independent of $c$, and terms differentiating the vector vanish since $\mathcal P(c_0)v_0=0$. This proves $(B_\alpha v_0,v_0)>0$ without requiring a uniform bound on the unscaled vector.
\item \emph{The inertia at the shifted value.} At $c=g$ the mean entry is negative. After eliminating it the remaining scaled block is even in $t$ by translation through $\pi$, which negates both first harmonics. By~\eqref{br:H},~\eqref{br:twoblock} and the shear expansion, the block equals
\[
 \begin{pmatrix}
 H_\kappa t^2+D_*\alpha^2+o(t^2+\alpha^2)&O(t^2+\alpha^2)\\
 O(t^2+\alpha^2)&D_*+o(1)
 \end{pmatrix}.
\]
The off-diagonal entry vanishes at the origin. Evenness in $t$ and $\alpha$ separately removes both linear terms, so its bound holds jointly, including along $\alpha=o(t)$. The cosine entry at $\alpha=0$ is $S(t,g)$ since reflection separates the two parities before the sine scaling.

The sine diagonal stays positive. Eliminating it changes the cosine diagonal by $O((t^2+\alpha^2)^2)$. By~\eqref{br:Hpos} the resulting scalar is bounded above and below by positive multiples of $t^2+\alpha^2$ for fixed $d,\kappa$. Undoing the congruence at $\alpha>0$ yields an invertible $\mathcal P(g)$ of index one. This step permits $\alpha$ arbitrarily small compared with the amplitude.
\end{enumerate}

\paragraph{Phases separated from zero.}
At $t=0$ the sign checks can be made directly. Write $F(j)=j\mu(j)$. At $c=g$ the low entries for $n=\pm1$ are
\[
 \frac{F(1\pm\alpha)-F(1)-g(\pm\alpha)}{1\pm\alpha}>0
 \qquad (0<\alpha\le1/2).
\]
Indeed $F(1)=0$, $F'(1)=g$ and $F$ is strictly convex on $[1/2,3/2]$ by~\eqref{br:disp}. The mean entry is $\mu(\alpha)-g<0$. For $n\ge2$ use monotonicity and $\mu(2)-g/4>0$. For $n\le-2$ the shift is favorable.

At $c=\mu(\alpha)$ the mean has a simple zero of $c$ derivative $-1$. The $-1$ entry is negative and the $+1$ entry positive. The high harmonics stay positive, using $\alpha/(2-\alpha)\le1/3$ and $\mu(3/2)-|\mu(\alpha)|/3>0$ for $n\le-2$. All these inequalities follow for sufficiently small $\kappa$ by~\eqref{br:disp} and operator monotonicity. The remaining vertical complements are gapped throughout.

Choose a closed phase interval ending at $1/2$ and overlapping the neighborhood of zero just treated. Compactness, norm continuity and the implicit function theorem preserve both the shifted index and the simple real root of negative derivative for a common amplitude bound on this interval. Lemma~\ref{lem:bandshift} now excludes all nonreal roots at every nonzero phase, using conjugation for $1/2<\alpha<1$.

\paragraph{The periodic fiber.}
Return to~\eqref{br:transport} at $\alpha=0$, with $\Rea\la\ne0$. Horizontal integration, followed by testing against $Y_t$ and using~\eqref{br:shape}, gives
\[
 \Pi\eta=0,\qquad
 \la(\eta,Y_t)_{\mathcal H}
 =k(\mathcal M(t,0)\eta,Y_{t,x})_{\mathcal H}=0 .
\]
On this constrained space $\mathcal M(t,0)$ is nonnegative with kernel $\C W$ in the sense of forms. Indeed $(I-\Pi)Y_t/t\to e$ and $W\to\widehat e$. On the mean-free space orthogonal to both vectors the gap at the shear persists by norm continuity. The remaining line $\C W$ satisfies both constraints and is in the exact kernel. Pair~\eqref{br:transport} with $\mathcal M(t,0)\eta$ and take real parts. The energy vanishes by skew-adjointness of $\partial_x$, so $\eta\in\C W$ and then $\eta=0$.

For each character the full vorticity operator is a compact perturbation of skew-adjoint transport on $L^2$, by elliptic regularity for $aD_\alpha T_\alpha^{-1}$ in the finite channel. Spectrum off the imaginary axis would consist of eigenvalues by the Fredholm alternative. The reduction has thus excluded the whole spectrum there, including for data not confined to the band. The character decomposition gives the same conclusion on every finite multiple.

\paragraph{Why the two negative directions do not force growth.}
For $z\ne1$, $aP_z=0$ since the support of $a$ lies on passing trajectories. Thus $q_z$ is the local form. On the gauged Dirichlet energy space use $K_1=p^{-1/2}E_Y$. We have
\[
 \|K_1\phi\|_{\mathcal H}^2=\int a|\phi|^2,\qquad
 I-K_1K_1^*=p^{-1/2}\mathcal M(t,\alpha)p^{-1/2}.
\]
Here the first integral uses the normalized horizontal measure. The compact products $K_1^*K_1$ and $K_1K_1^*$ have the same positive eigenvalues with multiplicities, so $q_z$ has the index and nullity of $\mathcal M(t,\alpha)$.

For $\alpha$ separated from zero in $(0,1/2]$, precisely the harmonics $0,-1$ contribute at the shear, each with one negative and no zero. At pairing these combine into one cosine and one sine in the physical fiber. The counts persist by the gap and reflection symmetry.

For small positive $\alpha$ take $c=0$ in the scaled matrix. The limiting mean is $\mu(0)<0$ and the other block has determinant $-g^2<0$. Continuity and congruence give two negatives and no zero throughout this corner. After one final reduction of the common amplitude bound, this proves Theorem~\ref{thm:bandrow}.

The mechanism is visible in~\eqref{br:transport}. The trapped region has constant vorticity. Every putative growing vorticity mode must be carried by one family of passing orbits. In the shifted pencil a neutral wave accounts for the sole negative direction, leaving a positive complement. The magnetic displacement still tests the jump of the translated field across the cut. Thus the two systems can have different stability properties even for exactly the same profile.

\subsection{A sharp group bound uniform in the phase}

The preceding example has a further property. The neutral wave gives a positive conserved quadratic form on the active band for each nontrivial phase. Its degeneration at the periodic phase occurs only in the direction of spatial translation. This loss produces the linear growth. We must also control how freely transported vorticity forces the band.

\begin{corollary}\label{cor:bandgrowth}
Fix a flow constructed above, with nonzero amplitude in the indicated interval. Write $U_\alpha(\tau)$ for the Euler group on $L^2$ vorticity at time $\tau$, with fixed flux for the periodic character. Then
\[
 c(1+|\tau|)\le \|U_0(\tau)\|\le
 \sup_{|\alpha|\le1/2}\|U_\alpha(\tau)\|\le C(1+|\tau|).
\]
The constants $c,C>0$ may depend on $d,\kappa,t$. The group norm is also comparable to $1+|\tau|$ on every finite cover and on the full infinite strip, with the same constants.
\end{corollary}

\begin{proof}
Use $\alpha\in[0,1/2]$ by conjugation. Keep $t$ fixed and abbreviate $\mathcal M(t,\alpha)$ by $M_\alpha$. We first estimate the group on the band, then identify a subspace on which it stays bounded for all time. A cancellation puts the leading part of the forcing in that subspace. Set
\[
 A_\alpha=-k\partial_\alpha M_\alpha,\qquad
 V_\alpha(\tau)=e^{\tau A_\alpha}\quad\text{on }\mathcal H .
\]
The generators are unbounded with common domain $H^1(\T;E)$. The principal operator $-k\partial_\alpha(p\,\cdot)$ is conjugate by multiplication by $p$ to $-kp\partial_\alpha$, skew-adjoint in the equivalent weighted space with density $1/p$ by its transport group. The remaining term is bounded by elliptic regularity. The difference of the generators extends from this domain to a bounded operator satisfying
\begin{equation}\label{br:Adiff}
 \|A_\alpha-A_0\|_{\mathcal H\to\mathcal H}\le C\alpha ,
\end{equation}
by the resolvent identity for $T_\alpha^{-1}:L^2\to H^2$ and the bounds for $Y$. Thus the groups are norm continuous in $\alpha$ on bounded time intervals.

\paragraph{The single degenerating direction.}
For $\alpha>0$ write $N_\alpha=M_\alpha-g B_\alpha$ and choose the wave $v_\alpha$ at $c_0=c_0(\alpha)<g$ constructed above. With $b_\alpha=(B_\alpha v_\alpha,v_\alpha)>0$, define
\begin{equation}\label{br:metric}
 \mathcal E_\alpha[u]=(N_\alpha u,u)
       +2(g-c_0)\frac{|(B_\alpha u,v_\alpha)|^2}{b_\alpha}.
\end{equation}
Because $N_\alpha v_\alpha=(c_0-g)B_\alpha v_\alpha$, the correction reverses the sign on the negative line and leaves its $N_\alpha$-orthogonal complement unchanged. This is a strictly positive form with bounded inverse by the index-one splitting and invertibility.

To verify conservation, use $A_\alpha=-k\partial_\alpha N_\alpha-\I k\alpha g I$. Skew-adjointness of $\partial_\alpha$ gives $\Rea(N_\alpha u,A_\alpha u)=0$. Also $B_\alpha\partial_\alpha=\I\alpha I$ and $M_\alpha v_\alpha=c_0B_\alpha v_\alpha$, whence
\[
 (B_\alpha A_\alpha u,v_\alpha)
   =-\I k\alpha c_0(B_\alpha u,v_\alpha).
\]
Thus both terms of~\eqref{br:metric} are conserved, first for domain data and then by density. On compact phase intervals away from zero, local continuous choices of the wave give uniform equivalence with the squared norm by a finite cover.

To see the dependence near zero, use the same scaling as for $\widetilde K$, now on the full space. Put
\[
 R_\alpha u=u+(\alpha^{-1}-1)(u,\widehat e)W,\qquad
 R_\alpha^{-1}u=u+(\alpha-1)(u,\widehat e)W .
\]
Since $(W,\widehat e)=1$, these formulas are inverse to each other. The family $R_\alpha^*\mathcal P(t,\alpha,c)R_\alpha$ extends in operator norm smoothly to $\alpha=0$. Indeed $\mathcal P(t,0,c)W=0$ and $(\mathcal P(t,\alpha,c)W,W)$ is even in $\alpha$ by reflection. Apply the integral division formulas above once to the $\mathcal H$-valued column $\mathcal P(t,\alpha,c)W$ and twice to its scalar pairing with $W$. The same extension holds for $R_\alpha^*B_\alpha R_\alpha$ by differentiation in $c$.

On the eliminated complement $R_\alpha$ is the identity, and on the quotient it acts by $\operatorname{diag}(1,1,\alpha^{-1})$. Minimizing over the complement therefore gives precisely $\widetilde K$.

In particular $\widehat N_\alpha=R_\alpha^*N_\alpha R_\alpha$ remains invertible of index one through $\alpha=0$ at fixed $t\ne0$. More precisely, near the origin,
\[
 \|\widehat N_\alpha^{-1}\|\asymp_{d,\kappa}(t^2+\alpha^2)^{-1}
 \qquad ((t,\alpha)\ne(0,0)).
\]
Indeed the complementary block, the mean and the scaled sine have bounded inverses in the successive eliminations at $c=g$. Each elimination is a congruence by a uniformly bounded triangular map with uniformly bounded inverse. What remains is a scalar comparable to $t^2+\alpha^2$. Taking inverses in the congruence gives both bounds. In the original coordinates $\|N_\alpha^{-1}\|$ cannot stay bounded as $\alpha\to0$ since $N_\alpha W\to0$.

Normalize $v_\alpha$ by its unit mean coordinate in the reduced system. Then $\widehat v_\alpha=R_\alpha^{-1}v_\alpha$ extends smoothly through zero by solving the transformed Schur equations. With $\widehat B_\alpha=R_\alpha^*B_\alpha R_\alpha$, the scalar
\[
 b_\alpha=(\widehat B_\alpha\widehat v_\alpha,\widehat v_\alpha)
\]
stays positive through zero by the negative derivative of the scalar equation for the real root. Moreover $\widehat N_\alpha\widehat v_\alpha=(c_0-g)\widehat B_\alpha\widehat v_\alpha$ still holds at zero by continuity. The same index-one splitting as above now gives a positive boundedly invertible metric at zero in the transformed coordinates. Hence, for fixed $t\ne0$,
\[
 \mathcal E_\alpha[u]^{1/2}\asymp\|R_\alpha^{-1}u\|
   \asymp \operatorname{dist}(u,\C W)+\alpha\|u\| .
\]
The last equivalence follows by decomposing along $W$ and $\widehat e^\perp$.

\paragraph{Uniform control of the translation component.}
For $v=V_\alpha(\tau)u$, conservation and passage to zero give
\begin{equation}\label{br:quot}
 \operatorname{dist}(v,\C W)+\alpha\|v\|\le C\|u\|.
\end{equation}
To recover the component in $\C W$, decompose $v=v_\perp+\beta W$ orthogonally. For domain data,
\[
 \left|\frac{d}{d\tau}(v,W)\right|
 \leq \|v_\perp\|\,\|A_\alpha^*W\|
       +|\beta|\,\|A_\alpha W\|\,\|W\|
 \leq C\|u\|.
\]
Here $W$ is smooth, $A_\alpha^*W=kM_\alpha\partial_\alpha W$ is uniformly bounded, and $A_\alpha W=O(\alpha)$ by~\eqref{br:Adiff}. Integrating gives $\|V_\alpha(\tau)\|\le C(1+|\tau|)$.

For $V_\alpha(\tau)A_\alpha u=A_\alpha v$ the derivative estimate already bounds the component along $W$. Applying~\eqref{br:quot} to $A_\alpha u$ bounds the perpendicular component by $C\|A_\alpha u\|$. Thus
\[
 \|V_\alpha(\tau)A_\alpha u\|\le C(\|u\|+\|A_\alpha u\|).
\]
By~\eqref{br:Adiff} and $\alpha\|V_\alpha(\tau)\|\le C$, the same estimate holds with $A_0$ in place of $A_\alpha$ on both sides.

\paragraph{The range of the periodic generator.}
There is consequently a subspace on which no factor of time is lost. We claim that
\begin{equation}\label{br:range}
 \Ran A_0=\mathcal Z:=\{f:\Pi f=0,\ (f,Y)=0\},\qquad
 \sup_{\alpha,\tau}\|V_\alpha(\tau)|_{\mathcal Z}\|\le C .
\end{equation}
Indeed $A_0=-k\partial_x N_0$ with $N_0=M_0-g\Pi$. The unscaled Schur complement at $\alpha=0$ has exactly the sine kernel, since the block for the mean and cosine is invertible by the shifted calculation. Thus $N_0$ has kernel $\C W$. On $W^\perp$ its inverse has norm comparable to $|t|^{-2}$ as $t\to0$ at fixed $d,\kappa$. Indeed the odd block has a uniform gap off $W$ by continuity from the shear, while the even block reduces to $S(t,g)=H_\kappa t^2+o(t^2)$ by uniformly bounded eliminations.

Integration by parts gives $\Ran A_0\subset\mathcal Z$ because $Y_x=-tW$ and $N_0 W=0$. Conversely if $f\in\mathcal Z$, the horizontal mean-free primitive $-k^{-1}\partial_x^{-1}f$ is orthogonal to $W=-Y_x/t$ by integration by parts. Solve $N_0u=-k^{-1}\partial_x^{-1}f$ with $\|u\|\le C\|f\|$. This solution lies in the domain since $p$ is smooth and positive and the remaining terms in $N_0$ map into $H^1$ in $x$. Thus $A_0u=f$ and $\|u\|+\|A_0u\|\le C\|f\|$. The estimate for $V_\alpha A_0$ gives~\eqref{br:range}.

\paragraph{Forcing from general vorticity.}
Write
\[
 w(\tau)=w_f(\tau)-E_Y^*\eta(\tau),\qquad
 w_f(\tau)=e^{-\tau D_\alpha}w(0).
\]
The two transport identities preceding~\eqref{br:transport} give
\[
 \eta'=A_\alpha\eta+F,\qquad
 F=-k\partial_\alpha E_Y T_\alpha^{-1}w_f,\qquad \eta(0)=0 .
\]
Substitution recovers the Euler solution, first for smooth initial data and then by density. The free term carries the entire initial vorticity, including its part outside the band. The forcing has norm bounded by $C\|w(0)\|_2$ and its horizontal mean is $O(\alpha\|w(0)\|_2)$. A direct use of the linear bound on $V_\alpha$ would now cost a second power of time.

The remaining obstruction to using~\eqref{br:range} is the $Y$ moment. Up to an error of order $\alpha$, this moment is the time derivative of a bounded quantity. In physical variables $T_0\Psi_{t,x}=a\Psi_{t,x}=-E_Y^*Y_x$ by differentiation of the upper level identity. Put $h(\tau)=(w_f(\tau),y)_2$. Then
\[
 \begin{aligned}
 (F,Y)_{\mathcal H}
 &= k(E_Y T_0^{-1}w_f,Y_x)_{\mathcal H}+O(\alpha\|w(0)\|_2)\\
 &=-k(w_f,\Psi_{t,x})_2+O(\alpha\|w(0)\|_2)
   =h'(\tau)+O(\alpha\|w(0)\|_2),
 \end{aligned}
\]
since $h'=(w_f,D_\alpha y)_2$, $D_0y=-k\Psi_{t,x}$ and $D_\alpha-D_0$ is $O(\alpha)$ in operator norm. Here $y$ belongs to the transport domain.

Take $b=(I-\Pi)Y/\|(I-\Pi)Y\|^2$, with $\|b\|\sim |t|^{-1}$ by~\eqref{br:Y}. This is another source of amplitude dependence in the group bound. The equation for $\eta-bh$ has initial norm at most $C\|w(0)\|_2$ and forcing
\[
 F-bh'+A_\alpha b\,h=f+\mathcal R,\qquad
 f\in\mathcal Z,\quad \|f\|\le C\|w(0)\|_2,\quad
 \|\mathcal R\|\le C\alpha\|w(0)\|_2 .
\]
Indeed set $G=F-bh'$. Then $\Pi G$ and $((I-\Pi)G,Y)$ are both $O(\alpha\|w(0)\|_2)$. Since $\Pi b=0$ and $(b,Y)=1$, take
\[
 f=(I-\Pi)G-\big((I-\Pi)G,Y\big)b+A_0 b\,h .
\]
The remainder bound follows from~\eqref{br:Adiff}. In Duhamel's formula,~\eqref{br:range} controls propagation of $f$. For $\alpha>0$ the factor $\alpha$ in the remainder cancels the loss $1/\alpha$ in~\eqref{br:quot}, and at $\alpha=0$ the remainder vanishes. Thus the integrand stays bounded by $C\|w(0)\|_2$. Integrating in either time direction and using the linear group bound on the initial value of $\eta-bh$ gives the asserted upper bound for $w$.

\paragraph{Sharpness.}

Finally $W$ itself belongs to $\mathcal Z$ and $A_0 W=0$. Choose $u$ with $A_0u=W$. Then $-E_Y^*(u+\tau W)$ is an exact periodic vorticity solution. Its nonzero linear coefficient is proportional to $\partial_x\omega_0$. This gives the lower bound for large $|\tau|$, and the fixed translation vector suffices on bounded intervals.

The character decomposition yields the same two bounds on every finite cover. On the full strip use the Bloch transform and norm continuity in phase for fixed $\tau$. The latter follows by bounded perturbation since $D_\alpha-D_0$ is a bounded multiplier and the elliptic term is norm continuous. Thus the essential supremum over the fibers contains the periodic lower bound.
\end{proof}

\section{Unstable dimensions for the explicit family}\label{sec:counts}

For the Kelvin--Stuart and Fadeev profiles let~$H_\eps=\cosh y+\eps\cos x$. Then
\begin{equation}\label{coefficients}
 h=-\frac{\eps\sin x}{H_\eps},\qquad p=\frac{\sinh y}{H_\eps},\qquad
 a_\eps=\frac{2(1-\eps^2)}{H_\eps^2}\,.
\end{equation}
For~$0<\eps<1$ the cylinder hypotheses hold. The center is at~$(\pi,0)$ and the saddle at~$(0,0)$. The potential is positive and decays exponentially. The spectral count for Euler is exact, and bounds the magnetic one from above.

\begin{theorem}[Counts for the explicit row]\label{thm:counts}
For~$0\leq\eps<1$ there are no growing co-periodic modes of either system. At each~$0<\alpha<1$ all growing eigenvalues are real and semisimple.
\begin{enumerate}[label=\textup{(\roman*)}]
\item \emph{Magnetic islands.} We have~$\Nm=0$ at~$\eps=0$ and~$\Nm=1$ at every positive amplitude.
\item \emph{Euler vortices.} For~$0<\eps<1$,
\begin{equation}\label{dimension}
 1\leq\Nm\leq\Ne=n^-(q_z)\leq n^-(q_z)+\dim\ker q_z\leq2\,.
\end{equation}
Uniformly over all nontrivial phases, $\Ne=2$ for $0\leq\eps\leq1/6$ and $\Ne=1$ for $\eps_l<\eps<1$ with some $\eps_l\in(1/6,1)$. For each fixed nontrivial phase, $\ker q_z\ne0$ at some intermediate amplitude. Whenever this kernel is nonzero, it is one-dimensional.
\end{enumerate}
\end{theorem}

Three indices enter this count. For $0<\eps<1$ and $z\ne1$, the local form $\ell_\eps$ on $X_z$ has index two. The Euler form adds the orbit penalty $\int a_\eps |P_z f|^2$ on the same space. It can retain either one or both negative directions. In the magnetic problem the domain shrinks to
\[
 \mathcal R_z\ \subset\ Z_z:=X_z\cap\ker P_z\ \subset\ X_z .
\]
Theorem~\ref{thm:Msecond} gives index one on each of the two smaller spaces. The count requires no identification of $\mathcal R_z$ with $Z_z$.

Here is the order of the proof. Lemma~\ref{lem:local} supplies the upper bound. Section~\ref{sec:twotest} constructs the second Euler direction at small amplitude. A weighted trace estimate then rules out that direction near concentration, even as the phase tends to zero. Section~\ref{sec:periodic} treats the periodic character. For the magnetic count at positive amplitude we need the extra constraint in Theorem~\ref{thm:Msecond}. The shear is treated separately in Section~\ref{sec:trace}.

\subsection{The local elliptic index}\label{sec:localindex}

We first determine the index before imposing the orbit constraint. A useful feature of the Liouville equation is that an element of the elliptic kernel has two harmonic second-order expressions. This determines whether zero can occur without requiring explicit higher eigenvalues in the twisted space.

\begin{lemma}\label{lem:local}
For every~$0\leq\eps<1$ and~$0<\alpha<1$, the form~$\ell_\eps$ on~$X_z$ has negative index two and trivial kernel.
\end{lemma}

\begin{proof}
Put~$U=-\Psi_\eps$ and~$\zeta=x+\I y$, with~$\partial_\zeta=(\partial_x-\I\partial_y)/2$. A weak kernel vector~$v$ belongs to~$H^2_z$ and satisfies
\begin{equation*}
 4U_{\zeta\bar\zeta}=-e^{2U},\qquad 4v_{\zeta\bar\zeta}=-2 e^{2U}v\,.
\end{equation*}
Local elliptic regularity gives smoothness. Differentiating the equations and cancelling the terms containing $e^{2U}$ gives
\begin{equation}\label{jets}
 \partial_{\bar\zeta}(v_{\zeta\zeta}-2U_\zeta v_\zeta)=0,\qquad
 \partial_\zeta(v_{\bar\zeta\bar\zeta}-2U_{\bar\zeta}v_{\bar\zeta})=0\,.
\end{equation}
The two quantities in parentheses are harmonic and in~$L^2_z$, since $\nabla U$ is bounded. In each horizontal frequency $k$ their vertical Fourier transforms are annihilated by $k^2+\eta^2$, hence vanish almost everywhere. All second derivatives of~$v$ are now determined linearly by its value and gradient. Along any smooth curve these three data satisfy a linear ordinary differential equation. Three solutions of this system on the plane are
\begin{equation}\label{three}
 \frac{\sin x}{H_\eps},\qquad \frac{\sinh y}{H_\eps},\qquad
 \frac{\cos x+\eps\cosh y}{H_\eps}\,.
\end{equation}
Indeed they solve~$Lv=0$ by differentiation in~$x,y,\eps$ for~$\eps>0$ and by continuity at zero. Their first and second derivatives decay at both ends, so the two harmonic expressions vanish also for these periodic functions. At $(0,0)$ the first two have zero value and gradients $(1,0)/(1+\eps)$ and $(0,1)/(1+\eps)$. The third has value one. Uniqueness along curves makes~$v$ a linear combination of~\eqref{three}, which is periodic and thus zero in the given fiber.

In the energy metric $\ell_\eps$ is represented by the identity plus a compact operator. The latter varies continuously in norm on compact amplitude intervals. Thus its negative index cannot change without a kernel. It remains to compute the index at the shear. At~$\eps=0$, on frequency~$k$ the operator is~$A^*A+k^2-1$ with~$A=\partial_y+\tanh y$. Since~$AA^*=-\partial_y^2+1$, only~$\ker A=\operatorname{span}\{\sech y\}$ contributes and exactly the frequencies~$\alpha,\alpha-1$ have~$|k|<1$.
\end{proof}

\paragraph{The physical eigenvalue problem in LLZ.}
The constancy of the index does not imply constancy of the weighted eigenvalues. We compare the problem $Tv=\mu a_\eps v$ on $X_z$ with~\cite[(4.8), Theorem~4.4(2)]{LLZ}, for $0<\alpha\leq1/2$. The periodic representative $u$ in that problem corresponds to $v=e^{\I\alpha x}u$. Thus the gradient norm of $v$ controls its $L^2$ norm by~\eqref{gap}, consistently with~\cite[Lemma~4.1 and Remark~4.2]{LLZ}.

In fact the first eigenvalue is strictly smaller than the proposed value $\alpha(1+\alpha)/2$ in~\cite[(4.15)]{LLZ} for \emph{every} $0<\eps<1$. Take $f=e^{\I\alpha x}\sech^\alpha y$. At the shear $Tf=\alpha(1+\alpha)\sech^2 y\,f$. This gives the minimum there. Indeed, on a frequency $k\in\alpha+\Z$ the one-dimensional numerator minus $\alpha(1+\alpha)/2$ times its denominator is
\[
 \|(\partial_y+\alpha\tanh y)v_k\|_2^2+(k^2-\alpha^2)\|v_k\|_2^2\ge0 .
\]
For positive amplitude the Dirichlet integral of $f$ is unchanged, while its weighted mass increases. Indeed
\[
 \int a_\eps |f|^2=8\pi\int_0^1(1-t^2)^\alpha\dd F_\eps(t),
 \qquad F_\eps(t)=\frac{t}{\sqrt{1-\eps^2+\eps^2t^2}} .
\]
Here we used $\int_0^{2\pi}(B+\eps\cos x)^{-2}\dd x=2\pi B(B^2-\eps^2)^{-3/2}$ with $B=\cosh y$ and then $t=\tanh y$. Thus $F_\eps'=(1-\eps^2)(1-\eps^2+\eps^2t^2)^{-3/2}$. The endpoints of $F_\eps$ are $0,1$, and $F_\eps(t)>t=F_0(t)$ in the interior. Integration by parts against the strictly decreasing weight proves the strict increase. Consequently
\[
 \mu_1(\eps,\alpha)\le\frac{\int|\nabla f|^2}{\int a_\eps|f|^2}
 <\frac{\int|\nabla f|^2}{\int a_0|f|^2}=\frac{\alpha(1+\alpha)}2 .
\]

The first eigenvalue tends to zero as $\eps\uparrow1$. Put $\delta=1-\eps$, $r^2=(x-\pi)^2+y^2$ and $l=\log(1/\sqrt\delta)$. The test equal to one on $r\leq\sqrt\delta$, to $\log(1/r)/l$ for $\sqrt\delta<r<1$ and to zero outside has energy $2\pi/l$ and weighted mass at least $\pi/2$, since $H_\eps\leq\delta+r^2$ on the inner disk. It is admissible for every multiplier. Thus the lowest quotient is at most $4/l$.

One can see the domain obstruction directly. Undoing the gauge on the $n=0$ vector in~\cite[Theorem~4.4(2)]{LLZ} gives $v=e^{\I\alpha\theta_\eps}(1-\gamma_\eps^2)^{\alpha/2}$, where
\begin{equation*}
|v|=(1-\gamma_\eps^2)^{\alpha/2},\qquad
 \gamma_\eps=\frac{\sqrt{1-\eps^2}\sinh y}{H_\eps},
\end{equation*}
by~\cite[(2.63)--(2.64)]{LLZ}. Since $\gamma_\eps\to\pm\sqrt{1-\eps^2}$ as $y\to\pm\infty$, its modulus tends to $\eps^\alpha$ at both ends, independently of the branch of $\theta_\eps$. Hence it is outside $X_z$ whenever $\eps>0$. In particular the decay like $\sech^\alpha y$ attributed to this vector in~\cite[\S6.2.2]{LLZ} holds at the shear only.

The branch in~\cite[(2.48)--(2.51), (2.61)--(2.64)]{LLZ} also gives a local obstruction. When $\eps\cosh y>1$, the first spherical coordinate at $x=\pi$ is positive, and the second changes from positive to negative across that line. Thus the left and right limits of $\theta_\eps$ are $0$ and $2\pi$, respectively, and
\[
 v(\pi+,y)-v(\pi-,y)=(z-1)\xi_\eps(\pi,y)^\alpha,\qquad
 \xi_\eps(\pi,y)=\frac{\eps\cosh y-1}{\cosh y-\eps}>0 .
\]
This jump excludes local $H^1$ regularity. The periodic gauge multiplies it by $e^{-\I\pi\alpha}$, while the obstruction at infinity is independent of the branch.

\paragraph{Consequences for the index and for growth.}
We distinguish the following conclusions.
\begin{enumerate}[label=\textup{(\roman*)}]
\item The first eigenvalue and proposed first vector in~\cite[Theorem~4.4(2)]{LLZ} fail in the physical space at every positive amplitude. This tests the passage from the angular problem to the physical domain. It does not decide each higher level. At $\eps=0$ the end obstruction disappears. At $\alpha=1/2$ the two lists in~\cite[(4.15)]{LLZ} overlap, so coincident levels must be counted together.

The same quotient gives a check on~\cite[Theorem~3.4(2)]{LLZ}. For $m\ge2$ take $\alpha=1/m$ and repeat the twisted test on $m$ cells. Summing the characters gives zero weighted midline mean in~\cite[(3.7)]{LLZ} and zero weighted area mean, so the projection in~\cite[(3.19)]{LLZ} vanishes. Splitting into real and imaginary parts preserves both mean conditions. At least one nonzero part has quotient no larger than the complex one. Hence the first value on the cover is strictly below the proposed $(1/m)(1+1/m)/2$ for $\eps>0$.

\item The proposed $H^1_\alpha$ span in~\cite[Corollary~4.5(1)]{LLZ} contains a vector outside that space, so the corresponding orthogonal complement in part~(3) is not defined as written. Weighted $L^2$ membership in~\cite[(4.30)]{LLZ} does not justify using this vector in the energy calculation beginning at~\cite[(4.31)]{LLZ}.
\item The index and nullity in~\cite[Corollary~4.5(1)--(2)]{LLZ} survive. Lemma~\ref{lem:local} proves the unconstrained index two and trivial kernel without the proposed eigenfunctions. The same conclusions hold for the weighted vorticity form. Use the unprojected map $C_{\rm loc}=\sqrt{a_\eps}\,j:X_z\to L^2_z$ and vorticity variable $\omega/\sqrt{a_\eps}$. The forms are represented by $I-C_{\rm loc}^*C_{\rm loc}$ and $I-C_{\rm loc}C_{\rm loc}^*$, respectively. Their nonpositive spectra agree by the singular-value correspondence. This argument identifies the dimensions without prescribing a weighted vorticity basis.
\item The Euler instability conclusions of~\cite[Theorems~1.1, 1.2, 3.11 and 3.15]{LLZ} follow at positive amplitude from Theorem~\ref{thm:main} and the character decomposition. The growing modes lie in the weighted space since $\omega/\sqrt{a_\eps}=\sqrt{a_\eps}(I-Q_\la)\varphi\in L^2_z$ by Section~\ref{sec:reflected}. Conversely weighted vorticities belong to $L^2_z$ by boundedness of $a_\eps$. The overall transport signs in~\cite[(4.2)]{LLZ} and the expression for $J_\eps$ just above it differ. Reflection in $y$ reverses transport while preserving the fiber, the weight and the inverse Laplacian, so the count is the same for either sign. On a finite cover each nontrivial character automatically satisfies the circulation condition in~\cite[(3.1)]{LLZ}, by summation over the cells. The next argument also covers the shear. We return to the separate magnetic question in Section~\ref{sec:trace}.
\end{enumerate}

\subsection{Two Euler modes at small amplitude}\label{sec:twotest}

The shear is excluded by $\Psi_x\not\equiv0$ in~\eqref{steady}, but the proof of Proposition~\ref{prop:rayE} applies directly. Each horizontal frequency $k\in\alpha+\Z$ is nonzero, and multiplication by $\I k\tanh y$ has trivial $L^2$ kernel. Thus $P_z=0$. Midline reflection still reverses transport, and $p=\tanh y>0$ on the upper half gives the odd-space estimate by the same ground state identity. The potential is positive and decays exponentially. Consequently $\Ne=n^-(\ell_0)=2$ by Lemma~\ref{lem:local}, in agreement with~\cite[Remark~4.8]{LLZ}.

For $\eps>0$ we have
\begin{equation}\label{positivecorrection}
 q_z[v]=\ell_\eps[v]+\int a_\eps |P_zv|^2\,.
\end{equation}
Here~$\ell_\eps$ denotes~$\ell$ for the potential~$a_\eps$. Any nonpositive subspace of $q_z$ projects injectively onto the negative space of $\ell_\eps$. Indeed a vector in the kernel of this projection would have $\ell_\eps[v]>0$ unless it vanished, by Lemma~\ref{lem:local}. The dimension is therefore at most two. Together with~\eqref{mainbound} and Proposition~\ref{prop:Euler} this proves~\eqref{dimension}.

\paragraph{An explicit interval with two modes.}
Put $e=\eps$ and suppose $0<e\leq1/6$. We construct one negative direction with zero side traces. The cut translation will then supply the second direction through its derivative jump.
On the cut cell put $w=\sin(x/2)$, $B=\cosh y$ and
\[
 b(B)=B^{-1/2}\left(1-\frac{3}{10B^2}\right),\qquad
 s=w b(B),\qquad h_*=\frac{\sin x}{H_\eps}.
\]
The trial $s$ was suggested in a review of an earlier version. Both $s$ and $h_*$ extend by any multiplier. Write
\[
 E=\int|\nabla s|^2,\qquad L=\int a_\eps s^2,\qquad
 L_{\rm tr}=\int_{H_\eps<1+\eps}a_\eps s^2 .
\]
The projection vanishes on passing trajectories and commutes with multiplication by $\sqrt{a_\eps}$. Thus
\[
 q_z[s]=E-L+L_{\rm tr}
       -\int_{H_\eps<1+\eps}a_\eps |(I-P_z)s|^2 .
\]
We retain part of the last integral by testing against a single function of zero orbit average. All four terms are independent of the nontrivial multiplier since every trapped orbit lies within one cell.

\paragraph{The full cell.}
The integrals $I_j=\int_\R\sech^j y\dd y$ satisfy $I_1=\pi$, $I_2=2$ and
$I_{j+2}=jI_j/(j+1)$. Since
\[
 s_y=-\tfrac12 w B^{-1/2}\tanh y\,(1-3/(2B^2)),
\]
this recurrence gives $E=1599\pi^2/6400<2.466$. To bound $L$ from below, expand $(1+e\cos x/B)^{-2}$ in its absolutely and uniformly convergent series. With $c_n=\pi^{-1}\int_0^{2\pi}w^2(-\cos x)^n\dd x$, the coefficient of $e^n$ in $L/(1-e^2)$ is
\[
 2\pi(n+1)c_n\left(I_{n+3}-\tfrac35 I_{n+5}+\tfrac9{100}I_{n+7}\right).
\]
The bracket integrates a square against a positive weight. Since $2w^2=1-\cos x$, we have $c_n=4^{-m}\binom{2m}{m}$ for $m=\lceil n/2\rceil$. Keeping the first five terms gives
\[
 L\geq L_4(e):=(1-e^2)\left(
 \frac{97\pi^2}{160}+\frac{4072\pi}{2625}e+
 \frac{1629\pi^2}{2560}e^2+\frac{1552\pi}{875}e^3+
 \frac{13101\pi^2}{20480}e^4\right).
\]

\paragraph{The trapped region.}
Use $t=\sinh(y/2)/(\sqrt e\,w)$, so $|t|<1$. Write
\[
 X=w^2,\quad V=Xt^2,\quad Y=X-V,\quad r=\frac{2e}{1+e},
 \qquad [f]=\int_0^{2\pi}\int_{-1}^1 w^3 f\dd t\dd x .
\]
We have $B=1+2eV$, $H_\eps=(1+e)(1-rY)$ and $\dd y=2\sqrt e\,w\sqrt{2/(B+1)}\dd t$. Hence
\[
 L_{\rm tr}=4\sqrt e\,\frac{1-e}{1+e}
 \left[\frac{F(B)}{(1-rY)^2}\right],\qquad
 F(B)=b(B)^2\sqrt{\frac{2}{B+1}} .
\]
To keep track of the variation of $F$, we use the quadratic upper bound
\[
 F(1+u)\leq f(u):=\frac{201}{400}-\frac{49}{100}(u-3/25)^2
 \qquad (0\leq u\leq1/3).
\]
We verify this and the final polynomial inequalities below. For the constant term we need an upper bound on $[(1-rY)^{-2}]$. Its coefficient of $r^n$ is
\[
 A_n=(n+1)\int_0^{2\pi} w^{2n+3}\dd x\int_{-1}^1(1-t^2)^n\dd t,\qquad
 \frac{A_{n+1}}{A_n}=\frac{(2n+4)^2}{(2n+3)(2n+5)} .
\]
The ratios decrease from $16/15$ to $1$, with second ratio $36/35$. Since $A_0=16/3$, a geometric sum gives
\[
 [(1-rY)^{-2}]\leq A:=\frac{16}{3}\left(1+\frac{(16/15)r}{1-(36/35)r}\right).
\]
For the subtracted square we use the lower bound $(1-rY)^{-2}\geq1+2rY$. All the moments below follow by integrating $t$ first and using
\[
 [X^i t^{2j}]=\frac{8(2i+2)!!}{(2i+3)!!(2j+1)}\qquad(i,j\ge0).
\]
In particular
\begin{align*}
 P_0&=[(2eV-3/25)^2]=\tfrac{512}{175}e^2-\tfrac{256}{375}e+\tfrac{48}{625},\\
 P_1&=[Y(2eV-3/25)^2]=\tfrac{8192}{11025}e^2-\tfrac{1024}{4375}e+\tfrac{128}{3125}.
\end{align*}
Combining the two bounds gives
\[
 L_{\rm tr}\leq4\sqrt e\,\frac{1-e}{1+e}
 \left(\frac{201}{400}A-\frac{49}{100}(P_0+2rP_1)\right).
\]

\paragraph{The contribution of the orbit fluctuations.}
On the trapped set put
\[
 C=\cosh(y/2),\qquad U=1-X-V,\qquad
 g=wC H_\eps^2 U=\frac{H_\eps^3}{e}
    D\big(\sinh(y/2)\cos(x/2)\big).
\]
The last equality follows by differentiation on each trapped circle. Since $H_\eps$ is constant along that circle, the time average of $g$ vanishes. Extend $g$ by zero on passing trajectories and by the multiplier across cells. This gives $P_zg=0$ and requires only $L^2$ regularity across the separatrix. By Cauchy--Schwarz,
\[
 \int_{H_\eps<1+\eps} a_\eps |(I-P_z)s|^2
 \geq\frac{|\int a_\eps s g|^2}{\int a_\eps g^2}
 =4\sqrt e(1-e^2)\frac{[b(B)U]^2}{[C H_\eps^2 U^2]} .
\]

On $1\leq B\leq4/3$ we have $4B^{9/2}b''(B)=3B^2-21/2<0$.
Since $b(4/3)>7/10+1/54$ and $b'(1)=1/4$, the chord and the tangent at one give
\[
 eV/9\leq b(1+2eV)-7/10\leq eV/2 .
\]
Subtract the lower bound before estimating the part where $U>0$. With $V\max(U,0)\leq(1-X)^2/4$ we obtain
\[
 [b(B)U]\leq\tfrac7{10}[U]+e\left(\tfrac19[VU]+\tfrac7{72}[(1-X)^2]\right)
 =-\tfrac{112}{450}-\tfrac{202}{14175}e .
\]
For the denominator use $C=\sqrt{1+eV}\leq1+eV/2$ and expand $H_\eps^2$ exactly. This gives
\begin{align*}
 [C H_\eps^2U^2]&\leq[(1+eV/2)(1+e(1-2Y))^2 U^2]\\
 &=\tfrac{176}{225}+\tfrac{29696}{33075}e+\tfrac{12304}{24255}e^2+
 \tfrac{2666912}{31216185}e^3<.947 .
\end{align*}
Thus the trapped fluctuations contribute at least
$4\sqrt e\,(35/36)(112/450)^2/.947>.254\sqrt e$.

\paragraph{The sign up to $1/6$.}
We have proved $q_z[s]\leq E-L_4(e)+\sqrt e\,C_*(e)$, subject to the bound on $F$, where
\[
 C_*(e)=4\frac{1-e}{1+e}
 \left(\frac{201}{400}A-\frac{49}{100}(P_0+2rP_1)\right)-.254 .
\]
Put $D_*=(1+e)^2(35-37e)>0$ to clear denominators. Write $\underline L_4$ for $L_4$ with $\pi$ replaced by $3.14159$. We use $\sqrt e\leq1.22475(e+1/6)$, which follows from the tangent at $1/6$.

Here are the finite arithmetic details. For $P(x)=\sum_{j=0}^n p_jx^j$ on $[0,h]$ let
\[
 B_i(P,h)=\sum_{j=0}^i p_jh^j\binom ij\big/\binom nj,\qquad 0\leq i\leq n.
\]
The identity $P(hv)=\sum_{i=0}^n B_i(P,h)\binom ni v^i(1-v)^{n-i}$ bounds $P$ below by the smallest coefficient. Substitution gives the following rational bounds, with the index $i$ of the minimum. All terminating decimals denote exact rationals.
\[
\begin{array}{lrrrc}
 P & n & h & i & B_i(P,h)\ \text{exceeds}\\ \hline
 (2+u)(1+u)^{10} f(u)^2-2((1+u)^2-3/10)^4 &15&1/3&5& .0004\\
 D_* C_* &5&1/6&0&361\\
 D_*(\underline L_4-2.467-1.22475(e+1/6)C_*)&9&1/6&9&.019
\end{array}
\]
The first row proves $F(1+u)\leq f(u)$ by squaring, since $f$ is positive on the interval. The second gives $C_*>0$, so the tangent bound applies with the required sign. The last row and $E<2.466$ give
\[
 q_z[s]\leq E-\underline L_4(e)+1.22475(e+1/6)C_*(e)<-10^{-3}.
\]

\paragraph{From the sign to the count.}
By Proposition~\ref{prop:access}, $P_z h_*=0$. Since $s$ has zero side traces, the jump formula~\eqref{jump} gives $q_z[h_*]=q_z(h_*,s)=0$, while $q_z(h_*,\cdot)$ is nonzero for $z\ne1$.
The side weight decays exponentially, so the formula extends by a height cutoff. Choose $v$ with $q_z(h_*,v)\ne0$ and put $\widehat v=v-q_z(v,s)s/q_z[s]$. Then
\[
 q_z(\widehat v,s)=0,\qquad
 \det\operatorname{Gram}_{q_z}(h_*,\widehat v)=-|q_z(h_*,v)|^2<0 .
\]
Thus the plane supplies a negative direction orthogonal to $s$ for $q_z$. By~\eqref{dimension}, $\Ne=2$ and $\ker q_z=0$. The count includes multiplicity and does not require distinct rates.

\paragraph{Comparison with Fig.~7 of LLZ.}
The discussion of the $N=7$ calculation in~\cite[\S6.2.2, Fig.~7]{LLZ} reports the loss of a branch at $0.14$ for $\alpha=1/3$ and at $0.16$ for $\alpha=1/2$. Both values lie strictly inside the interval just proved. Thus neither is a transition of the constrained form. Moreover, Theorem~\ref{thm:second} rules out an amplitude with one growing mode at $1/3$ and two at $1/2$. The sign estimate gives no lower bound on the smaller growth rate.

\paragraph{Sampling and resolution.}
We discretized~\cite[(6.3)--(6.4)]{LLZ} with Fourier indices $|k|\leq N$ and Hermite orders $0\leq n\leq2N$. The caption of Fig.~7 refers to positive real parts. We count positive real roots, since the growing exponents of the full problem are real. At $N=7$ and pairing we found a second positive real root at $.14$ but only one positive real root at $.15$ and $.16$. On the mesh $.02,.04,\ldots,.16$ the second root was first absent at $.14$ and $.16$ for phases $1/3$ and $1/2$, respectively. These values agree with the reported cutoffs. The mesh used in Fig.~7 is unspecified.

At $\eps=3/20$ and $\alpha=1/3$, increasing $N$ from $7$ to $10,14,20$ restored the second positive real root, with values $.01492$, $.03220$ and $.04728$. Keeping $|k|\leq7$ and increasing the maximum Hermite order to $40,80,128$ gave $.04728$, $.05932$ and $.06281$, respectively. The smaller root is sensitive to vertical resolution.

We formed the weak matrix of $D(T-a_\eps)$ against that of $T$. Reflection in $y$ reverses transport and preserves the truncation, so the overall sign does not affect the spectrum. Transport exchanges even and odd Hermite orders. After mass inversion we computed squared rates from the product of the off-diagonal blocks, retaining $\Rea(\la^2)>10^{-10}$ and $|\operatorname{Im}(\la^2)|<10^{-8}$. We used $128$ equally spaced points in $x$ and $600$ midpoints on $|y|\leq\sqrt{4N+1}+8$. Doubling both counts changed the displayed rates by less than $10^{-10}$. A separate full-matrix calculation differentiated the Hermite functions directly and used $\Rea\la>10^{-7}$ and $|\operatorname{Im}\la|<10^{-7}$. It gave the same positive real roots to the displayed precision in the cases compared. At $N=20$ and pairing the finite pencil also had nonreal roots with positive real part. These checks provide no error bound for the rates of the full problem.
\subsection{A cancellation uniform in the phase}\label{sec:cancel}

The derivative jump of the cut translation gives a normalization that remains effective as $z\to1$, where the constant in the fiber Poincar\'e inequality degenerates. For~$0\leq\eps<1$ put
\begin{equation*}
 b_\eps(y)=(\cosh y+\eps)^{-1},\qquad
 \mathcal L_\eps f=\int_\R b_\eps(y) f(0,y)\dd y .
\end{equation*}
For~$\eps>0$, with~$h_*=\sin x/H_\eps$ taken on the cut cell,~\eqref{jump} gives
\begin{equation}\label{cancel}
 q_z(h_*,f)=(\bar z-1)\overline{\mathcal L_\eps f},
 \qquad q_z[h_*]=0 .
\end{equation}
Here $\mathcal L_\eps h_*=0$ and $P_z h_*=0$. Identity~\eqref{cancel} extends to $\eps=0$. Indeed $P_z=0$ at the shear and $h_*=\sin x\sech y$ solves $(T-a_0)h_*=0$ inside the cut cell. Green's formula gives
\[
 q_z(h_*,f)=\int_{\R}\sech y\,
       \overline{f(2\pi,y)-f(0,y)}\dd y
       =(\bar z-1)\overline{\mathcal L_0 f}.
\]

\begin{lemma}\label{lem:cancel}
If the nonpositive dimension of~$q_z$ is at least two, there exists a vertically even~$f$ independent of~$h_*$ with~$q_z[f]\leq0$ and~$\mathcal L_\eps f=0$. One may impose any additional homogeneous linear condition whose functional does not vanish on~$h_*$. Moreover, every~$f\in X_z$ with~$\mathcal L_\eps f=0$ satisfies
\begin{equation}\label{weightbound}
 \int\sech^2 y\,|f|^2\leq C\int|\nabla f|^2
\end{equation}
with an absolute constant.
\end{lemma}

\begin{proof}
Project a nonpositive plane to the vertically even subspace. This projection is injective and preserves nonpositivity by Lemma~\ref{lem:ground}. If the projected plane contains~$h_*$, its whole restriction pairs to zero with~$h_*$ by semidefiniteness. Otherwise intersect the plane with the kernel of~$q_z(h_*,\cdot)$. In either case~\eqref{cancel} gives the required vector. Adding a multiple of~$h_*$ preserves both the form value and the cancellation, allowing the additional condition.

Write~$m_f(y)$ for the horizontal mean on the cut cell. Then
\begin{equation*}
 |f(0,y)-m_f(y)|\leq C\|f_x(\cdot,y)\|_2,\qquad
 |m_f(y)-m_f(0)|\leq C\sqrt{|y|}\,\|f_y\|_2.
\end{equation*}
Integrate against~$b_\eps$, which lies between~$\tfrac12\sech y$ and~$\sech y$. The cancellation gives~$|m_f(0)|\leq C\|\nabla f\|_2$. Horizontal Poincar\'e after subtraction of the mean proves~\eqref{weightbound}. The estimate only uses the cancellation, so it also holds on a cell without a prescribed multiplier.
\end{proof}

\subsection{Concentration at the center}

As $\eps\uparrow1$, the vorticity concentrates at the center of each cell. We show that the nonpositive dimension of~$q_z$ then drops to one. After rescaling, comparison with invariant functions lets us subtract the circular average in the limiting upper bound on the sphere. Vertical symmetry then leaves only one first spherical harmonic.

\begin{proposition}\label{prop:large}
For all~$\eps$ sufficiently close to one and all~$0<\alpha<1$, the nonpositive dimension of~$q_z$ is one.
\end{proposition}

\begin{proof}
Suppose there are nonpositive planes along a sequence~$\eps\uparrow1$ at arbitrary nontrivial phases. The horizontal gap can close much faster than the concentration scale. We use~\eqref{weightbound} in place of~\eqref{gap}.

Write~$\delta=1-\eps$, $\sigma=\sqrt{2\delta}$ and set
\begin{equation*}
 X=((x-\pi)/\sigma,y/\sigma),\qquad S_\delta(X)=H_\eps(x,y)/\delta\,.
\end{equation*}
Lemma~\ref{lem:cancel} supplies a vertically even~$f$ with~$q_z[f]\leq0$, $\mathcal L_\eps f=0$, $\|\nabla f\|_2=1$ and
\begin{equation*}
 \int_{|X|<1}X_1 f(\pi+\sigma X_1,\sigma X_2)\dd X=0.
\end{equation*}
The disk moment is nonzero on~$h_*$, since~$X_1\sin(\pi+\sigma X_1)<0$ almost everywhere on the disk. Let~$c_\delta$ be the mean of the rescaled function on the unit disk, and set~$v_\delta(X)=f(\pi+\sigma X_1,\sigma X_2)-c_\delta$. On compact sets~$S_\delta\to1+|X|^2$. On the entire rescaled cell, the quadratic lower bounds for~$\cosh y-1$ and~$1+\cos x$ give~$S_\delta\geq c(1+|X|^2)$. The transformed potential measure is
\begin{equation}\label{scaledmeasure}
 a_\eps\dd x\dd y=W_\delta(X)\dd X,\qquad
 W_\delta=\frac{4(1+\eps)}{S_\delta^2}\longrightarrow W=\frac8{(1+|X|^2)^2}\,.
\end{equation}

The trapped region is contained in~$|x-\pi|\leq\pi$, $|y|\leq\operatorname{arcosh}3$. Extend~$f$ by its multiplier before subtracting~$c_\delta$. On disks of radius at most~$2C_0/\sigma$, with~$C_0$ fixed large enough to cover the physical rectangle before scaling, the rescaled gradient has bounded squared integral since only a bounded number of cells are involved. Poincar\'e's inequality bounds the difference of the means on consecutive dyadic disks by a constant. The unit mean is zero, so
\begin{equation*}
 \int_{|X|<R}|v_\delta|^2\dd X\leq C R^2(1+\log R)^2,\qquad 1\leq R\leq 2C_0/\sigma\,.
\end{equation*}
On each annulus $2^j\le|X|\le 2^{j+1}$ meeting the trapped set, the weight is $O(2^{-4j})$ by~\eqref{scaledmeasure}. Thus the weighted integral of $|v_\delta|^2$ on the trapped set outside $2^J$ is at most $C\sum_{j\ge J}(1+j)^2\,4^{-j}$, uniformly in the phase and scale. Locally~$v_\delta$ converges along a subsequence weakly in~$H^1$ and strongly in~$L^2$ to~$v$. Each fixed disk eventually lies inside the rescaled cell, so~$\int_{\R^2}|\nabla v|^2\leq1$. The limit is even in~$X_2$ and has zero first~$X_1$ moment on the unit disk.

On passing trajectories~$H_\eps\geq1+\eps$ and~$H_\eps\geq\cosh y-\eps$. Adding gives~$2H_\eps\geq1+\cosh y$, so~$a_\eps\leq16\delta\sech^2 y$. Their contribution to the weighted integral of~$|(I-P_z)f|^2$ is~$O(\delta)$ by~\eqref{weightbound}, since~$P_z f=0$ there. On the trapped trajectories, $c_\delta+F(S_\delta)$, extended by zero on passing trajectories and by the multiplier across cells, is invariant for every~$F\in C_c^\infty(\R)$. Only~$L^2$ regularity of this comparison function is required. Since~$P_z$ commutes with~$\sqrt{a_\eps}$, the best approximation property gives
\begin{equation*}
 1\leq\int a_\eps |(I-P_z)f|^2
 \leq O(\delta)+\int_{\mathrm{trapped}} W_\delta|v_\delta-F(S_\delta)|^2\dd X\,.
\end{equation*}
Each fixed disk is eventually trapped. Pass to the limit using the tail bound and take the infimum over~$F$. Functions of~$1+|X|^2$ of this kind are dense in the radial subspace of~$L^2(W\dd X)$. Writing~$v_r$ for the circular average gives
\begin{equation}\label{sphere}
 1\leq\int W|v-v_r|^2\leq\int|\nabla(v-v_r)|^2
 \leq\int|\nabla v|^2\leq1\,.
\end{equation}
For the middle estimate, stereographic projection identifies~$W\dd X$ with twice the round area on the unit sphere and preserves Dirichlet energy. Finite energy and weighted square integrability give~$H^1$ on the whole sphere. Indeed for a bounded truncation one can remove the omitted point by logarithmic cutoffs of vanishing Dirichlet energy and then remove the truncation by convergence in~$H^1$. The eigenvalues on the unit sphere are~$l(l+1)$ for integers~$l\geq0$, with first nonconstant eigenspace spanned by the coordinate functions. Apply the eigenvalue~$2$ to the mean-free function~$v-v_r$. The next inequality in~\eqref{sphere} follows by orthogonality of the circular average in gradient energy.

Equality makes~$v_r$ constant and~$v-v_r$ a linear combination of~$X_1/(1+|X|^2)$ and~$X_2/(1+|X|^2)$ by the first spherical harmonics. Evenness removes the second and the disk moment the first. This contradicts~\eqref{sphere}.
\end{proof}

\begin{proof}[The Euler transition in Theorem~\ref{thm:counts}]
Fix $z\ne1$ and identify the $L^2$ spaces by restriction to the cell. As $\eps\to\eps_0\in(0,1)$, the trapped projection $P_z(\eps)$ converges strongly to $P_z(\eps_0)$. For smooth compactly supported data, each limiting regular trapped circle and its period vary continuously by the implicit function theorem and smooth dependence of the flow. A point strictly in the passing region stays there, with zero projected value. Only the limiting critical levels are excluded, a null set. The averages are bounded by the supremum of the test and supported in a common bounded strip locally in amplitude. Dominated convergence, density and contractivity give strong convergence on $L^2$.

For the forms we need norm convergence. The maps $a_\eps j:X_z\to L^2_z$ are compact and norm continuous by the fixed gap and uniform decay. Strong convergence of the projections is uniform on the compact closure of $a_{\eps_0}j$ applied to the unit ball. Since $a_\eps P_z(\eps)j=P_z(\eps)a_\eps j$, the form operators are norm continuous. The change of index from two to one requires an intermediate kernel, necessarily one-dimensional by~\eqref{dimension}. This is an existence statement in amplitude. The uniqueness result in Theorem~\ref{thm:second} concerns variation of the phase at fixed amplitude. The same comparison and Proposition~\ref{prop:large} give the large-amplitude magnetic count.
\end{proof}

\subsection{The periodic character}\label{sec:periodic}

We include a direct check of the periodic endpoint, where~\eqref{gap} is lost. Use periodic functions with square integrable gradient modulo constants. For the mode equations one can choose representatives so that~$\la f=D\psi$ in MHD. In Euler require~$\omega\in L^2$ as before. Every potential~$v$ of finite Dirichlet energy has horizontal mean~$o(\sqrt{|y|})$ at infinity. Indeed integrate its mean derivative from a fixed large height and use Cauchy--Schwarz with the arbitrarily small tail norm. Its mean-free part belongs to~$L^2$ by Poincar\'e. In particular~$\sqrt{a_\eps}v\in L^2$.

With~$c_v=(\int a_\eps v)/(\int a_\eps)$ the periodic form satisfies the sharp inequality
\begin{equation}\label{periodicineq}
 \int a_\eps|v-c_v|^2\leq\int|\nabla v|^2\,.
\end{equation}
Indeed the map from the base cylinder given by
\begin{equation*}
 \frac1{H_\eps}\left(\cos x+\eps\cosh y,\sqrt{1-\eps^2}\sin x,
              \sqrt{1-\eps^2}\sinh y\right)
\end{equation*}
is a conformal parametrization of the unit sphere minus two points. At~$\eps=0$ this follows from the longitude and height coordinates. The map at~$\eps>0$ is obtained by replacing the first coordinate~$X_1$ by~$(X_1+\eps)/(1+\eps X_1)$ and multiplying the other coordinates by~$\sqrt{1-\eps^2}/(1+\eps X_1)$. Its inverse uses~$-\eps$. Differentiation gives the pullback metric~$(a_\eps/2)(dx^2+dy^2)$. The removability argument in~\eqref{sphere} and spherical Poincar\'e give~\eqref{periodicineq}.

For a magnetic mode put~$\chi=\psi/\la$, so~$f=D\chi\in L^2$ has finite energy. Since~$D a_\eps=0$, integration by parts gives~$\int a_\eps f=0$. We may test the equation by~$\chi$ as in~\eqref{weakMHD}. In both assertions take a height cutoff~$\chi_R$ equal to one on~$|y|<R$, zero for~$|y|>2R$, with derivatives bounded by~$C/R$ and~$C/R^2$. The mean estimate above gives~$\|\chi\|_{L^2(R<|y|<2R)}=o(R)$. Hence~$\chi_R\chi\to\chi$ in gradient norm and~$D(\chi_R\chi)\to f$ in~$H^1$ by the product rule and boundedness of~$\nabla u$. Interior smoothing works as in Lemma~\ref{lem:graphdensity}. Now~\eqref{periodicineq} gives~$\ell_\eps[f]\geq0$, excluding growth.

For Euler let~$P$ be the invariant projection in periodic~$L^2$, put~$b=\sqrt{a_\eps}\varphi$ and~$w=(I-Q_\la)b$. Then~$b\in\Dom D_2$ since~$Db=\sqrt{a_\eps}D\varphi\in L^2$. The mode equations give
\begin{equation*}
 \omega=\sqrt{a_\eps}w,\qquad \la w=-D(w-b),\qquad
 (w,b)=\|\nabla\varphi\|_2^2\,.
\end{equation*}
The last identity follows by testing the Poisson equation with the cutoffs just used. Pairing the second equation with~$w-b$ and taking real parts when~$\Rea\la>0$ gives~$\|w\|_2^2=\|\nabla\varphi\|_2^2$. But~$Pw=0$ and~$\sqrt{a_\eps}$ is invariant, so
\begin{equation*}
 \|(I-P)b\|_2\leq\|b-c_\varphi\sqrt{a_\eps}\|_2\leq\|\nabla\varphi\|_2\,.
\end{equation*}
Equality in Cauchy--Schwarz for~$(w,(I-P)b)$ forces~$w=(I-P)b$ and then~$\la w=0$. This excludes a nonzero growing mode in the periodic character for either equation.

\section{The Euler count and uniqueness of magnetic growth}\label{sec:order}

The cut translation already accounts for one growing direction in each problem. To decide whether there is a second, we compare the energies after imposing the single trace condition $\mathcal L_\eps f=0$. Only the cost of the antisymmetric part of $f$ varies with the phase. In the magnetic problem, accessibility also constrains the symmetric part.

\paragraph{Which stationary modes count?}
For $0<\eps<1$ and $z\ne1$, a \emph{neutral phase} means $\ker q_z\ne0$. This kernel parametrizes stationary Euler modes subject to $P_z\omega=0$, the constraint obeyed by every growing mode. Indeed stationarity means $D(\omega-a_\eps\varphi)=0$. Applying $I-P_z$ and using the constraint gives $T\varphi=a_\eps(I-P_z)\varphi$, precisely the kernel equation. Conversely that equation gives a stationary mode with zero projected vorticity.

Without the constraint there are additional stationary modes. For instance, for $z\ne1$ any $L^2_z$ invariant $g$ supported on trapped orbits can serve as the right side of $(T-a_\eps)\varphi=g$ by Lemma~\ref{lem:local} and Fredholm invertibility. Then $\omega=T\varphi$ is stationary.

\begin{theorem}[Euler vortices]\label{thm:second}
Fix~$0<\eps<1$ and restrict~$0<\alpha\leq1/2$. The Euler count is nonincreasing in~$\alpha$. There is at most one phase on this interval with~$\ker q_z\ne0$. If it exists, say~$\alpha_c$, then~$\Ne=2$ for~$\alpha<\alpha_c$ and~$\Ne=1$ for~$\alpha\geq\alpha_c$. At an interior neutral phase the simple eigenvalue of the energy form crosses zero with positive derivative.
\end{theorem}

\begin{theorem}[Magnetic islands]\label{thm:Msecond}
For~$0<\eps<1$ and~$0<\alpha<1$, put~$Z_z=X_z\cap\ker P_z$. Both~$\ell_\eps|_{Z_z}$ and~$\ell_\eps|_{\mathcal R_z}$ have negative index one and trivial kernel. In particular the growing magnetic exponent is unique and algebraically simple.
\end{theorem}

\paragraph{Reduction to a trace condition.}
On the cut cell put $h_*=\sin x/H_\eps$ as in Section~\ref{sec:cancel}. By~\eqref{cancel},
\[
 q_z(h_*,f)=(\bar z-1)\overline{\mathcal L_\eps f},
 \qquad \mathcal L_\eps f=\int_\R\frac{f(0,y)}{\cosh y+\eps}\dd y .
\]
Here $h_*\in\mathcal R_z$ is isotropic and pairs nontrivially with $Dg_z\in\mathcal R_z$ by Proposition~\ref{prop:access}. Thus~\eqref{iso:index} gives
\[
 n^-(q_z)=1+n^-(q_z|_{\ker\mathcal L_\eps}),\qquad
 \ker(q_z|_{\ker\mathcal L_\eps})=\C h_*+\ker q_z .
\]
The same identities hold for $\ell_\eps$ on either magnetic space, with the trace condition imposed within that space. We first compare phases for Euler. Beginning with the spherical criterion below, we prove that the magnetic constraint removes every remaining negative direction.

\subsection{Changing the multiplier}\label{sec:second}

On $0<x<2\pi$ let $Rf(x,y)=f(2\pi-x,y)$ and split
\[
 s=(f+Rf)/2,\qquad d=(f-Rf)/2 .
\]
For nonreal $z$ neither part need satisfy the original side condition. We therefore work on the cut cell. Let $\Ptr$ average on regular trapped circles and vanish on the passing set. Under cell restriction this is $P_z$ for every $z\ne1$, and it acts on both parts separately. Reflection preserves each trapped circle and its time measure. Thus $\Ptr d=0$, and orthogonality of the two parities gives
\begin{equation}\label{horizontalparts}
 q_z[f]=\ell_\eps[s]+\int a_\eps |\Ptr s|^2+\ell_\eps[d].
\end{equation}
The projection on the right is the same cell operator for every nontrivial phase. The multiplier enters only through the trace relation
\begin{equation}\label{tracerel}
 (1-z)s(0,y)=(1+z)d(0,y).
\end{equation}

For $0<\alpha<1/2$ this says $d(0,y)=-\I\tan(\pi\alpha)s(0,y)$. At pairing it says only $s(0,y)=0$. This distinction determines the comparison map.
Let~$0<\beta<\alpha\leq1/2$, $z'=e^{2\pi\I\beta}$. Set
\begin{equation*}
 r=\frac{\tan(\pi\beta)}{\tan(\pi\alpha)}\quad\text{if } \alpha<1/2,
 \qquad r=0\quad\text{if } \alpha=1/2.
\end{equation*}
Then~$s+rd\in X_{z'}$ whenever~$s+d\in X_z$ by~\eqref{tracerel}. At~$\alpha=1/2$ this uses~$s(0,y)=0$.
 Between interior phases this is a bounded isomorphism with inverse given by the reciprocal ratio. At the pairing phase we only use the forward map.

\paragraph{Transfer of magnetic fluxes.}
The Euler argument resumes in the next subsection. Here we check that the same comparison works for magnetic fluxes, for which one must also match the traces of a primitive. We claim
\begin{equation}\label{transfer}
 s+d\in\mathcal R_z\quad\Longrightarrow\quad s+rd\in\mathcal R_{z'} .
\end{equation}
By Lemma~\ref{lem:graphdensity} and boundedness of reflection on the cell it suffices to start with~$s+d=D\chi$ for a smooth twisted~$\chi$ compactly supported in height. Decompose~$\chi=\chi_s+\chi_d$ by horizontal symmetry. Reflection reverses~$D$, so that~$v=\chi_d+r\chi_s$ gives~$Dv=s+rd$. The flux already has multiplier~$z'$.

To correct the primitive, put
\begin{equation*}
 E(y)=v(2\pi,y)-z'v(0,y),\qquad C(y)=-E(y)/(1-z').
\end{equation*}
Let~$C_\rho$ agree with~$C$ for~$|y|\geq2\rho$ and equal~$C(0)$ for~$|y|\leq\rho$, interpolating by a fixed smooth cutoff of~$y/\rho$. Define on the cell
\begin{equation*}
 V_\rho=
 \begin{cases}
 C_\rho\big(\operatorname{sgn}(y)\operatorname{arcosh}(H_\eps-\eps)\big),
       & H_\eps>1+\eps,\\
 C(0), & H_\eps\leq1+\eps .
 \end{cases}
\end{equation*}
It is smooth across the separatrix, compactly supported in height and invariant under~$D$. The side mismatch of~$v+V_\rho$ is~$E_\rho=E+(1-z')C_\rho$, supported in~$|y|\leq2\rho$. Its derivatives of orders~$j=0,1,2$ are~$O(\rho^{1-j})$ for each fixed initial test and pair of phases.

Take~$\theta$ equal to one near zero and zero beyond one, smooth on the half-line. Subtract~$W_\rho=\theta((2\pi-x)/\rho)E_\rho(y)$ from~$v+V_\rho$. The new primitive matches at the sides. Moreover~$DW_\rho$ has zero side traces since~$h=0$ there and~$\theta'(0)=0$.

On its support the velocity field is~$O(\rho)$ and its first derivative is bounded. Thus~$|DW_\rho|\leq C\rho$, $|\nabla DW_\rho|\leq C$ on a set of area~$O(\rho^2)$. The corrected primitive belongs to~$\D_{z'}$ and its flux converges in~$H^1$ to~$s+rd$. This proves~\eqref{transfer}.

For interior phases the same construction works in the reverse direction with the reciprocal ratio. Thus these maps identify the magnetic range closures on the open half-interval.

\subsection{Positivity on the antisymmetric part}

We first prove that if $f\in X_z$ and $\mathcal L_\eps f=0$, then
\begin{equation}\label{oddhalf}
 \ell_\eps[d]\geq0,\qquad
 \ell_\eps[d]=0\ \Longrightarrow\ d\in\operatorname{span}\{h_*\}.
\end{equation}
Indeed $f(2\pi,y)=zf(0,y)$ gives
$\mathcal L_\eps d=(1-z)\mathcal L_\eps f/2=0$.
\paragraph{The half-cell with free sides.}
Restrict to $0<x<\pi$, so $d(\pi,y)=0$. First allow both side traces to be free and take the space of finite gradient and finite weighted $L^2(a_\eps)$ norm. Denote the half-cell form by $\ell^+$. Even reflection gives~\eqref{periodicineq}. Thus $\ell^+$ has index one, with the constant as a negative direction. Its kernel is spanned by the restrictions of the spherical coordinates $X_1,X_3$ in the parametrization following~\eqref{periodicineq}. Indeed a kernel vector pairs to zero with the constant and realizes equality in spherical Poincar\'e. Precisely those two coordinates are even under reflection and both solve the Neumann problem.

\paragraph{Imposing the cancellation.}
The restriction of $h_*$ is isotropic for $\ell^+$ and pairs nontrivially with the constant. Green's formula gives
\[
 \ell^+(h_*,d)=-\overline{\mathcal L_\eps d}=0,
\]
since the outward derivative at $0$ is $-b_\eps$ and $d$ vanishes at $\pi$. By~\eqref{iso:index} the form on the $\ell^+$-orthogonal space of $h_*$ is nonnegative, with kernel $\operatorname{span}\{h_*,X_1,X_3\}$. At $x=\pi$, $X_1$ is even in $y$ and nonzero at zero, whereas $X_3$ is odd and nonzero away from zero. Thus only $h_*$ survives the zero trace at $\pi$. Doubling the half-cell integral proves~\eqref{oddhalf}.

\paragraph{Strictness for an interior neutral phase.}
Suppose now that~$0<\alpha<1/2$ and~$0\ne f\in\ker q_z$. Then~$\mathcal L_\eps f=0$ by~\eqref{cancel}. We show that~$\ell_\eps[d]>0$. The key is that
\begin{equation}\label{passell}
 (-\Delta-a_\eps)f=0\qquad\text{on } H_\eps>1+\eps
\end{equation}
on the lift, including across the sides. This follows from~$Tf=a_\eps(I-P_z)f$ since the passing averages vanish.

If equality held in~\eqref{oddhalf}, then~$d=c h_*$ and~\eqref{tracerel} would give~$s(0,y)=0$. By interior elliptic regularity in~\eqref{passell} the derivative traces of~$f$ match at the sides away from the saddle. Hence for~$y\ne0$,
\begin{equation*}
 s_x(0,y)=c\frac{1-z}{1+z} b_\eps(y).
\end{equation*}
On the upper passing region~$H_\eps>1+\eps$, $y>0$, the function~$s$ solves~$(-\Delta-a_\eps)s=0$. Its Cauchy data at the side agree with those of~$c(1-z)h_* /(1+z)$. Uniqueness from an open set, after extension of the difference by zero through the side, gives equality throughout this connected region. Reflection preserves the upper passing region. Since $s$ is symmetric and $h_*$ antisymmetric, the equality forces $c=0$. The same uniqueness argument below gives~$s=0$ on all passing trajectories.

Thus~$f=s$ is periodic in trace and supported on the trapped set. The indicator of the trapped set, extended by the multiplier, is an invariant in~$L^2_z$. Since~$f-P_z f$ is supported there, it pairs to zero with the constant in the weighted cell integral. Thus~$f-P_z f$ is orthogonal in~$L^2(a_\eps)$ to constants and to~$P_zf$, and we have
\begin{equation*}
 \int a_\eps|f-P_zf|^2\leq\int a_\eps|f-c_f|^2
 \leq\int|\nabla f|^2 .
\end{equation*}
Equality would make~$f$ a constant plus a first spherical harmonic, which cannot vanish on an open set unless zero. This contradicts~$q_z[f]=0$.

\subsection{Monotonicity and transverse Euler crossings}\label{sec:Msecond}

\begin{proof}[Proof of Theorem~\ref{thm:second}]
We prove one implication. If the nonpositive dimension at $\alpha$ is two, then the \emph{negative} index at every $0<\beta<\alpha$ is two.

Choose $f=s+d$ independent of $h_*$ with $\mathcal L_\eps f=0$ and $q_z[f]\le0$ by Lemma~\ref{lem:cancel}. Both parts separately satisfy the cancellation. For the multiplier $z'$ at $\beta$ the transferred vector $f'=s+rd$ therefore still satisfies it, and~\eqref{horizontalparts} gives
\begin{equation*}
 q_{z'}[s+rd]=q_z[f]-(1-r^2)\ell_\eps[d]\leq0 .
\end{equation*}
Here $0\le r<1$, including $r=0$ when $\alpha=1/2$. If $q_{z'}[f']<0$, the index formula at the start of this section gives the second negative direction.

If $q_{z'}[f']=0$, then $\ell_\eps[d]=0$, hence $d\in\C h_*$ and $s\ne0$. Suppose the index at $\beta$ were one. The form would then be nonnegative on the cancellation space. Its null vector $f'$ would belong to the restricted kernel $\C h_*+\ker q_{z'}$. Subtracting a multiple of $h_*$ would give a nonzero kernel vector still having antisymmetric part in $\C h_*$. This contradicts strictness at the interior phase $\beta$. This proves the implication also in the equality case.

This implication and~\eqref{dimension} give monotonicity. Two distinct neutral phases are impossible, since the smaller would already have two strictly negative directions. At a neutral phase the count is one. All larger phases then have count one, and every smaller phase has count two. The energy forms vary continuously up to~$\alpha=1/2$ by identifying the fibers using the multiplier~$e^{\I(\beta-\alpha)x}$ and the common cell projection.

\paragraph{The slope at a crossing.}
In the interior, identify the form spaces near~$\alpha$ by the invertible transfer~$s+d\mapsto s+\tan(\pi\beta)d/\tan(\pi\alpha)$. On this fixed space the pulled-back form is
\begin{equation*}
 q_z[f]+\left(\frac{\tan^2(\pi\beta)}{\tan^2(\pi\alpha)}-1\right)\ell_\eps[d].
\end{equation*}
The pulled-back energy metric has the same formula with the two forms replaced by the Dirichlet energies of~$f$ and~$d$. Both depend analytically on~$\beta$. Consequently any interior change in count requires a kernel. Differentiating the simple isolated eigenvalue at zero, with a unit energy kernel vector~$s+d$, gives
\begin{equation*}
 \frac{2\pi}{\sin(\pi\alpha)\cos(\pi\alpha)}\ell_\eps[d]>0 .
\end{equation*}
Indeed derivatives of the vector pair to zero with the kernel and the derivative of the metric is multiplied by the zero eigenvalue. The simple eigenbranch follows by the Riesz projection, or by solving on the orthogonal complement and using the implicit function theorem.
This derivative concerns the energy eigenvalue. It gives no derivative formula for a growth exponent at the spectral threshold.
\end{proof}

\subsection{A criterion on the sphere}

We turn to the magnetic count. Under the trace condition the antisymmetric part already has the required sign by~\eqref{oddhalf}. The symmetric part is periodic in trace. Its zero average on each trapped circle allows us to impose a linear condition that removes the one negative direction on the sphere.
Use the coordinates~$X=(X_1,X_2,X_3)$ following~\eqref{periodicineq}, let~$\sigma$ denote round area divided by~$4\pi$, and write
\begin{equation*}
 Q[v]=\int_{\mathbb S^2}(|\nabla_S v|^2-2|v|^2)\dd\sigma .
\end{equation*}
For periodic functions of finite energy and finite weighted mass, $\ell_\eps=4\pi Q$. The constants give the unique negative eigenspace of $Q$.

We seek a real signed measure $\nu$ obtained by pushing forward $\rho\,\dd x\dd y$, where $\rho\in L^{3/2}$ is a function of $H_\eps$ supported, up to null sets, on the trapped region $T_\eps=\{H_\eps<1+\eps\}$. We require
\begin{equation}\label{sphcrit}
 \int X\dd\nu=0,\qquad
 \langle\nu,(-\Delta_S-2)^{-1}\nu\rangle<0 .
\end{equation}
Here and below $L_S=-\Delta_S-2$ is inverted weakly. Write $\mathcal Y_1=\operatorname{span}\{X_1,X_2,X_3\}$ and take orthogonality in $L^2(\sigma)$. The spherical harmonic expansion gives the bounded inverse
\[
 L_S^{-1}:\{\ell\in H^{-1}(\mathbb S^2):\ell|_{\mathcal Y_1}=0\}
 \longrightarrow H^1(\mathbb S^2)\cap\mathcal Y_1^\perp .
\]
Indeed on degrees other than one the multiplier $1/(\mu-2)$ is bounded by $C/(1+\mu)$ in modulus, with $\mu$ the eigenvalue of $-\Delta_S$. In particular the inverse acts by $-1/2$ on constants and by a positive multiplier at most $1/4$ on degrees at least two. The brackets in~\eqref{sphcrit} denote duality with the area normalization $\sigma$.

For fixed $\eps$ the trapped set lies in a bounded strip where the conformal factor is smooth and bounded above and below by positive constants. For physical density $\rho$ we therefore have
\[
 \left|\int v\dd\nu\right|\leq
 C_\eps\|\rho\|_{L^{3/2}(T_\eps)}\|v\|_{L^3(\mathbb S^2)}
 \leq C_\eps'\|\rho\|_{L^{3/2}(T_\eps)}\|v\|_{H^1(\mathbb S^2)}.
\]
Thus $\nu\in H^{-1}$ even when its density is outside $L^2$. A measure satisfying~\eqref{sphcrit} gives
\begin{equation}\label{posmeasure}
 \int v\dd\nu=0\quad\Longrightarrow\quad Q[v]\geq0,
 \quad\text{with equality only for first harmonics}.
\end{equation}
Indeed $u=L_S^{-1}\nu$ satisfies $Q(u,v)=\int\bar v\dd\nu$ and $Q[u]<0$. Splitting off its line leaves a nonnegative form whose kernel is the original kernel, since the index is one. The same argument applies to complex functions.

\begin{proof}[Proof of Theorem~\ref{thm:Msecond} assuming~\eqref{sphcrit}]
Take~$f\in Z_z$ with~$\mathcal L_\eps f=0$ and use the decomposition~$f=s+d$ of Section~\ref{sec:order}. The symmetric part~$s$ has periodic side traces, satisfies~$\mathcal L_\eps s=0$, and has zero average on almost every trapped orbit. Thus~$\int s\dd\nu=0$. Indeed the cell projection $\Ptr$ fixes bounded truncations of $\rho$, and $\Ptr s=0$. Pass to the limit by H\"older on the bounded trapped region, where~$s\in L^3$.

By~\eqref{posmeasure}, $\ell_\eps[s]\geq0$. Equality would give a combination of~$X_1,X_3$ by symmetry. At the two ends~$X_1\to\eps$ and~$X_3\to\pm\sqrt{1-\eps^2}$. Membership in the physical~$L^2$ forces both coefficients to vanish. Now~\eqref{oddhalf} gives
\begin{equation}\label{strictcodim}
 \ell_\eps[f]\geq0\quad(f\in Z_z,\ \mathcal L_\eps f=0),
 \qquad \ell_\eps[f]=0\ \Longrightarrow\ f\in\C h_* .
\end{equation}
By the reduction at the start of the section,~\eqref{strictcodim} gives index one and trivial kernel on $Z_z$ and on $\mathcal R_z$. Indeed $h_*$ belongs to both and pairs nontrivially already on $\mathcal R_z$. Proposition~\ref{prop:mag} now gives the assertion about modes.
\end{proof}

\subsection{Trapped area at moderate and large amplitude}

Write $e=\eps$. We construct $\nu$ in two ranges. When $9/40\le e<1$ there is enough trapped area to use an $L^2(\sigma)$ density. For smaller $e$ we will compare a singular density with arclength on the equator.

\paragraph{Projecting off the first harmonics.}
Let $M=\sigma(T_\eps)$ and let $U$ be the conditional average of $X_1$ at fixed $H_\eps$ on the trapped set with respect to $\sigma$. Put
\begin{equation*}
 N=\int_{T_\eps}X_1\dd\sigma,\qquad
 V=\int_{T_\eps}(U-N/M)^2\dd\sigma .
\end{equation*}
To retain invariance while imposing the $X_1$ moment, subtract the projection of the constant one onto $U$ on the trapped set. Thus
\[
 F={\bf1}_{T_\eps}\left(1-\frac{N U}{V+N^2/M}\right),\qquad \dd\nu=F\dd\sigma .
\]
The variance estimate below gives $V>0$. Conditional expectation gives $\int F X_1\dd\sigma=\int F U\dd\sigma=0$, and the other moments vanish by reflection. Orthogonality of the projection gives
\begin{equation}\label{baryproj}
 m=\int F\dd\sigma=\int F^2\dd\sigma
     =\frac{MV}{V+N^2/M}.
\end{equation}
If~$m>1/3$, the constant and the harmonics of degrees at least two give
\begin{equation*}
 \langle F,L_S^{-1}F\rangle
 \leq-\tfrac12m^2+\tfrac14(m-m^2)<0.
\end{equation*}
The physical density is also invariant since~$\dd\sigma=(1-e^2)\dd x\dd y/(4\pi H_\eps^2)$.
It remains to prove $m>1/3$, equivalently $(3M-1)V/M>N^2/M^2$. We estimate the right side first.

\begin{figure}[htbp]
\centering
\begin{tikzpicture}[scale=1.86,>=stealth,font=\small]
\foreach \e/\x in {.06/0,.36/3.25}{
\begin{scope}[shift={(\x,0)}]
\begin{scope}
\clip (0,0) circle (1);
\fill[sea!18] (-1,1.75)--(-1,-1.75)-- plot[domain=-1:1,variable=\u,samples=91] (\u,{-sqrt(max(0,((1-\e*\u)^2-(1-\e)^2)/(1-\e*\e)))}) -- plot[domain=1:-1,variable=\u,samples=91] (\u,{sqrt(max(0,((1-\e*\u)^2-(1-\e)^2)/(1-\e*\e)))}) --cycle;
\foreach \s in {-1,1}{\draw[thick,sea] plot[domain=0:1,variable=\t,samples=65] ({1-2*(1-\e)*\t*\t},{\s*sqrt(max(0,((1-\e*(1-2*(1-\e)*\t*\t))^2-(1-\e)^2)/(1-\e*\e)))});}
\draw[densely dashed,ochre,thick] ({2*\e-1},-1)--({2*\e-1},1);
\end{scope}
\draw[darkslate] (0,0) circle (1);
\draw[->,darkslate] (-1.09,0)--(1.16,0) node[right] {$X_1$};
\draw[->,darkslate] (0,-1.06)--(0,1.14) node[above] {$X_3$};
\node[below] at (0,-1.09) {$\eps=\e$};
\fill[ochre] (1,0) circle (.95pt);
\end{scope}}
\end{tikzpicture}
\caption{Projection of the trapped set onto the $(X_1,X_3)$ disk. The two sheets have the same trapped region (shaded). To the left of~$X_1=2\eps-1$ (dashed), the full latitude circle at fixed~$X_1$ is trapped up to boundary points. At small amplitude the measure used in the proof lies near~$X_3=0$.}
\label{fig:sphere}
\end{figure}
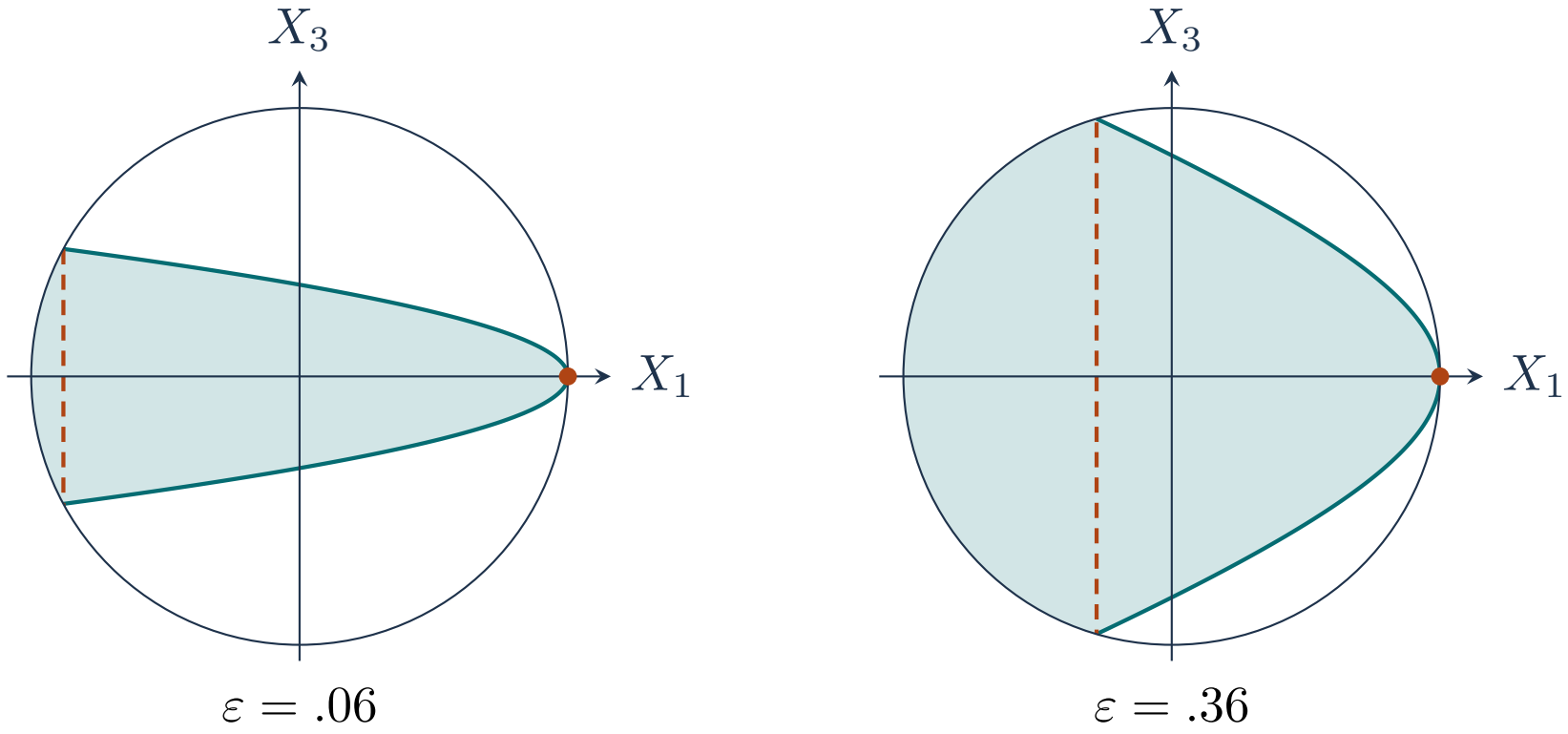

\paragraph{The area and the first moment.}
To compute~$M,N$ (Figure~\ref{fig:sphere}), note that~$(1-e^2)^2/H_\eps^2=(1-eX_1)^2-(1-e^2)X_3^2$. On the circle~$X_1=u$, the trapped fraction is one for~$u\leq 2e-1$ and for $2e-1<u<1$ equals
\begin{equation*}
 L(u)=\frac2\pi\arcsin\sqrt{\frac{e(2-e(1+u))}{(1-e^2)(1+u)}} .
\end{equation*}
In the latter range, with~$a=1+u$,
\begin{equation*}
 -L'(u)=\frac{2}{\pi a\sqrt{(2/e-a)(a-2e)}} .
\end{equation*}
Extend $L$ by one on the first interval. The latitude $X_1=1$ consists only of the saddle, which is excluded from $T_\eps$. In the integral set $L(1)=L(1^-)$, leaving the integral unchanged.

Integrate~$L/2$ and~$uL/2$ by parts with primitives~$(1+u)/2$ and~$(u^2-1)/4$. The substitution~$a=2e+2(1/e-e)\sin^2 v$ has upper limit~$\theta=\arctan\sqrt e$. Including the boundary term~$L(1)=2\theta/\pi$ in the first integral gives
\begin{equation}\label{areamom}
 M=\frac{4\theta}{\pi},\qquad
 N=\frac{1-e}{\pi}\left(\frac{1-e}{e}\theta-\frac1{\sqrt e}\right).
\end{equation}
Since~$\theta/\sqrt e=\int_0^1(1+et^2)^{-1}\dd t\geq(1+e/3)^{-1}$ by Jensen, $|N|/M\leq(1-e)/3$.

\paragraph{How the conditional mean varies between circles.}
For the variance use polar coordinates on the trapped set,
\begin{equation*}
 \sin((x-\pi)/2)=R\cos\phi,\qquad
 \sinh(y/2)=\sqrt e\,R\sin\phi,\qquad
 q=\frac{2R^2-1+e}{1+e(2R^2-1)}.
\end{equation*}
Here $H_\eps=1+e(2R^2-1)$, so $q$ increases from $-1$ to $1$ as $R$ increases from zero to one. Conditioning on $q$ is the same as conditioning on $H_\eps$. Differentiation gives
\begin{align*}
 X_1&=q-(1-e)(1+q)\sin^2\phi,\\
 \dd\sigma&=\sqrt e\,J\frac{\dd q}{2}\frac{\dd\phi}{2\pi},\qquad
 J=\big[(1-R^2\cos^2\phi)(1+eR^2\sin^2\phi)\big]^{-1/2}.
\end{align*}
The angular mean of $J$ is at least one by Jensen, since the mean of the product in brackets is $1-(1-e)R^2/2-eR^4/8\le1$. Thus the $q$ marginal dominates $\sqrt e\,\lambda_0$, where $\lambda_0$ is uniform probability on $(-1,1)$.

Let $A$ be the $J$-weighted angular mean of $u=\sin^2\phi$. Differentiating the quotient defining $A$ gives the covariance of $u$ with
\[
 \partial_{R^2}\log J=
 \frac{1-u}{2(1-R^2(1-u))}-\frac{eu}{2(1+eR^2u)} .
\]
This function decreases in $u$, so the covariance is nonpositive by integrating the product of differences against two copies of the same probability measure. Consequently $A$ decreases from $1/2$, and
\[
 U(q)=q-(1-e)(1+q)A,\qquad U'(q)\ge 1-(1-e)/2=(1+e)/2 .
\]
Using the lower bound on the marginal before minimizing over constants now yields
\begin{align*}
 V&\geq \sqrt e\,\min_{b\in\R}\int (U(q)-b)^2\dd\lambda_0(q)\\
  &=\frac{\sqrt e}{2}\iint |U(q)-U(q')|^2\dd\lambda_0(q)\dd\lambda_0(q')\\
  &\geq\sqrt e\,\frac{(1+e)^2}{4}\operatorname{Var}_{\lambda_0}(q)
   =\sqrt e\,\frac{(1+e)^2}{12}.
\end{align*}
As~$M\leq4\sqrt e/\pi$, it follows that
\begin{equation*}
 (3M-1)\frac{V}{M}\geq
 \left(\frac{12\sqrt e}{1+e/3}-\pi\right)\frac{(1+e)^2}{48}
 >\frac{(1-e)^2}{9}\geq\frac{N^2}{M^2}.
\end{equation*}
For the strict inequality the left side increases and the right side decreases. At~$9/40$ use~$\sqrt{9/40}>4743/10000$ and~$\pi<22/7$. This is precisely the condition~$m>1/3$ in~\eqref{baryproj}.

\subsection{A measure near the equator}

For~$0<e\leq9/40$, the area of the trapped set can be arbitrarily small. We use a measure which approaches uniform arclength on the equator~$X_3=0$. The inverse quadratic form vanishes on that arclength. We spread the mass in latitude while keeping all three first moments zero. The cross term with arclength is negative, and the main estimate below controls the cost of the displacement.

\paragraph{An invariant density.}
We use new variables in this construction. The parameter $A$ will correct the $X_1$ moment.
Let~$x,\theta$ be independent uniform variables on~$[0,2\pi]$ and~$[0,\pi/2]$. Use~$\mathbb E$ for expectation and put
\begin{align*}
 c&=\cos x,\qquad d=2\sin(x/2),\qquad t=\sin\theta,\qquad Y=d\,t,\qquad \zeta=Y^2/4,\\
 r&=c+Y^2/2,\qquad \rho=2r-1,\qquad \mathfrak m=(1+e\zeta)^{-1/2},\qquad W=\mathfrak m(1-e A \rho).
\end{align*}
Take~$y=\pm2\operatorname{arsinh}(\sqrt e\,Y/2)$ with equal probabilities. Thus~$H_\eps=1+er$, $X_1=u=e+(1-e^2)c/(1+er)$. Weight this distribution by~$W$, without renormalizing, to obtain~$\nu$. On either half of the trapped set its density with respect to physical area is
\begin{equation*}
 \frac{1-eA\rho}{2\pi^2\sqrt e\sqrt{2(1-r)}} ,
\end{equation*}
since~$|\partial_\theta y|=\sqrt e\,\mathfrak m d\cos\theta$.

For each fixed $e$, the integral of the $3/2$ power of the absolute density is at most
\[
 C_e\int(d\cos\theta)^{-1/2}\dd x\dd\theta<\infty .
\] Near a regular separatrix arc the density is comparable to $(1-r)^{-1/2}$ for the choices of $A$ below. Its square is not integrable there. 

Write $Z$ for the mass and $M$ for its horizontal density relative to $\dd x/(2\pi)$. We compare $M$ with the corresponding density $\lambda$ of uniform equatorial probability. The tail integral $J$ will bound the cost of moving mass vertically. Define
\begin{align*}
 Z&=\mathbb E W,\qquad M(x)=\mathbb E_\theta W,\qquad
 \lambda(x)=\frac{\sqrt{1-e^2}}{1+ec},\\
 J(x,t)&=\frac2\pi\int_{\arcsin t}^{\pi/2}W(x,\theta')\dd\theta',
 \qquad V=\mathbb E_x\left[d\int_0^1 J(x,t)^2\dd t\right].
\end{align*}

\begin{lemma}\label{lem:equator}
There is an~$A\in[3/2,5/3]$ with~$\mathbb E(Wu)=0$. Throughout this interval of choices,
\begin{equation}\label{eqbounds}
 Z\geq .97,\quad \int |X_3|\dd\nu\geq .69\sqrt e,\quad
 V\leq .61,\quad \|M-Z\lambda\|_{L^2(dx/(2\pi))}\leq .45e .
\end{equation}
\end{lemma}

Appendix~\ref{app:equator} proves these elementary bounds. Fix $A$ as in the lemma. The other two first moments vanish by reflection.

\paragraph{The reference measure.}
Let $\nu_0$ be uniform probability on the equator. Its pullback to $y=0$ is $\lambda(x)\dd x/(2\pi)$ by conformality. With the normalization of~\eqref{sphcrit} we have
\begin{equation}\label{eqinverse}
 L_S|X_3|=-\nu_0.
\end{equation}
This is an identity in $H^{-1}(\mathbb S^2)$, since restriction to the equator is bounded from $H^1$ to $L^2$ there. The function $|X_3|$ lies in $H^1\cap\mathcal Y_1^\perp$. Its normal derivative has jump two, and the equator has length~$2\pi$ while area is normalized by~$4\pi$.
Thus $L_S^{-1}\nu_0=-|X_3|$ and $\langle\nu_0,L_S^{-1}\nu_0\rangle=0$.

\paragraph{The cost of moving the mass.}
Put $\delta=\nu-Z\nu_0$. This difference annihilates constants and first harmonics. We bound its $\dot H^{-1}$ norm, the dual of the gradient norm modulo constants with area $\sigma$. For a smooth test $v$ we may take its even part in $y$ by reflection. Subtracting $v(x,0)$ on each vertical segment and integrating the difference gives
\begin{equation*}
 \delta(v)=\mathbb E_x\big[(M-Z\lambda)v(x,0)\big]
 +\mathbb E_x\int_0^{2\operatorname{arsinh}(\sqrt e\,d/2)}
 J\left(x,\frac{2\sinh(y/2)}{\sqrt e\,d}\right)v_y(x,y)\dd y .
\end{equation*}
For even $v$ the normalized spherical Dirichlet integral is $E_v=\mathbb E_x\int_0^\infty|\nabla v|^2\dd y$. The two terms above are controlled separately. Completing the square in each horizontal frequency gives $\sum_{k\ne0}|k||\widehat v_k(0)|^2\le E_v$. Since $M-Z\lambda$ has mean zero, the trace term has modulus at most $.45e\sqrt{E_v}$. For the vertical term use $\dd y=\sqrt e\,d\,\mathfrak m\,\dd t$ and $\mathfrak m\le1$. The squared norm of its coefficient is
\[
 \sqrt e\,\mathbb E_x\left[d\int_0^1 J(x,t)^2\mathfrak m\,\dd t\right]\le \sqrt e\,V .
\]
Cauchy--Schwarz and density now give
\begin{equation*}
 \|\delta\|_{\dot H^{-1}}\leq .45e+e^{1/4}\sqrt V .
\end{equation*}
On degrees at least two the eigenvalues $\mu$ of $-\Delta_S$ satisfy $\mu/(\mu-2)\le3/2$. Thus the cost $\langle\delta,L_S^{-1}\delta\rangle$ is at most $\tfrac32\|\delta\|_{\dot H^{-1}}^2$. The cross term is explicit by~\eqref{eqinverse}. Expanding at $Z\nu_0$ yields
\begin{align*}
 \langle\nu,L_S^{-1}\nu\rangle
 &\leq -2Z\int|X_3|\dd\nu+\tfrac32\|\delta\|_{\dot H^{-1}}^2\\
 &\leq\sqrt e\left[-2(.97)(.69)+\tfrac32(.782+.45\cdot .328)^2\right]<0.
\end{align*}
Here $\sqrt{.61}<.782$ and $e^{3/4}<.328$. This proves~\eqref{sphcrit} in the remaining amplitude range and completes the proof of Theorem~\ref{thm:Msecond}.

\subsection{The phase interval of the second mode}

We return to Euler and express the endpoint of the two-mode interval as a variational problem on one cell. The variational threshold determines the count at every interior phase. Pairing requires a separate test on even covers.
Using the cell projection $\Ptr$ from Section~\ref{sec:second}, define the form on the cell without side identification by
\begin{equation}\label{qtr}
 q_{\rm tr}[s]=\int|\nabla s|^2-\int a_\eps|(I-P_{\rm tr})s|^2 .
\end{equation}
Although a symmetric test has equal side values, this form omits passing averages. It therefore differs from the Euler form at the original period.

Consider $H^1$ pairs $(s,\widetilde d)$ on the cut cell, both even in $y$, respectively symmetric and antisymmetric about $x=\pi$, satisfying
\[
 \mathcal L_\eps s=0,\qquad \widetilde d(0,y)=s(0,y),\qquad q_{\rm tr}[s]<0 .
\]
The cost $\ell_\eps[\widetilde d]$ is nonnegative by the half-cell argument of~\eqref{oddhalf}. Define
\begin{equation}\label{phaseedge}
 \Theta(\eps)=\frac{1}{\pi}\arctan
  \sqrt{\sup_{(s,\widetilde d)}\frac{-q_{\rm tr}[s]}{\ell_\eps[\widetilde d]}}\in[0,1/2].
\end{equation}
Use zero for the empty supremum and infinity for a quotient with zero denominator. Put $\pair(\eps)=1$ if there is such a pair with $\widetilde d=0$, and $\pair(\eps)=0$ otherwise.

\begin{corollary}\label{cor:edge}
The function $\Theta$ is continuous on $(0,1)$. For $0<\xi<1/2$ there are two growing modes exactly for $\xi<\Theta$. At $\xi=1/2$ there are $1+\pair$ growing modes. The energy kernel at pairing is nontrivial exactly when $\Theta=1/2$ and $\pair=0$. Consequently on the $m$-fold cover the real dimension spanned by growing Euler modes is
\begin{equation}\label{covercount}
 m-1+2\max\{0,\lceil m\Theta\rceil-1\}
       +{\bf1}_{\{m\ {\rm even}\}}\pair .
\end{equation}
\end{corollary}

\begin{proof}
By the index formula at the start of the section the second direction exists exactly when $q_z[f]<0$ for some $f\in X_z\cap\ker\mathcal L_\eps$. One can take $f$ vertically even. Indeed the odd part has zero weighted trace by parity and nonnegative energy by Lemma~\ref{lem:ground}. Removing it preserves the cancellation and strict negativity.

Take $\alpha=\xi$ by conjugation. In the interior,~\eqref{tracerel} writes the constrained test uniquely as $f=s-\I\tan(\pi\xi)\widetilde d$ with $\widetilde d=d/(-\I\tan(\pi\xi))$, where $d$ is the actual antisymmetric part. Now $s$ and $\widetilde d$ have equal left traces. Indeed $f(0)=(1-\I\tan(\pi\xi))s(0)$, so the constraint is exactly $\mathcal L_\eps s=0$. Formula~\eqref{horizontalparts} gives
\[
 q_z[f]=q_{\rm tr}[s]+\tan^2(\pi\xi)\,\ell_\eps[\widetilde d].
\]
Strict negativity is equivalent to $\xi<\Theta$, since the ratio must strictly exceed $\tan^2(\pi\xi)$. Equality with a finite supremum cannot suffice.

At pairing, $s$ has zero side trace and the antisymmetric part has nonnegative cost under the constraint. It may be discarded. This proves the endpoint test. If the denominator in~\eqref{phaseedge} vanishes, equality in~\eqref{oddhalf} gives $\widetilde d\in\C h_*$. Thus both left traces vanish and one can take $\widetilde d=0$. 

If $\pair=1$, a negative plane persists for nearby phases. Hence $\Theta=1/2$, and~\eqref{dimension} leaves no kernel at pairing. If $\pair=0$ and $\Theta=1/2$, the index drops from two to one at pairing. An invertible form would have locally constant index by norm continuity in the periodic gauge. Thus a kernel is present, necessarily of dimension one. Conversely a kernel at pairing forces two growing modes at every smaller phase by Theorem~\ref{thm:second}, hence $\Theta=1/2$ and $\pair=0$.

For each interior $\xi$ the norm continuity in $\eps$ proved at the end of the Euler transition argument in Section~\ref{sec:counts} applies. Thus at each $\xi<\Theta$ two strictly negative directions persist, and at each $\Theta<\xi<1/2$ index one persists since there is no kernel by Theorem~\ref{thm:second}. Bracketing by these interior phases proves continuity, with one-sided bounds at zero and $1/2$.

Finally the original period contributes no growth. Each conjugate pair $j/m,1-j/m$ with $0<j<m/2$ contributes two extra real dimensions precisely when $j<m\Theta$. The unpaired phase for even $m$ contributes one extra dimension exactly when $\pair=1$. This gives~\eqref{covercount}.
\end{proof}

In particular the fraction of nontrivial characters carrying a second growing mode tends to $2\Theta(\eps)$ as $m\to\infty$. For example the three-cell cover has four real growing directions if $\Theta>1/3$ and two otherwise. Equality at a neutral character never adds to the count.

\subsection{The zero-width endpoint}\label{sec:trace}
\paragraph{The range of shear transport.}
For $\eps=0$ we have $D=\tanh y\,\partial_x$. Although $D$ has trivial $L^2_z$ kernel for $z\ne1$, its range in the energy space satisfies
\[
 \mathcal R_z=\{f\in X_z:f(\cdot,0)=0\}.
\]
Indeed $(D\chi)_k=\I k\tanh y\,\chi_k$ with $\chi_k\in H^1(\R)$. Thus every such flux has zero trace, and this persists under energy convergence by~\eqref{gap}. Conversely, finite Fourier sums with smooth compactly supported coefficients away from zero are dense in the zero-trace space by half-line approximation. Division by $\I k\tanh y$ gives a preimage for each sum.

On either half-line $|\tanh y|$ is a positive solution of $-p''-2\sech^2 y\,p=0$. The ground state identity followed by density gives
\[
 \ell_0[f]\ge\|f_x\|_2^2\qquad(f\in\mathcal R_z).
\]
This excludes growing magnetic modes by~\eqref{weakMHD} and completes the proof of Theorem~\ref{thm:counts}.

\paragraph{The double period in LLZ.}
The statement of~\cite[Theorem~1.5(1)]{LLZ} includes $\eps=0$. The problem at that endpoint occurs in the range assertion following~\cite[(7.7)]{LLZ}. The primitive and flux spaces in~\cite[(3.7), (7.6)]{LLZ} use a weighted midline mean and a weighted area mean, respectively. Both weights are $2\pi$-periodic, so both conditions hold automatically in the antiperiodic character. The projection $\chi\mapsto(\chi(x,y)-\chi(x+2\pi,y))/2$ is bounded in gradient norm and commutes with $D$.

At the shear the test in~\cite[(3.40)]{LLZ} is $\cos(x/2)\sech^{1/2}y$. Its midline trace $\cos(x/2)$ excludes it even from the closure of the double-periodic range. In fact every nonzero frequency $k\in\tfrac12\Z$ of a flux in that closure has zero trace by the same argument. The horizontal mean of a transported flux vanishes. In the closure its derivative is still zero, and the area normalization excludes an additive constant. Hence summing the half-line inequality gives restricted index zero in~\cite[(7.7)]{LLZ}.

At positive amplitude the test in~\cite[(3.40)]{LLZ} is the real part of the angular vector in Section~\ref{sec:localindex} at $\alpha=1/2$. For $\eps\cosh y>1$ its traces at $x=\pi$ are $\sqrt{\xi_\eps(\pi,y)}$ and $-\sqrt{\xi_\eps(\pi,y)}$, so it fails local $H^1$ regularity. The cut in Proposition~\ref{prop:access} independently proves the instability of~\cite[Theorem~1.5(1)]{LLZ} for $0<\eps<1$. Theorem~\ref{thm:Msecond} gives uniqueness at pairing and at every other nontrivial character. This comparison concerns the double-periodic instability argument and leaves the co-periodic claims of~\cite[Theorems~1.5(2) and 1.6]{LLZ} separate.

\paragraph{Bounded evolution at the shear.}
We can also exclude unbounded amplification in time on each fixed $m$-cell cover. The horizontal means of the fields are stationary. On the mean-free subspace use the gradient norm and let $Z$ denote the fluxes with zero midline trace. The frequency gap $1/m$ and the half-line inequality give
\[
 \|\nabla g\|_2^2\le\ell_0[g]+2\|g\|_2^2\le (1+2m^2)\ell_0[g]\qquad(g\in Z).
\]
By coercivity, decompose the initial flux as $f=g+F$ with $g\in Z$ and $\ell_0(F,Z)=0$. The decomposition is bounded in the gradient norm for fixed $m$. Since $D\eta\in Z$ for smooth compactly supported tests, $D(T-a_0)F=0$ weakly. Thus $(F,0)$ is stationary.

For finite horizontal Fourier sums the evolution
\[
 \dot g=D\psi,\qquad T\dot\psi=D(T-a_0)g
\]
has a bounded generator on the corresponding energy space. Indeed on each nonzero frequency $D$ acts by a smooth bounded multiplier with bounded derivative on $H^1$ and by duality on $H^{-1}$. The first equation preserves the zero trace. Skew symmetry gives conservation of $\ell_0[g]+\|\nabla\psi\|_2^2$. The preceding coercivity and the bounded decomposition yield a bound independent of time and of the Fourier cutoff. Density proves the assertion on the whole cover.

Paper~II~\cite[Proposition~4.3 and its proof]{PII} announces the sharper dependence on $m$, with amplification of order $m^{3/2}$ in the full field norm and an upper bound $\sqrt{1+m}$ for zero trace in all nonzero frequencies. Neither estimate is used here.

\section{One magnetic mode near a regular shear}\label{sec:regrows}

For a general row near a shear we have no spherical parametrization. Instead we use the trapped orbits themselves. As the eye shrinks, the vanishing of the orbit averages forces the limiting midline trace to be odd about the center. Working on the open cell makes this information uniform in the phase.

There are two possible losses of positivity. In the horizontally antisymmetric part a single negative direction must be removed. On the cylinder the symmetric part can contain a bounded vertical solution of zero energy. We control its coefficient by retaining the energy in the shrinking trapped region. Neither argument requires a sign for the current derivative.

\subsection{The class of rows and the limit of the translation}

Consider a family of two-point rows of Theorem~\ref{thm:geometry} on the same cylinder or channel $|y|<b$. Orient the saddle at $(0,0)$ and the center at $(\pi,0)$, with $p>0$ on the upper half. By a \emph{regular shear limit} we mean the following assumptions.
\begin{enumerate}[label=\textup{(\roman*)}]
\item After addition of constants the profiles converge in $C^6$ on compact strips, up to any walls, to a shear profile $\psi(y)$. The odd velocity $U=\psi'$ has $\beta=U'(0)>0$ and $U(y)>0$ for $y>0$, including the upper wall in a channel. The fields and their first derivatives are bounded uniformly. The potentials $a=G'(\Psi)$ converge uniformly to $a_0(y)$ and are bounded in $C^4$ on compact strips. The law may vary with the row.
\item On the cylinder assume $|a|\le C e^{-c|y|}$ uniformly and $p$ bounded below by a common positive number on an upper tail.
\end{enumerate}
Index the rows by their scale $w>0$, allowing sequences and without requiring uniqueness at any width. Set
\begin{equation}\label{regscale}
 2\beta w^2=\Psi_w(0,0)-\Psi_w(\pi,0),\qquad
 H_w=-h_w/(\beta w^2),\qquad P_w=|p_w|.
\end{equation}
Subscripts $w$ on the coefficients and forms will sometimes be suppressed. All limits below are as $w\to0$.

Let $\mathcal Z_w$ denote the $H^1$ fluxes on the open cell with zero wall values and zero time average on almost every trapped orbit. We do not impose a condition at the sides in this definition. Write $s,d$ for the even and odd parts about $x=\pi$ respectively. We call $f$ vertically even if it is even in $y$.

\begin{theorem}[Small rows]\label{thm:regular}
For every sufficiently small member of a family with a regular shear limit, the following hold simultaneously.
\begin{enumerate}[label=\textup{(\roman*)}]
\item The form $\ell_w$ on $\mathcal Z_w\cap X_z$ has one negative direction and trivial kernel for every $z\ne1$ on the unit circle. The same holds on $\mathcal R_z$. There is exactly one growing magnetic mode in each such character, of algebraic multiplicity one.
\item On periodic, vertically even members of $\mathcal Z_w$ the form is nonnegative with kernel $\C H_w$. In particular this holds on the $H^1$ closure of fluxes produced by periodic vertically odd displacements. There is no growing co-periodic magnetic mode in the energy space with zero stream and flux traces at the walls.
\end{enumerate}
No uniform lower bound on the spectral gap as $w\to0$ is asserted.
\end{theorem}
We prove the theorem in three steps. We identify the limiting translation, pass the orbit constraint to the midline, and then estimate the two horizontal parities separately.

\begin{lemma}[Normalized translation]\label{lem:regnorm}
The operator $-\partial_y^2-a_0$ has a positive even ground state $\phi$ of eigenvalue $-1$, with $\phi(0)=1$ and zero wall values or exponential decay. Moreover
\[
 H_w\longrightarrow\phi(y)\sin x
\]
in $C^5$ on compact strips. On a cylinder $H_w,\nabla H_w$ decay exponentially with common constants. There are constants $U_{\infty,w}$ with
\[
 |p_w(x,y)-U_{\infty,w}|+|\nabla p_w(x,y)|\leq C e^{-cy}
 \quad(y\geq y_0),\qquad U_{\infty,w}\to U_\infty=\lim_{y\to\infty}U(y)>0,
\]
where $C,c,y_0$ are independent of small $w$.
\end{lemma}
\begin{proof}
\emph{Compactness of the translations.}
On $0<x<\pi$ put $F_w=-h_w/\|h_w\|_2$, using the half-cell norm. This is positive inside and solves $(-\Delta-a_w)F_w=0$ with Dirichlet data. The horizontal Poincar\'e inequality and the energy identity give
\[
 1\le\|\nabla F_w\|_2^2=\int a_w|F_w|^2\le\|a_w\|_\infty .
\]
On an infinite end the uniform decay of $a_w$ thus prevents all the mass from escaping. Choose $y_0$ beyond which $|a_w|\le1/4$. Local regularity and the side conditions give $F_w(x,y_0)\le C\sin x$. Comparison with $C e^{-(y-y_0)/2}\sin x$ follows by testing the positive part of the difference and using the horizontal gap. Unit-strip elliptic estimates yield the same decay for the gradient.

\paragraph{Identification of the limit.}
The local $C^4$ bounds on $a_w$ give local bounds on $F_w$ in $W^{6,r}$ for fixed $r>2$ by elliptic regularity. Use odd reflection across the sides before applying the estimates up to the flat channel walls. Thus we have compactness in local $C^5$. A subsequential limit is nonzero and positive in the open half-cell. Its first sine coefficient is positive and solves the vertical eigenvalue equation at $-1$, so it is a ground state. A higher sine coefficient would require an eigenvalue $-j^2<-1$ and must vanish. The limit is therefore a multiple of $\phi(y)\sin x$ with $\phi(0)=1$. Since $\int_0^\pi H_w(x,0)\dd x=2$ by~\eqref{regscale}, the multiple for $H_w$ is one. This identifies every subsequential limit and transfers the uniform decay to $H_w$.

\paragraph{The other Jacobi field.}
On the cylinder $(p_w)_x=(h_w)_y$ now decays exponentially. The horizontal mean of $p_w$ has exponentially small second derivative by its averaged equation. Boundedness forces its derivative to tend to zero, so integration gives the constant $U_{\infty,w}$ with an exponentially small error. The same error bound for $p_w-U_{\infty,w}$ follows from the horizontal derivative. Interior estimates on unit strips give the gradient bound. Compact convergence and the common tail estimate identify the limit of the constants.

Finally $-U''-a_0 U=0$. On each half-interval the one-sign solution $U$ makes the vertical form nonnegative for functions with zero midline value. As this condition has codimension one, the eigenvalue $-1$ accounts for the entire negative spectrum.
\end{proof}

\paragraph{Coordinates near the midline.}
Let $c_w$ be the midpoint of the two values in~\eqref{regscale}. In a fixed band $|\eta|<\eta_0$ write $x=X_w(q)$, $y=Y_w(q,\eta)$, where
\begin{equation}\label{regcoord}
 \Psi_w(X_w(q),0)=c_w+\beta w^2\cos q,\quad
 \Psi_w(X_w(q),Y_w(q,\eta))=c_w+\beta(w^2\cos q+\eta^2/2).
\end{equation}
Choose the increasing horizontal map fixing $0,\pi$, and the vertical map of the sign of $\eta$. These maps respect both reflections. They and their inverses have uniformly bounded first two derivatives, $X_w\to{\rm id}$ in $C^2$, and with $m_w=(Y_w)_\eta$, $J_w=X_w'm_w$,
\begin{equation}\label{regmetric}
 m_w(q,\eta)=m_w(0,0)+O(w^2+\eta^2),\qquad m_w(0,0)\to1,\qquad
 D_w=\frac{\beta}{J_w}(\eta\,\partial_q+w^2\sin q\,\partial_\eta).
\end{equation}
Indeed the normalized midline profile tends to $\cos x$ in $C^6$ by Lemma~\ref{lem:regnorm}. Divide its difference from each extremum by squared distance to the endpoint before taking a square root and inverting. Divide the vertical increment by $y^2$ in the same way. The resulting factor is positive and even near zero. Its horizontal derivatives through order two are $O(w^2)$ by $\partial_x\Psi_w=-\beta w^2 H_w$. This also gives $(Y_w)_q=O(w^2|\eta|)$. The transport formula follows by change of area.

\paragraph{What zero orbit averages imply on the midline.}
Set $\eta=wY$ and $d_0(q)=2\sin(q/2)$. The trapped set is exactly $|Y|<d_0(q)$. We claim that if $s_w\in\mathcal Z_w$ is horizontally symmetric and bounded in local $H^1$, then every local weak limit has zero midline trace.

Let $g$ be the trace of a weak limit. For any $K\Subset(0,2\pi)$ and $R>0$, along this subsequence we have
\[
 s_w(X_w(q),Y_w(q,wY))\longrightarrow g(q)
 \quad\text{strongly in }L^2(K\times[-R,R]).
\] Indeed compactness of the trace gives the assertion at $Y=0$, since $X_w\to{\rm id}$ with uniformly bounded inverse derivatives. The squared norm of the difference from these midline values is at most
\[
 C_R w\int_{X_w(K)}\int_{|y|\le C_R w}|\partial_y s_w(x,y)|^2\dd y\dd x
\]
by vertical integration and Cauchy--Schwarz.

Test the orbit constraint with $\chi(\cos q+Y^2/2)$ for arbitrary $\chi\in C_c^\infty(-1,1)$. This is a function of the stream value by~\eqref{regcoord}. Its support stays away from both cuts. Divide the integral by $w$ and use $J_w(q,wY)\to1$. The result is
\[
 \int_0^{2\pi}\int_{-d_0(q)}^{d_0(q)}
 g(q)\chi(\cos q+Y^2/2)\dd Y\dd q=0 .
\]
Substitute $t=\cos q$ and then $r=t+Y^2/2$. Symmetry about $\pi$ combines the two horizontal preimages. After cancelling the common vertical factor $\sqrt2$ we obtain
\[
 \int_{-1}^{r}\frac{F(t)}{\sqrt{r-t}}\dd t=0
 \quad\text{for a.e. }-1<r<1,\qquad
 F(t)=\frac{2g(\arccos t)}{\sqrt{1-t^2}} .
\]
For each $b<1$ in this interval, $F\in L^1(-1,b)$ by the substitution $t=\cos q$ and the local trace bound near $\pi$. Integrate once more against $(b-r)^{-1/2}$. Since $\int_t^b[(r-t)(b-r)]^{-1/2}\dd r=\pi$, Fubini applies even to the absolute value. Hence $\pi\int_{-1}^b F(t)\dd t=0$ for every such $b$. This proves the claim. Reflection preserves the trapped constraint, so the trace of a general weak limit is odd about $\pi$.

\subsection{Two estimates on the open cell}

The first estimate below removes the single negative direction of the limiting mixed boundary problem. The second treats the symmetric part. On the cylinder we separate off $P_w=|p_w|$ because its limit $|U|$ has zero trace and zero energy.
\begin{lemma}\label{lem:regsplit}
Let $f=d+s\in\mathcal Z_w$ be vertically even. The following constants are uniform for small widths.
\begin{enumerate}[label=\textup{(\roman*)}]
\item Put $e_0(x,y)=\cos(x/2)\phi(y)$, $A=(d,e_0)_2/(H_w,e_0)_2$, $d_1=d-AH_w$. Then
\begin{equation}\label{regodd}
 \ell_w[d_1]\ge c\|d_1\|_{H^1}^2.
\end{equation}
\item In a channel $\ell_w[s]\ge c\|s\|_{H^1}^2$. On the cylinder write $s=B P_w+v$ with $\int_0^{2\pi}v(x,1)\dd x=0$. Then
\begin{equation}\label{regeven}
 \ell_w[s]\ge c\big(\|\nabla v\|_2^2+w|B|^2\big).
\end{equation}
Here $v$ may have nonzero limits at infinity in its horizontal mean. Only its gradient and locally weighted values are needed.
\end{enumerate}
\end{lemma}
\begin{proof}
\emph{The antisymmetric part.}
By Lemma~\ref{lem:regnorm}, $(H_w,e_0)_2\to(8/3)\|\phi\|_2^2>0$, with the last norm in the vertical variable. Thus $A$ is well defined and $d_1\perp e_0$. On $0<x<\pi$ the side at zero is free and the trace at $\pi$ vanishes. The horizontal eigenvalues are $(j+1/2)^2$, $j\ge0$. The only negative vertical eigenvalue is $-1$, so the limiting form has just one negative coordinate, $e_0$. On its orthogonal complement the $L^2$ gap is at least $1/4$. Boundedness of $a_0$ upgrades this to an $H^1$ bound, and uniform convergence of $a_w$ proves~\eqref{regodd}.

\paragraph{The symmetric part in a channel.}
If the bound failed, we could take a sequence of unit $H^1$ norm with $\limsup\ell_w[s]\le0$. A weak limit has zero midline trace by the preceding argument. The vertical ground state identity on each half and the horizontal gradient give strict positivity for every nonzero such limit. Indeed equality would force an $x$-independent multiple of $U$ on each half, excluded by the wall traces. Compactness of the potential term now forces the weak limit to be zero and then the gradients to converge to zero. Wall Poincar\'e contradicts normalization.

\paragraph{The additional vertical solution on the cylinder.}
Write $V=\|\nabla v\|_2$. The anchor and horizontal Poincar\'e give
\[
 \|v(\cdot,y)\|_2\le C(1+\sqrt{|y|})V,\qquad
 \|v(\cdot,0)\|_{H^{1/2}}+\|e^{-c|y|/2}v(0,y)\|_2\le C V
\]
for every fixed $c>0$, with a constant depending on $c$. These follow by integrating the mean derivative and applying the trace inequality on unit strips. Denote the form with potential $a_0$ by $\ell_0$. The potential term is compact on bounded anchored sequences by the exponential bound.

Use the exact Jacobi field $P_w$, which satisfies $(-\Delta-a_w)P_w=-2(p_w)_y(x,0)\delta_{y=0}$ in distributions. It has zero energy and
\begin{equation}\label{regs}
 \ell_w[s]=\ell_w[v]-4\Rea\left(\bar B\int_0^{2\pi}(p_w)_y(x,0)v(x,0)\dd x\right).
\end{equation}
The end terms vanish by exponential decay of $\nabla P_w$ and the anchor bound.

Suppose~\eqref{regeven} fails. Normalize along a sequence so that
\[
 V^2+w|B|^2=1,\qquad \limsup\ell_w[s]\le0 .
\]
Pass to a subsequence with $V^2\to L$ and $v$ converging weakly in local $H^1$ to a vertically even anchored limit $v_*$. The gradients converge weakly in $L^2$. In the preceding argument with the Abel integral the term $B P_w$ is uniformly $O(w|B|)=o(1)$ on the trapped set. Thus the zero averages of $s$ give zero trace for $v_*$ although $s$ itself need not be bounded in local $H^1$.

\paragraph{A moment of the thin layer.}
The limiting trace alone gives no information about $w|B|^2$. To estimate the cross term in~\eqref{regs} we need the midline integral of $v$ to accuracy $o(\sqrt w)$. Put
\[
 \mathcal S=\{0<q<2\pi,\ 0<Y<d_0(q)\},\quad
 W=\frac2\pi\arccos(Y/d_0(q)),\quad Q=v_y(X_w(q),Y_w(q,wY)).
\]
Write $\widetilde s(q,Y)=s(X_w(q),Y_w(q,wY))$ and set
\[
 K(q,Y)=\frac{2}{\pi\sqrt{d_0(q)^2-Y^2}} .
\]
The integral of $K$ on a vertical segment of $\mathcal S$ is one, and its integral above $Y$ is $W(q,Y)$. We claim that
\[
 \int_{\mathcal S}\widetilde s(q,Y)\,X_w'(q)m_w(q,wY)
                 K(q,Y)\dd q\dd Y=0 .
\]
Indeed $d_0^2-Y^2=2(1-\cos q-Y^2/2)$ depends only on the rescaled stream value. Extend $\min\{K,N\}$ evenly to the lower half and by zero outside the trapped set. For each fixed $w$ this is a bounded invariant $L^2$ test. The pairing vanishes by the orbit constraint. Evenness of $s$ and division by $2w$ give the displayed identity with the truncated weight.

To remove the truncation, set $S_w(q)=\sup_{0<Y<d_0(q)}|\widetilde s(q,Y)|$. The anchor bound on $v(\cdot,0)$, vertical integration of $v_y$ over lengths $O(w)$ and $P_w=O(w)$ in the layer give
\[
 \|S_w\|_{L^2_q}\leq C(V+\sqrt w\,V+w|B|).
\]
Here $X_w'$ and its reciprocal are uniformly bounded. Since the vertical integral of the capped weight is at most one, $CS_w(q)$ dominates the absolute vertical integrals in $L^1_q$, including at the tips. Dominated convergence proves the claim before any limit in $w$. No $L^2$ bound on $K$ is needed.

Now replace $m_w(q,wY)$ in the area element by $m_w(0,0)$. By~\eqref{regmetric} and the bound on $S_w$ the error is $O(w^2)$. Divide by $m_w(0,0)$ and integrate the vertical increment of $s$ using the tail integral $W$ of $K$. Since $s(x,0)=v(x,0)$ and $\dd x=X_w'\dd q$, this gives
\[
 \int_0^{2\pi} v(x,0)\dd x
 =-w\int_{\mathcal S} W X_w' m_w\big[B(p_w)_y+Q\big]\dd q\dd Y+O(w^2) ,
\]
where $m_w$ is evaluated at $(q,wY)$ and $(p_w)_y$ at the corresponding physical point. Keeping $X_w'$ exactly in the midline integral avoids any need for a rate in $X_w'\to1$. In the increment, $X_w'm_w\to1$ and $(p_w)_y\to\beta$ uniformly. Since $w(|B|+\|Q\|_{L^2(\mathcal S)})=O(\sqrt w)$, we conclude
\begin{equation}\label{regmoment}
 \int v(x,0)\dd x=-w\int_{\mathcal S} W(\beta B+Q)\dd q\dd Y+o(\sqrt w).
\end{equation}
Also $(p_w)_y(x,0)=(p_w)_y(0,0)+O(w^2)$ since $\partial_x(p_w)_y=(h_w)_{yy}=-\beta w^2(H_w)_{yy}$. The trace bound controls the resulting error, and multiplication by $B=O(w^{-1/2})$ turns $o(\sqrt w)$ into $o(1)$. Thus the cross term in~\eqref{regs} is
\[
 4w\beta\int_{\mathcal S} W\Rea\big(\bar B(\beta B+Q)\big)\dd q\dd Y+o(1) .
\]

\paragraph{Retaining the energy of the layer.}
Fix $1/2<\theta<1$. Evenness in $y$, convergence of $J_w$ to one in the layer and absolute continuity of the integral of $|\nabla v_*|^2$ give
\[
 2w\int_{\mathcal S}|Q|^2\dd q\dd Y
 \le\|\nabla(v-v_*)\|_2^2+o(1).
\]
By weak convergence and compactness of the potential term, the liminf of $\ell_w[v]-2\theta w\int_{\mathcal S}|Q|^2$ is at least
\[
  \ell_0[v_*]+(1-\theta)(L-\|\nabla v_*\|_2^2).
\]
Add back the subtracted energy together with the cross term. Completing the square in $Q$ bounds their sum from below by $c_\theta w\beta^2|B|^2+o(1)$, where
\[
 c_\theta=\int_{\mathcal S}(4W-2W^2/\theta)\dd q\dd Y>0
\]
because $0<W<1$ in the interior and $\theta>1/2$. In view of the normalization,
\[
 0\ge \ell_0[v_*]+(1-\theta)(L-\|\nabla v_*\|_2^2)+c_\theta\beta^2(1-L) .
\]
All three terms are nonnegative. For the first, apply the vertical ground state identity on the half-lines, using cutoffs as in Section~\ref{sec:periodic}. The horizontal mean is $o(\sqrt{|y|})$ by square integrability of its derivative. Equality would force an $x$-independent multiple of $|U|$ by vertical evenness, and the anchor at $y=1$ excludes every nonzero multiple. Thus $v_*=0$. The second term then forces $L=0$, whereas the last forces $L=1$. This proves~\eqref{regeven}.
\end{proof}

\begin{proof}[Proof of Theorem~\ref{thm:regular}]
\emph{Nontrivial characters.}
On a nontrivial fiber the vertically odd flux form is strictly positive by Lemma~\ref{lem:ground}. In the even part, Lemma~\ref{lem:regsplit} gives strict positivity under the single condition $A=0$. Thus any nonpositive subspace has dimension at most one. The negative test of Proposition~\ref{prop:access} belongs to the smaller accessible space, so both restrictions have index one and no kernel. Proposition~\ref{prop:mag} gives the assertion about modes.

\emph{The periodic character.}
First take a vertically even periodic $f\in\mathcal Z_w$. Its horizontally odd part $d$ vanishes on both cuts $0,\pi$. On each half the one-sign solution $h_w$ gives nonnegativity with equality only on its span. This follows by the ground state identity for interior tests and density, using the identity on compact subsets for the equality case. Odd reflection fixes the same coefficient on both halves. The symmetric part is controlled by Lemma~\ref{lem:regsplit}. Thus equality is possible precisely on $\C H_w$.

The translation is attained by a periodic vertically odd primitive. Take the odd part in $y$ of $B_\rho$ from Section~\ref{sec:choose} before phase correction, and divide it by $-\beta w^2$. Indeed reflection reverses $D$ and $DB_\rho=h_w$ is even in $y$. For vertically odd fluxes the ground state $p_w$ on the upper half gives nonnegative energy.

For a growing periodic mode the induction equation gives $\la f-D\psi=C$ for a constant $C$. On the cylinder we may subtract $C/\la$ from $f$. In a channel the zero wall traces force $C=0$. Indeed, writing $\av{\cdot}$ for the horizontal mean, incompressibility gives $\av{D\psi}=-\partial_y\av{h\psi}$. At distance $r$ from the lower wall, $h=O(r)$ and the trace of $\psi$ vanishes. Hence
\[
 C=\frac{\la}{r}\int_0^r\av{f}(-b+s)\dd s
   +\frac{\av{h\psi}(-b+r)}{r}\longrightarrow0 .
\]

Put $\chi=\psi/\la$. On the cylinder $\chi$ may have only finite Dirichlet integral. Nevertheless $f=D\chi\in L^2$ by boundedness of $u$, and $\nabla f\in L^2$ by the field energy. The height cutoffs in Section~\ref{sec:periodic} approximate $\chi$ in gradient norm and its flux in $H^1$. In a channel use the zero wall traces and Lemma~\ref{lem:graphdensity}. After smoothing, the approximating fluxes have zero average on trapped circles. The trapped projection is an $L^2$ contraction, so $f\in\mathcal Z_w$. The same approximation justifies testing as in~\eqref{weakMHD}. Thus $\la^2\|\nabla\chi\|_2^2=-\ell_w[f]\le0$ excludes growth.
\end{proof}

\subsection{Examples with and without a change of sign}\label{sec:regexample}
\paragraph{Positive current derivative.}
In a channel the explicit family
\[
 \Psi_w=-A\cos(\kappa y)+A\kappa^2 w^2\cos x\cos(\pi y/(2b)),
 \quad \kappa^2=1+\pi^2/(4b^2),\qquad 0<b<\sqrt3\,\pi/2
\]
has a regular shear limit for $A>0$. Indeed $\kappa b<\pi$, so $U(y)=A\kappa\sin(\kappa y)>0$ for $0<y\le b$. On the midline there are exactly two critical points. Here $a_w=\kappa^2$. On the cylinder~\eqref{KS} has the required limit with $w^2=\operatorname{arctanh}\eps$.

\paragraph{A change of sign.}
Let
\[
 G_\eta(s)=-e^{-2s}+\eta e^{-s},\qquad 0<\eta<1/2 .
\]
The even shear $\psi$ with $\psi(0)=\psi'(0)=0$, $-\psi''=G_\eta(\psi)$ increases for $y>0$ since
\[
 (\psi')^2=(1-e^{-\psi})(1+e^{-\psi}-2\eta).
\]
It has limiting speed $\sqrt{1-2\eta}$ and exponential approach to an affine function. $G_\eta'(\psi)$ is positive at zero and negative for large $|y|$.

For the vertical operator $L=-\partial_y^2-G_\eta'(\psi)$ there is exactly one negative eigenvalue $-\nu^2$. There is at most one by the ground state $\psi'$ on the positive half-line with a Dirichlet condition at zero.

To see existence, let $P=|\psi'|$ and cut off $P$ at distance $R$ on scale $R$. Its form tends to zero by the ground state identity. Its pairing with a fixed compact even test of positive value at zero tends to $-2\psi''(0)$ times that value. Adding a small positive multiple of the test gives negative energy. The potential is a compact form perturbation of the free operator, so the negative spectrum is discrete. The eigenfunction is simple, even and of one sign, by the one-dimensional ODE and minimization.

\begin{proposition}\label{regbranch}
For each such $\eta$ there is a smooth branch approaching a regular shear, with law $\lambda_w^2G_\eta$ and $\lambda_w\to1/\nu$. Theorem~\ref{thm:regular} applies although the current derivative changes sign.
\end{proposition}
\begin{proof}
We give the bifurcation details since the horizontal mean has zero continuous threshold. Work with even functions of both variables and use the scaled height $r=\lambda y$. The equation in $(x,r)$ for the correction $u$ to $\psi(r)$ is
\begin{equation}\label{regbif}
 (L-\lambda^{-2}\partial_x^2)u
 =G_\eta(\psi+u)-G_\eta(\psi)-G_\eta'(\psi)u .
\end{equation}
\paragraph{Spaces at the continuous threshold.}
Fix the mean by $\overline u(0)=0$. Here the bar denotes the $x$ average. Use integer Sobolev order $k\ge6$ for the forcing, with weight $e^{\delta\langle r\rangle}$ for sufficiently small $\delta>0$. For the solution use order $k+2$ with the same weight, augmented in the mean by two fixed smooth even functions equal to $1,|r|$ outside a compact set. Impose the normalization on their sum with the decaying part. These choices permit changes of the two asymptotic affine coefficients.

\paragraph{Inverting the mean.}
On the mean, $L$ is an isomorphism with this normalization. Solve the zero Cauchy problem on $r\ge0$. The twice-integrated equation and Gronwall applied to $|u(r)|/(1+r)$ give a linear bound because $\int_0^\infty(1+r)|G_\eta'(\psi)|\dd r<\infty$. The derivative is bounded. Thus $u''$ belongs to weighted $L^2$. Subtract the limiting affine part and integrate twice from infinity. The kernels $e^{-\delta s}$ and $s e^{-\delta s}$ on the half-line give the weighted bounds for the remainder and its derivative. The equation then gives all higher estimates. Even reflection respects the equation and the zero derivative at zero.

\paragraph{The nonzero frequencies.}
At $\lambda_0=1/\nu$ the mean-free block has only the kernel $e=\Phi(r)\cos x$, where $L\Phi=-\nu^2\Phi$ and $\Phi(0)=1$. On the orthogonal complement it has a positive spectral gap by the vertical index and the nonzero frequencies.

For the weighted inverse add the orthogonal projection onto $e$ to this block. At zero weight the resulting operator is invertible from $H^{k+2}$ to $H^k$ by the gap and elliptic regularity. Conjugation by the weight changes the differential operator by $O(\delta)$ in that operator norm. The same holds for the projection since $\Phi$ and its derivatives decay exponentially, as follows from its ODE at negative energy. A Neumann series gives the inverse, and pairing with $e$ removes the added projection on orthogonal data. This argument applies on the fixed complement for nearby $\lambda$.

\paragraph{The scalar bifurcation equation.}
The right side of \eqref{regbif} is smooth between the indicated spaces for small $u$. Indeed the two exponentials decay at a fixed rate faster than the weight even after a small change in affine slope, and derivatives in that slope only introduce polynomial factors.

Solve the complementary equation by the implicit function theorem with $u=\tau e+v$, $v\perp e$ in the mean-free component. Then $v=O(\tau^2)$ uniformly near $\lambda_0$. The scalar remainder divided by $\tau$ has value $\lambda^{-2}-\nu^2$ at $\tau=0$ after normalization. Its $\lambda$ derivative at $(\lambda_0,0)$ is $-2\lambda_0^{-3}\ne0$, so a smooth branch follows by the implicit function theorem. The quadratic projection vanishes since $\int_0^{2\pi}\cos^3 x\dd x=0$, so $\lambda=\lambda_0+O(\tau^2)$.

Return to $y$, put $\psi_0(y)=\psi(\lambda_0 y)$, $\phi(y)=\Phi(\lambda_0y)$ and $\beta=\psi_0''(0)$. The midline half-difference is $\tau+O(\tau^2)$ for $\tau>0$, defining $\beta w^2$ as in \eqref{regscale}. The mean-free remainder and its derivatives have exponential bounds $O(\tau^2)$, and the shift of height scale costs only a polynomial times a decreasing exponential in those terms. The mean changes by $O(\tau^2(1+|y|))$. The exponential current law thus gives the required exponential estimates with a possibly smaller decay rate.

The uniform lower bound on $p_w$ away from the midline in the upper half follows from its positive shear limit and the slope control. Close to zero use evenness and $\psi_0''(0)>0$. The two simple zeros of the midline horizontal derivative persist by symmetry and the $C^2$ expansion. Hence the least period is $2\pi$, the row has precisely the required two points, and both signs of $G_\eta'$ persist.
\end{proof}

\appendix
\pdfbookmark[0]{Appendices}{islandsappendices}
\section{End estimates and unique continuation}\label{app:ends}
\begin{proof}[Proof of Lemma~\ref{lem:tail}]
For functions~$v$ with zero horizontal mean supported on a distant tail, horizontal Poincar\'e gives~$\|v\|_2\leq\|v_x\|_2$. On a unit slab~$Q$ we have
\begin{equation*}
 \int_Q |a||v|^2\leq C\|a\|_{L^2(Q)}\|v\|_{H^1(Q)}^2\,.
\end{equation*}
Summation and~\eqref{tail} give~$\ell[v]\geq c_0\|v\|_{H^1}^2$ there, since~$a$ is bounded. Testing~\eqref{Jacobi} with~$\chi(y)^2h$ gives~$\ell[\chi h]=\int|\chi'|^2 h^2$. Take~$\chi$ equal to one between~$n+1$ and~$T$, zero outside~$(n,T+1)$ and with bounded derivative. Boundedness of~$h$ first gives finite tail energy as~$T\to\infty$. The last slab error then vanishes, so~$F_n=\int_{y>n}h^2$ satisfies~$F_{n+1}\leq C(F_n-F_{n+1})$. This gives exponential decay. The same estimate applies at the lower end. Interior~$H^2$ estimates followed by~$W^{2,r}$ estimates for~$r>2$ yield the first two pointwise bounds in~\eqref{flat}. Integration of~$\Psi_x=h$ and~$p_x=h_y$ gives the rest. The equation and~$h\in L^2$ give global~$H^2$ regularity.

Consider an end as in the second assertion. Write~$m_0(t)=M(\pm t)$, $b=m_0'$, $A(t)=\av{a(\cdot,\pm t)}$ for~$t>0$. Averaging the equation and its first derivative gives
\begin{equation}\label{tailode}
 b'=-G(m_0)+O(e^{-ct}),\qquad b''+A b=O(e^{-ct})\,.
\end{equation}
If~$L_*$ is finite then~$b'\to-G(L_*)$. Boundedness of~$b$ implies~$G(L_*)=0$, and uniform convergence and~\eqref{tail} give~$G'(L_*)=0$.

Fix~$0<\delta<\min\{\beta/2,c/3\}$ and put~$R=(b^2+(b'/\delta)^2)^{1/2}$. Then
\begin{equation*}
 |R'|\leq(\delta+|A|/\delta)R+C_\delta e^{-ct}
\end{equation*}
almost everywhere. For~$t\geq s$ sufficiently far out the integral of the coefficient is at most~$2\delta(t-s)+\delta$, by~\eqref{tail} on successive unit intervals. Integrating backwards gives
\begin{equation*}
 R(s)\leq C_\delta e^{2\delta(t-s)}R(t)+C_\delta e^{-cs}\,.
\end{equation*}
If~$R(s)\leq2C_\delta e^{-cs}$ for every sufficiently large~$s$, then the mean tends to a finite limit~$L_*$ at the same exponential rate. This already excludes $L_*=+\infty$. In the finite case put $N=L_*-m_0>0$. For each~$0<\sigma<c$, positivity of~$L_*-\Psi$ on this end gives
\begin{equation*}
 |N''|=|\av{G(\Psi)}|\leq\sigma^2\av{L_*-\Psi}=\sigma^2 N
\end{equation*}
eventually. Hence~$e^{-\sigma t}(N'+\sigma N)$ decreases to zero, so~$N(t)\geq C_\sigma e^{-\sigma t}$. This contradicts exponential decay at rate~$c$.

Fixing one~$s$ with the reverse strict inequality in the backward estimate now gives~$R(t)\geq c_\delta e^{-2\delta t}$ at all late times. Thus any late zero of~$b$ is simple with~$|b'|\geq c'_\delta e^{-2\delta t}$. Suppose that~$b'<0$ at a late zero. Put~$u=m_0(t)$. By~\eqref{tailode}, $G(u)\geq c_\delta'' e^{-2\delta t}$. The level~$u+d$, with~$d=G(u)/(1+\|a\|_\infty)$, is attained later. For a finite end value this follows from~$G(L_*)=0$ and~$d<L_*-u$. Taylor's formula gives
\begin{equation*}
 F(u+d)-F(u)\geq\tfrac12 dG(u)\geq c_\delta''' e^{-4\delta t}\,,
\end{equation*}
whereas~\eqref{slicenergy} at the zero and at the later time bounds this increase by~$C e^{-2ct}$. This is impossible. All sufficiently late zeros are upward crossings. Since the mean approaches its limit from below, $b$ is eventually positive.

Gronwall's inequality applied on a unit interval to the second equation in~\eqref{tailode} gives
\begin{equation}\label{shortinterval}
 \sup_{|s-t|\leq1}|b''(s)|\leq C(|b(t)|+|b'(t)|+e^{-ct})\,.
\end{equation}
Once~$b$ has fixed sign, Taylor expansion of~$|b|$ on the side where its linear part decreases gives, by~\eqref{shortinterval},
\begin{equation*}
 r|b'(t)|\leq |b(t)|+Cr^2(|b(t)|+|b'(t)|+e^{-ct})\,.
\end{equation*}
Fix a small~$r>0$ and absorb. The lower bound on~$R$ gives~$|b(t)|\geq c_\delta e^{-2\delta t}$. Choosing~$2\delta<\beta$ and using~\eqref{flat} proves the claim.
\end{proof}

We use uniqueness from an open set for~$-\Delta v=bv$ with bounded~$b$. Here is a proof in the present dimension. Center polar coordinates in a zero neighborhood and set~$t=\log r$. For a smooth cutoff~$\chi$ equal to one on~$r<R$ and supported in a larger interior disk, apply Fourier transformation in~$t$ and Fourier series in angle to~$e^{-\tau t}\chi v$. The conjugated operator~$(\partial_t+\tau)^2+\partial_\theta^2$ has symbol of modulus at least~$|\tau^2-n^2|\geq\tau/2$ for large half-integers~$\tau$ and~$n\in\Z$. The bounded term~$r^2 b$ can be absorbed. The cutoff commutator has weighted~$L^2(\dd t\dd\theta)$ norm at most~$C R^{-\tau}$. On any~$r<R'<R$ the unweighted norm of~$v$ is therefore bounded by~$C(R'/R)^\tau/\tau$. Letting~$\tau$ tend to infinity and using overlapping disks proves the assertion. The estimate applies by density to~$H^2_{\rm loc}$ solutions. On a $C^2$ arc, zero value and zero normal derivative suffice as well. Extend the solution from one side by zero. The two traces eliminate the interface terms in the distributional Laplacian. The extension is locally $H^2$ by interior regularity, so uniqueness from its open zero set applies.

\section{Operator domains and perturbations on the full domain}\label{app:operators}
We use the graph norm twice. It justifies the weak tests in the mode equations, and it allows us to choose modes measurably when the phase ranges over an interval. The second step converts a family of Bloch solutions into a finite-energy perturbation of the infinite row.

\subsection{Transport in the energy space}

\begin{lemma}\label{lem:graphdensity}
Smooth twisted functions whose support in height is a compact subset of the open vertical interval are dense in $\D_z$ in the graph norm of $D_X$. In other words, for every $v\in\D_z$ there is a sequence $v_j$ of such functions with
\[
 \|v_j-v\|_{X_z}+\|D_Xv_j-D_Xv\|_{X_z}\longrightarrow0 .
\]
\end{lemma}

\begin{proof}
At infinity multiply by~$\chi(y/R)$, with~$\chi=1$ near zero and compactly supported. The product rule and the boundedness of~$u,\nabla u$ give convergence in the graph norm. At a channel wall let~$r$ denote distance to the wall and instead cut off on~$r<\delta$, with transition on~$\delta<r<2\delta$. Since~$u\cdot\nabla r=O(r)$, the transported cutoff is bounded and its gradient is~$O(1/\delta)$ there. Since $v$ and $Dv$ have zero traces, Hardy's inequality gives $v/r,Dv/r\in L^2$ near the wall. Their $L^2$ norms on the shrinking strip tend to zero, which controls the cutoff errors.

It remains to smooth in the interior. For convolution~$J_\eta$ with a smooth approximate identity on the lift, the commutator~$[D,J_\eta]$ is uniformly bounded on~$L^2$ and converges strongly to zero. Indeed its kernel is~$(u(X)-u(X'))\cdot\nabla j_\eta(X-X')$ by incompressibility, with bounded integral in either variable by the Lipschitz bound. Convergence follows by smooth approximation. Since~$D\partial_i v=\partial_i Dv-(\partial_i u)\cdot\nabla v\in L^2$, apply this result to~$\partial_i v$. The remaining difference~$(\partial_i u)\cdot J_\eta\nabla v-J_\eta((\partial_i u)\cdot\nabla v)$ tends to zero in~$L^2$. This proves convergence in~$X_z$ of the transported functions.
\end{proof}

\subsection{Superposition of modes}\label{sec:packet}

The uniform lower bound gives growing solutions on the full plane or infinite strip. An eigenvalue may be multiple in a given fiber. We therefore select eigenvectors measurably in the phase, which suffices for superposition.

\begin{proof}[Proof of Corollary~\ref{cor:plane}]
Choose a closed interval~$I\subset(0,1/2)$ of positive length and a common lower bound~$\delta>0$ for an available positive real exponent in each fiber over~$I$. There is also a common upper bound~$B$ on positive real exponents. In Euler this follows by taking real parts against~$\omega$ and bounding~$aDT^{-1}$ with~\eqref{gap}. In MHD use~\eqref{magRayleigh} and~$\|D\chi\|_2\leq\|u\|_\infty\|\nabla\chi\|_2$.

For Euler use~$F_\la$ on the fixed space of periodic representatives as above. For MHD, in the gauge~$e^{\I\alpha x}$, write~$\nabla_\alpha=\nabla+(\I\alpha,0)$ and~$D_\alpha=D+\I\alpha p$. On periodic representatives the graph space
\begin{equation*}
 \mathcal V_0=\{\chi\in X:D\chi\in X\},\qquad
 \|\chi\|_{\mathcal V_0}^2=\|\chi\|_{H^1}^2+\|D\chi\|_{H^1}^2
\end{equation*}
is independent of~$\alpha$ since multiplication by~$p$ is bounded on~$H^1$. Represent the form
\begin{equation*}
 \|\nabla_\alpha D_\alpha\chi\|_2^2+\la^2\|\nabla_\alpha\chi\|_2^2-\int a|D_\alpha\chi|^2
\end{equation*}
in this fixed space, where~$X$ denotes the periodic inhomogeneous~$H^1$ space with zero wall traces when applicable. The first two terms together are uniformly coercive on~$I\times[\delta,B]$ by~\eqref{gap}. The last is compact by the slab estimate. Both problems now have norm-continuous Fredholm families~$A(\alpha,\la)$ of index zero whose kernels give the modes.

The singular set is closed in this compact rectangle. For each~$\alpha$ take its largest singular~$\la(\alpha)$. This choice is measurable since the superlevel sets are projections of compact sets. With~$A=A(\alpha,\la(\alpha))$, the projection onto its kernel is the strong limit of~$(I+nA^*A)^{-1}$. Apply it to the first vector of a countable dense sequence with nonzero projection. This selects measurable nonzero vectors. Reconstruct the modes as in~\eqref{pencil} or~\eqref{weakMHD} and normalize each in the velocity norm for Euler and in the combined velocity and magnetic norm for MHD. These norms are positive. For Euler the vorticity is bounded uniformly by~$\|a\|_\infty\|\varphi\|_2$ by the spectral multiplier~$I-Q_\la$.

For a smooth nonzero weight~$b$ supported inside~$I$, superpose the lifted modes~$V_\alpha$ using~$\int_I b(\alpha)e^{\la(\alpha)t}V_\alpha\dd\alpha$ and add the complex conjugate. The conjugate occupies the disjoint interval~$1-I$. On the cell translated by~$2\pi n$ the phase factor is~$e^{2\pi\I n\alpha}$. Parseval's identity in~$n$ gives squared norm~$2\int_I |b(\alpha)|^2 e^{2\la(\alpha)t}\dd\alpha$. For the squared~$H^1$ norm of the potentials the integrand acquires the additional factor given by their squared cell~$H^1$ norm, at most~$1+\max_{\alpha\in I}\min(\alpha,1-\alpha)^{-2}$ by~\eqref{gap}. Boundedness of the exponents permits differentiation under the integral in these spaces. Testing against compactly supported functions and integrating the fiber equations proves the distributional equations on the plane or infinite strip. The potentials have zero~$H^{1/2}$ wall trace by continuity of the trace on~$H^1$, so the normal traces of the fields vanish in~$H^{-1/2}$. The asserted lower bound follows for all~$t\geq0$.
\end{proof}

\section{Bounds for the equatorial measure}\label{app:equator}

\begin{proof}[Proof of Lemma~\ref{lem:equator}]
We record the rational bounds to keep the common endpoint between the two amplitude ranges explicit. All terminating decimals below denote rational numbers.

\smallskip\noindent\emph{First moment.}
Expand~$\mathfrak m\,u=\sum_{n\geq0} C_n e^n$ with
\begin{equation*}
 C_n=\sum_{j=0}^n\binom{-1/2}{j}\zeta^j u_{n-j},\qquad
 u_0=c,\quad u_1=1-cr,\quad u_j=c(r^2-1)(-r)^{j-2}\quad(j\geq2).
\end{equation*}
Since~$\sum |u_j|\leq 5$ and~$0\leq \zeta\leq1$, $|C_n|\leq5$. Thus
\begin{equation*}
 \mathbb E(Wu)/e=\sum_{n=1}^6(a_n-A b_n)e^{n-1}+R,\qquad
 |R|\leq30e^6/(1-e).
\end{equation*}
Here $a_n=\mathbb E C_n$ and $b_n=\mathbb E(\rho\,C_{n-1})$. For a short recurrence to reproduce the table, use $v=t^2$, $\zeta=(1-c)v/2$, $r=c+(1-c)v$ and $\rho=2r-1$. Start with $B_0=1$ and take
\[
 B_{j+1}=-\frac{2j+1}{2j+2}\zeta B_j,\qquad C_n=\sum_{j=0}^n B_j u_{n-j}.
\]
Expand each product as a polynomial in $c,v$. Replace $c^{2i}v^j$ by $4^{-i-j}\binom{2i}{i}\binom{2j}{j}$ and odd powers of $c$ by zero. Row $n$ gives the coefficient $a_n-A b_n$ of $e^{n-1}$ after division by $e$.
\begin{equation*}
\begin{array}{c|rr}
 n&a_n & b_n\\ \hline
 1&13/16&1/2\\
 2&-17/256&0\\
 3&1731/16384&-563/2048\\
 4&-15535/524288&13/2048\\
 5&1550885/33554432&-379755/4194304\\
 6&-9667707/536870912&27461/4194304
\end{array}
\end{equation*}
At $A=3/2$ the coefficients of $e^2$ and $e^4$ are positive. Dropping them and evaluating all negative terms and the negative remainder bound at $e=9/40$ still gives a lower bound greater than $.042$. At $A=5/3$ the expression is bounded above by
\begin{equation*}
 -1/48-17e/256+.565e^2+.199e^4+30e^6/(1-e),
\end{equation*}
a convex function negative at both endpoints. This proves existence.

\smallskip\noindent\emph{Mass and latitude.}
Since~$1-eA\rho>0$ and~$\mathfrak m\geq1-e\zeta/2$, we get~$Z\geq1-e/8+Ae^2/32>.97$. Also
\begin{equation*}
 \mathbb E[Y(1,r,\rho,\rho r)]=\frac8{\pi^2}(1,5/9,1/9,13/25).
\end{equation*}
These follow by writing~$r=1-2\sin^2(x/2)\cos^2\theta$ and integrating the odd sine powers. Since~$(1+er)^{-1}\geq1-er$,
\begin{equation*}
 \frac1{\sqrt e}\int|X_3|\dd\nu
 =\sqrt{1-e^2}\,\mathbb E\frac{Y(1-eA\rho)}{1+er}
 \geq \frac{8\sqrt{1-e^2}}{\pi^2}\left(1-\frac{5+A}9 e+\frac{13A}{25}e^2\right)>.69 .
\end{equation*}
The bound decreases with~$e$ and is affine in~$A$, so it suffices to check both endpoints at~$e=9/40$ using~$\pi<22/7$.

\smallskip\noindent\emph{Vertical integral.}
Put~$b=eA\in[0,3/8]$, $j=(2/\pi)\arccos t$, $k=(2/\pi)t\sqrt{1-t^2}$. Since~$\rho=c-(1-c)\cos(2\theta)$ and~$\mathfrak m\leq1$,
\begin{equation*}
 0\leq J\leq(1-bc)j-b(1-c)k .
\end{equation*}
The resulting bound for~$V$ is convex in~$b$. At~$0$ and~$3/8$ it is less than~$.590$ and~$.606$, respectively, by the integrals
\begin{align*}
 \mathbb E_x[d(1,c,c^2)]&=(4/\pi)(1,-1/3,7/15),\\
 \int_0^1(j^2,jk,k^2)\dd t&=(4/\pi^2)(\pi-2,\pi/6-2/9,2/15).
\end{align*}

\smallskip\noindent\emph{Horizontal trace.}
Replace~$\mathfrak m$ by~$1-e\zeta/2+3e^2\zeta^2/8$ in~$M$ and call the result~$P=\sum_{j=0}^3 P_j\cos(jx)$. The alternating remainder gives~$\|M-P\|_\infty\leq(5/16)e^3(1+5e)\mathbb E_\theta t^6<.011e$. The same moment rule yields
\begin{align*}
 P_0&=1-e/8+e^2(A/32+27/512)-3Ae^3/128,\\
 P_1&=e(1/8-A)-9e^2/128+27Ae^3/1024,\\
 P_2&=e^2(9/512-A/32),\qquad P_3=-3Ae^3/1024 .
\end{align*}
Use~$\lambda=1+2\sum_{j\geq1}(-b_0)^j\cos(jx)$ with~$b_0=e/(1+\sqrt{1-e^2})\leq .507e<.115$. We have~$.97\leq P_0\leq1$ and~$-1.558\leq P_1/e\leq-1.36$. Hence the absolute cosine coefficients of~$P-P_0\lambda$ are bounded by~$.589e$, $.552e^2$ and~$.27e^3(.115)^{j-3}$ for~$j\geq3$, respectively. Parseval gives~$\|P-P_0\lambda\|_2\leq .427e$ and~$\|\lambda-1\|_2<.17$. Subtracting the mean of~$M-P$ before estimating its norm gives
\begin{equation*}
 \|M-Z\lambda\|_2\leq .427e+.011e(1+.17)<.45e .
\end{equation*}
\end{proof}

\clearpage
\phantomsection
\pdfbookmark[0]{Acknowledgments and declarations}{declarations}
\section*{Acknowledgments and declarations}

\paragraph{Funding.}
Z.L. was supported in part by the National Natural Science Foundation of China (Grant No.~12494544). H.Z. was supported in part by the National Natural Science Foundation of China (Grant Nos.~12471229 and~12622117) and the Natural Science Foundation of Jiangsu Province, China (Grant No.~BK20250169).

\paragraph{Data availability.}
No external datasets were used. The accompanying Python scripts reproduce the numerical comparison in Section~\ref{sec:twotest} and check the rational bounds for $\eps\leq1/6$ and the moment estimates in Appendix~\ref{app:equator}.

\paragraph{Computational assistance.}
The authors used OpenAI's ChatGPT and Codex to revise the structure and exposition, locate primary sources, check citations, develop and examine mathematical arguments, carry out numerical and symbolic checks, and prepare the \LaTeX{} files. The authors take responsibility for the final statements, proofs, computations, references and exposition.

\pdfbookmark[0]{References}{islandsreferences}


\begin{thebibliography}{99}
\bibitem{Arnold}
V. I. Arnold, Conditions for nonlinear stability of stationary plane curvilinear flows of an ideal fluid, \emph{Soviet Math. Dokl.} \textbf{6} (1965), 773--776.

\bibitem{ASS94}
J. Avron, R. Seiler and B. Simon, \href{https://doi.org/10.1006/jfan.1994.1031}{The index of a pair of projections}, \emph{J. Funct. Anal.} \textbf{120} (1994), 220--237.

\bibitem{BFKK}
I. B. Bernstein, E. A. Frieman, M. D. Kruskal and R. M. Kulsrud, \href{https://doi.org/10.1098/rspa.1958.0023}{An energy principle for hydromagnetic stability problems}, \emph{Proc. Roy. Soc. London Ser. A} \textbf{244} (1958), 17--40.

\bibitem{BiskampWelter}
D. Biskamp and H. Welter, \href{https://doi.org/10.1103/PhysRevLett.44.1069}{Coalescence of magnetic islands}, \emph{Phys. Rev. Lett.} \textbf{44} (1980), 1069--1072.

\bibitem{Bondeson}
A. Bondeson, \href{https://doi.org/10.1063/1.864287}{Linear analysis of the coalescence instability}, \emph{Phys. Fluids} \textbf{26} (1983), 1275--1278.

\bibitem{BrownRoshko}
G. L. Brown and A. Roshko, \href{https://doi.org/10.1017/S002211207400190X}{On density effects and large structure in turbulent mixing layers}, \emph{J. Fluid Mech.} \textbf{64} (1974), 775--816.

\bibitem{DMSW}
A. Doak, K. Matthies, J. Sewell and M. H. Wheeler, \href{https://doi.org/10.1111/sapm.70163}{Large-amplitude periodic solutions to the steady Euler equations with piecewise constant vorticity}, \emph{Stud. Appl. Math.} \textbf{156} (2026), no.~1, e70163.

\bibitem{DN}
T. D. Drivas and M. Nualart, \href{https://doi.org/10.1002/cpa.70055}{A geometric characterization of steady laminar flow}, \emph{Comm. Pure Appl. Math.} (2026), \href{https://arxiv.org/abs/2410.18946}{arXiv:2410.18946}.

\bibitem{EH}
T. M. Elgindi, Y. Huang, A. R. Said and C. Xie, \href{https://doi.org/10.1215/00127094-2025-0087}{A classification theorem for steady Euler flows}, \emph{Duke Math. J.} (2026), \href{https://arxiv.org/abs/2408.14662}{arXiv:2408.14662}.

\bibitem{Fadeev}
V. M. Fadeev, I. F. Kvabtskhava and N. N. Komarov, \href{https://doi.org/10.1088/0029-5515/5/3/003}{Self-focusing of local plasma currents}, \emph{Nuclear Fusion} \textbf{5} (1965), 202--209.

\bibitem{FinnKaw}
J. M. Finn and P. K. Kaw, \href{https://doi.org/10.1063/1.861709}{Coalescence instability of magnetic islands}, \emph{Phys. Fluids} \textbf{20} (1977), 72--78. See also \href{https://www.osti.gov/servlets/purl/7364034}{Princeton report MATT-1220} (1976), Section~IV.

\bibitem{FPR99}
P. M. Fitzpatrick, J. Pejsachowicz and L. Recht, \href{https://doi.org/10.1006/jfan.1998.3366}{Spectral flow and bifurcation of critical points of strongly-indefinite functionals. Part I. General theory}, \emph{J. Funct. Anal.} \textbf{162} (1999), 52--95.

\bibitem{FKR}
H. P. Furth, J. Killeen and M. N. Rosenbluth, \href{https://doi.org/10.1063/1.1706761}{Finite-resistivity instabilities of a sheet pinch}, \emph{Phys. Fluids} \textbf{6} (1963), 459--484.

\bibitem{GNN}
B. Gidas, W.-M. Ni and L. Nirenberg, \href{https://doi.org/10.1007/BF01221125}{Symmetry and related properties via the maximum principle}, \emph{Comm. Math. Phys.} \textbf{68} (1979), 209--243.

\bibitem{HN}
F. Hamel and N. Nadirashvili, \href{https://doi.org/10.1002/cpa.21670}{Shear flows of an ideal fluid and elliptic equations in unbounded domains}, \emph{Comm. Pure Appl. Math.} \textbf{70} (2017), 590--608.

\bibitem{HMR}
D. D. Holm, J. E. Marsden and T. Ratiu, \href{https://authors.library.caltech.edu/records/ms462-7cv14}{Nonlinear stability of the Kelvin--Stuart cat's eyes flow}, in \emph{Nonlinear Systems of Partial Differential Equations in Applied Mathematics, Part 2}, Lectures in Appl. Math. \textbf{23}, Amer. Math. Soc., Providence, RI, 1986, 171--186.

\bibitem{HMRW}
D. D. Holm, J. E. Marsden, T. Ratiu and A. Weinstein, \href{https://doi.org/10.1016/0370-1573(85)90028-6}{Nonlinear stability of fluid and plasma equilibria}, \emph{Phys. Rep.} \textbf{123} (1985), 1--116.

\bibitem{Kato}
T. Kato, \emph{Perturbation Theory for Linear Operators}, 2nd ed., Grundlehren Math. Wiss. \textbf{132}, Springer, Berlin, 1976.

\bibitem{Kelly}
R. E. Kelly, \href{https://doi.org/10.1017/S0022112067002538}{On the stability of an inviscid shear layer which is periodic in space and time}, \emph{J. Fluid Mech.} \textbf{27} (1967), 657--689.

\bibitem{Hall06}
D. A. Knoll and L. Chac\'on, \href{https://doi.org/10.1103/PhysRevLett.96.135001}{Coalescence of magnetic islands in the low-resistivity, Hall-MHD regime}, \emph{Phys. Rev. Lett.} \textbf{96} (2006), 135001.

\bibitem{LV}
Y. Latushkin and S. Vasudevan, \href{https://doi.org/10.1007/s00021-018-0383-4}{Eigenvalues of the linearized 2D Euler equations via Birman--Schwinger and Lin's operators}, \emph{J. Math. Fluid Mech.} \textbf{20} (2018), 1667--1680.

\bibitem{LLZ}
S. Liao, Z. Lin and H. Zhu, \href{https://doi.org/10.1007/s00222-026-01426-4}{On the stability and instability of Kelvin--Stuart cat's-eye flows}, \emph{Invent. Math.} \textbf{245} (2026), no.~3, 1215--1376. See also \href{https://arxiv.org/abs/2304.00264v4}{arXiv:2304.00264v4}.

\bibitem{Lin03}
Z. Lin, \href{https://doi.org/10.1137/S0036141002406266}{Instability of some ideal plane flows}, \emph{SIAM J. Math. Anal.} \textbf{35} (2003), 318--356.

\bibitem{Lin04}
Z. Lin, \href{https://doi.org/10.1007/s00220-004-1045-3}{Some stability and instability criteria for ideal plane flows}, \emph{Comm. Math. Phys.} \textbf{246} (2004), 87--112.

\bibitem{LS08}
Z. Lin and W. A. Strauss, \href{https://doi.org/10.1007/s00222-008-0122-1}{A sharp stability criterion for the Vlasov--Maxwell system}, \emph{Invent. Math.} \textbf{173} (2008), no.~3, 497--546. See also \href{https://arxiv.org/abs/physics/0702023}{arXiv:physics/0702023}.

\bibitem{LZ}
Z. Lin and C. Zeng, \href{https://doi.org/10.1090/memo/1347}{Instability, index theorem, and exponential trichotomy for linear Hamiltonian PDEs}, \emph{Mem. Amer. Math. Soc.} \textbf{275} (2022), no.~1347, v+136 pp.

\bibitem{LZsep}
Z. Lin and C. Zeng, \href{https://doi.org/10.1002/cpa.22027}{Separable Hamiltonian PDEs and turning point principle for stability of gaseous stars}, \emph{Comm. Pure Appl. Math.} \textbf{75} (2022), 2511--2572.

\bibitem{PII}
Zhiwu Lin and Hao Zhu, \emph{Coalescence of magnetic islands and Euler cat's eyes. II. Growth rates, long waves and nonlinear instability}, unpublished manuscript, version R5, 28 December 2026.

\bibitem{Longcope93}
D. W. Longcope and H. R. Strauss, \href{https://doi.org/10.1063/1.860673}{The coalescence instability and the development of current sheets in two-dimensional magnetohydrodynamics}, \emph{Phys. Fluids B} \textbf{5} (1993), 2858--2869.

\bibitem{Melander}
M. V. Melander, N. J. Zabusky and J. C. McWilliams, \href{https://doi.org/10.1017/S0022112088002435}{Symmetric vortex merger in two dimensions: causes and conditions}, \emph{J. Fluid Mech.} \textbf{195} (1988), 303--340.

\bibitem{Spatial23}
T. K. M. Nakamura, W.-L. Teh, S. Zenitani, T. Umeda, M. Oka, H. Hasegawa, A. M. Veronig and R. Nakamura, \href{https://doi.org/10.1063/5.0127107}{Spatial and time scaling of coalescing multiple magnetic islands}, \emph{Phys. Plasmas} \textbf{30} (2023), 022902.

\bibitem{PWid}
R. T. Pierrehumbert and S. E. Widnall, \href{https://doi.org/10.1017/S0022112082000044}{The two- and three-dimensional instabilities of a spatially periodic shear layer}, \emph{J. Fluid Mech.} \textbf{114} (1982), 59--82.

\bibitem{PW}
P. L. Pritchett and C. C. Wu, \href{https://doi.org/10.1063/1.862507}{Coalescence of magnetic islands}, \emph{Phys. Fluids} \textbf{22} (1979), 2140--2146.

\bibitem{STEREO12}
H.-Q. Song, Y. Chen, G. Li, X.-L. Kong and S.-W. Feng, \href{https://doi.org/10.1103/PhysRevX.2.021015}{Coalescence of macroscopic magnetic islands and electron acceleration from STEREO observation}, \emph{Phys. Rev. X} \textbf{2} (2012), 021015.

\bibitem{Stanier15}
A. Stanier, W. Daughton, L. Chac\'on, H. Karimabadi, J. Ng, Y.-M. Huang, A. Hakim and A. Bhattacharjee, \href{https://doi.org/10.1103/PhysRevLett.115.175004}{Role of ion kinetic physics in the interaction of magnetic flux ropes}, \emph{Phys. Rev. Lett.} \textbf{115} (2015), 175004.

\bibitem{Stuart}
J. T. Stuart, \href{https://doi.org/10.1017/S0022112067000941}{On finite amplitude oscillations in laminar mixing layers}, \emph{J. Fluid Mech.} \textbf{29} (1967), 417--440.

\bibitem{Kelvin}
W. Thomson (Lord Kelvin), \href{https://doi.org/10.1038/023045a0}{On a disturbing infinity in Lord Rayleigh's solution for waves in a plane vortex stratum}, \emph{Nature} \textbf{23} (1880), 45--46. See also the \href{https://doi.org/10.1038/023070a0}{corrected figure}, ibid., 70.

\bibitem{Winant}
C. D. Winant and F. K. Browand, \href{https://doi.org/10.1017/S0022112074001121}{Vortex pairing: the mechanism of turbulent mixing-layer growth at moderate Reynolds number}, \emph{J. Fluid Mech.} \textbf{63} (1974), 237--255.

\bibitem{MMS17}
M. Zhou et al., \href{https://doi.org/10.1103/PhysRevLett.119.055101}{Coalescence of macroscopic flux ropes at the subsolar magnetopause: Magnetospheric Multiscale observations}, \emph{Phys. Rev. Lett.} \textbf{119} (2017), 055101.
\end{thebibliography}
\end{document}